\documentclass[12pt,reqno]{amsart}

\usepackage{
    amsmath,
    amsfonts,
    amssymb,
    amsthm,
    amscd,
    color,
    comment,
    enumitem,
    etoolbox,
    textcomp,
    gensymb,
    mathtools
}
\usepackage[dvipsnames]{xcolor}
\usepackage[all]{xy}
\makeatletter
\@namedef{subjclassname@2020}{
  \textup{2020} Mathematics Subject Classification}
\makeatother

\usepackage[T1]{fontenc}
\usepackage{dsfont}
\usepackage[colorlinks=true, linkcolor=black, citecolor=black, urlcolor=black, breaklinks=true]{hyperref}

\usepackage{zref-clever}
\makeatletter
\NewCommandCopy{\orig@zcref}{\zcref}
\RenewDocumentCommand{\zcref}{s O{} m}{%
    \if\relax\detokenize{#3}\relax
        \textbf{??}
    \else
        \IfBooleanTF{#1}{\orig@zcref*[#2]{#3}}{\orig@zcref[#2]{#3}}%
    \fi
}
\makeatother

\zcsetup{nameinlink=true,
    countertype = {enumi=item, enumii=item, enumiii=item, enumiv=item},
    counterresetby = {enumii=enumi, enumiii=enumii, enumiv=enumiii}}

\zcRefTypeSetup{item}{
    Name-sg = {} ,
    name-sg = {} ,
    Name-pl = {} ,
    name-pl = {} ,
}
\zcRefTypeSetup{cor}{
    Name-sg = Corollary ,
    name-sg = Corollary ,
    Name-pl = Corollaries ,
    name-pl = Corollaries ,
}
\zcRefTypeSetup{defin}{
    Name-sg = Definition ,
    name-sg = Definition ,
    Name-pl = Definitions ,
    name-pl = Definitions ,
}
\zcRefTypeSetup{eg}{
    Name-sg = Example ,
    name-sg = Example ,
    Name-pl = Examples ,
    name-pl = Examples ,
}
\zcRefTypeSetup{equation}{
    Name-sg = {} ,
    name-sg = {} ,
    Name-pl = {} ,
    name-pl = {} ,
}
\zcRefTypeSetup{lem}{
    Name-sg = Lemma ,
    name-sg = Lemma ,
    Name-pl = Lemmas ,
    name-pl = Lemmas ,
}
\zcRefTypeSetup{prop}{
    Name-sg = Proposition ,
    name-sg = Proposition ,
    Name-pl = Propositions ,
    name-pl = Propositions ,
}
\zcRefTypeSetup{rem}{
    Name-sg = Remark ,
    name-sg = Remark ,
    Name-pl = Remarks ,
    name-pl = Remarks ,
}
\zcRefTypeSetup{conj}{
    Name-sg = Conjecture ,
    name-sg = Conjecture ,
    Name-pl = Conjectures ,
    name-pl = Conjectures ,
}
\zcRefTypeSetup{appendix}{
    Name-sg = Appendix ,
    name-sg = Appendix ,
    Name-pl = Appendices ,
    name-pl = Appendices ,
}
\zcRefTypeSetup{section}{
    Name-sg = Section ,
    name-sg = section ,
    Name-pl = Sections ,
    name-pl = sections ,
}
\zcsetup{countertype={subsection=subsection}}
\zcRefTypeSetup{subsection}{
    Name-sg = Subsection ,
    name-sg = subsection ,
    Name-pl = Subsections ,
    name-pl = subsections ,
}
\zcRefTypeSetup{figure}{
    Name-sg = Figure ,
    name-sg = Figure ,
    Name-pl = Figures ,
    name-pl = Figures ,
}
\zcRefTypeSetup{table}{
    Name-sg = Table ,
    name-sg = Table ,
    Name-pl = Tables ,
    name-pl = Tables ,
}
\zcRefTypeSetup{theo}{
    Name-sg = Theorem ,
    name-sg = Theorem ,
    Name-pl = Theorems ,
    name-pl = Theorems ,
}
\zcsetup{countertype={alphatheorem=alphatheorem}}
\zcRefTypeSetup{alphatheorem}{
    Name-sg = Theorem ,
    name-sg = Theorem ,
    Name-pl = Theorems ,
    name-pl = Theorems ,
}

\newcommand{\cref}[1]{\zcref{#1}}
\newcommand{\Cref}[1]{\zcref[S]{#1}}

\AddToHook{env/conj/begin}{\zcsetup{countertype={theo=conj}}}
\AddToHook{env/cor/begin}{\zcsetup{countertype={theo=cor}}}
\AddToHook{env/defin/begin}{\zcsetup{countertype={theo=defin}}}
\AddToHook{env/eg/begin}{\zcsetup{countertype={theo=eg}}}
\AddToHook{env/lem/begin}{\zcsetup{countertype={theo=lem}}}
\AddToHook{env/prop/begin}{\zcsetup{countertype={theo=prop}}}
\AddToHook{env/rem/begin}{\zcsetup{countertype={theo=rem}}}
\AddToHook{env/table/begin}{\zcsetup{countertype={theo=table}}}

\newcommand\N{\mathbb{N}}

\newcommand\Q{\mathbb{Q}}
\newcommand\Z{\mathbb{Z}}
\newcommand\kk{\Bbbk}
\newcommand{\cQ}{\mathbf{Q}}
\newcommand{\bK}{\mathbb{K}}
\newcommand\one{\mathds{1}}

\newcommand{\vertices}{\mathcal{E}}

\newcommand\bi{\text{\boldmath{$i$}}}
\newcommand\bj{\text{\boldmath{$j$}}}

\newcommand{\dash}{\operatorname{-}}

\newcommand\catC{\mathbf{C}}

\newcommand{\Frac}{\operatorname{Frac}}
\newcommand\catR{\mathbf{R}}
\newcommand\catS{\mathbf{S}}
\newcommand\SCHUR{\mathfrak{S}}

\newcommand\catI{\mathbf{I}}
\newcommand\catJ{\mathbf{J}}

\newcommand{\catV}{\mathbf{V}}
\newcommand{\gVec}{\mathbf{gVec}}
\renewcommand{\Vec}{\mathbf{Vec}}

\newcommand{\Kar}{\operatorname{Kar}}
\newcommand{\gKar}{\operatorname{gKar}}
\newcommand{\uKar}{\operatorname{g}\hspace{-2pt}\underline{\operatorname{Kar}}}
\newcommand\eps{\varepsilon}
\newcommand\op{\mathrm{op}}
\def\iso{\stackrel{\smash{\raisebox{-1.2pt}{$\hspace{-2pt}\scriptstyle\sim$}}}{\rightarrow}}
\def\Iso{\stackrel{\smash{\raisebox{-1.2pt}{$\hspace{-2pt}\scriptstyle\sim$}}}{\Rightarrow}}
\newcommand{\f}{\mathbf{f}}
\newcommand{\End}{\operatorname{End}}
\newcommand{\Hom}{\operatorname{Hom}}

\newcommand\rev{\mathrm{rev}}

\newcommand\llbracket{[\![}
\newcommand\rrbracket{]\!]}

\newcommand{\qbinom}[2]{{\textstyle\genfrac{[}{]}{0pt}{}{#1}{#2}}}

\def\gmod#1{{#1\text{-}\!\operatorname{gmod}}}
\def\umod#1{{#1\text{-}\!\operatorname{g}\hspace{-2pt}\underline{\operatorname{mod}}}}
\def\gbim#1#2{{#1\text{-}\!\operatorname{gmod}\hspace{-1.5pt}\text{-}\hspace{-1pt}#2}}
\def\ubim#1#2{{#1\text{-}\!\operatorname{g}\hspace{-2pt}\underline{\operatorname{mod}}\hspace{-1.5pt}\text{-}\hspace{-1pt}#2}}
\def\bim#1#2{{#1\text{-}\!\operatorname{mod}\hspace{-1.5pt}\text{-}\hspace{-1pt}#2}}

\def\pmod#1{{\:\left(\operatorname{mod} #1\right)}}
\def\e{\mathbf{e}}
\def\r{\mathbf{r}}
\def\x{\mathbf{x}}
\def\Ch{C^b}
\def\Tsym{\mathtt{T}}
\def\Rsym{\mathtt{R}}
\def\Dsym{\mathtt{D}}
\def\Par{\operatorname{Par}}

\newcommand\NB{\mathbf{NB}}
\newcommand\CNB{\mathbf{cNB}}
\newcommand\dotOmegavee{\overset{\raisebox{-2.5pt}{$\scriptstyle\circ$}}{\Omega}^{\raisebox{-5pt}{$\scriptstyle\vee$}}}
\newcommand\dotOmega{{\overset{\raisebox{-2.5pt}{$\scriptstyle\circ$}}{\Omega}}}
\newcommand\dotI{{\overset{\raisebox{-2.5pt}{$\scriptstyle\circ$}}{\mathbf{I}}}}
\newcommand\dotCNB{{\overset{\raisebox{-3pt}{$\scriptstyle\circ$}}{\mathbf{cNB}}}}
\def\e{\mathbf{e}}
\def\r{\mathbf{r}}
\def\f{\mathbf{f}}
\def\g{\mathbf{g}}
\def\u{\mathbf{u}}

\def\x{\mathbf{x}}

\def\u{\mathbf{u}}

\newcommand{\U}{{\mathrm U}}
\newcommand{\V}{{\mathrm V}}
\newcommand\UU{\mathfrak{U}}
\def\min{{\operatorname{min}}}

\renewcommand\End{\operatorname{End}}
\newcommand\END{\mathbf{End}}

\newcommand\Soergel{\mathbf{S}}

\DeclareMathOperator{\ev}{ev}

\DeclareMathOperator{\id}{id}

\usepackage{tikz}
\usetikzlibrary{arrows,patterns}
\usetikzlibrary{shapes.geometric}
\usetikzlibrary{decorations.markings,decorations.pathreplacing}
\usetikzlibrary{calc}
\usepackage{tikz-cd}

\tikzset{labl/.style={anchor=south, rotate=90, inner sep=.5mm}}

\newcommand*\getscale[1]{%
  \begingroup
    \pgfgettransformentries{\scaleA}{\scaleB}{\scaleC}{\scaleD}{\whatevs}{\whatevs}%
    \pgfmathsetmacro{#1}{sqrt(abs(\scaleA*\scaleD-\scaleB*\scaleC))}%
    \expandafter
  \endgroup
  \expandafter\def\expandafter#1\expandafter{#1}%
}

\tikzset{anchorbase/.style={>=To,baseline={([yshift=-0.5ex]current bounding box.center)}}}
\tikzset{ 
    centerzero/.style={>=To,baseline={([yshift=-0.5ex]#1)}},
    centerzero/.default={0,0}
}
\tikzset{wipe/.style={white,line width=4pt}}
\tikzset{rotateup/.style={anchor=south, rotate=90, inner sep=.8mm}}
\tikzset{rotatedown/.style={anchor=north, rotate=-90, inner sep=.8mm}}

\tikzset{gcolor/.style={green!60!black,semithick}}
\tikzset{pinhead/.style={semithick,gray,fill=yellow!40!white}}
\tikzset{iQ/.style={semithick,black}}
\tikzset{NB/.style={semithick,black}}
\tikzset{bulb/.style={thin,white,fill=black}}
\tikzset{Bulb/.style={thin,black,fill=white}}

\tikzstyle{colp} = [ForestGreen,thick]
\tikzstyle{colm} = [BrickRed,thick,densely dashdotted]

\newcommand{\obj}{\;\begin{tikzpicture}[anchorbase,scale=1]
\draw[semithick] (0,-.18) to (0,.18);
\end{tikzpicture}\;}

\newcommand{\circledbar}[2]{
\getscale{\scalefactor}
\node[circle,draw,bulb,inner sep=.85pt] at (#1) {$\hspace{0.06pt}\color{white}\scriptscriptstyle \pmb#2$};\draw[line width=1.1pt,white] ($(#1)+({-.06/ \scalefactor},{.08 / \scalefactor})$) to ($(#1)+({.06/ \scalefactor},{.08 / \scalefactor})$)}

\newcommand{\circled}[2]{\node[circle,draw,bulb,inner sep=.85pt] at (#1) {$\hspace{0.06pt}\color{white}\scriptscriptstyle\pmb #2$}}

\newcommand{\objpin}[3]{
    \path (#1) node[inner sep=1.6pt] (x) {} to (#2) node[rectangle,rounded corners,draw,thin,gray,fill=green!15!white,inner sep=2.5pt](y) {$\color{black}\scriptstyle#3$};
    \draw[Triangle Cap-,thick,gray] (x)--(y);
    \closeddot{#1}
}

\newcommand{\pin}[3]{
    \path (#1) node[inner sep=1.6pt] (x) {} to (#2) node[rectangle,rounded corners,draw,pinhead,inner sep=2.5pt](y) {$\color{black}\scriptstyle#3$};
    \draw[Triangle Cap-,thick,gray] (x)--(y);
    \closeddot{#1}
}

\newcommand{\cross}[2][45]{
\getscale{\scalefactor};
\draw[line width=1.3pt] ($(#2)+({-.12*cos(#1)/\scalefactor},{-.12*sin(#1)/\scalefactor})$) -- ($(#2)+({.12*cos(#1)/\scalefactor},{.12*sin(#1)/\scalefactor})$);
\draw[line width=1.3pt] ($(#2)+({-.12*sin(#1)/\scalefactor},{.12*cos(#1)/\scalefactor})$) -- ($(#2)+({.12*sin(#1)/\scalefactor},{-.12*cos(#1)/\scalefactor})$);
}

\colorlet{darkg}{green!50!black}
\colorlet{whitish}{blue!7!white}
\newcommand\objlabel[1]{$\color{darkg}\scriptstyle{#1}$}
\newcommand\dotlabel[1]{$\color{black}\scriptstyle{#1}$}
\newcommand\strandlabel[1]{$\color{green!30!black}\scriptstyle{#1}$}
\newcommand\stringlabel[2]{\node at (#1) {\strandlabel{#2}}} 
 
\newcommand\botlabel[1]{node[inner sep=0.5pt,anchor=north] {\strandlabel{#1}}}
\newcommand\toplabel[1]{node[anchor=south,inner sep=0.5pt] {\strandlabel{#1}}}

\newcommand\closeddot[2][black]{
    \node at (#2) {\color{#1}$\scriptstyle{\bullet}$}
}

\newcommand\opendot[2][black]{
    \node at (#2) {\color{white} $\scriptstyle{\bullet}$};\node at (#2) {\color{#1}$\scriptstyle{\circ}$}
}

\newcommand\multcloseddot[3]{
    \closeddot{#1};
    \draw (#1) node[anchor=#2] {\dotlabel{#3}}
}

\def\Bubble#1{\begin{tikzpicture}[anchorbase]
\node [draw,semithick,rounded corners,inner sep=2.5pt,gray,fill=red!10!white] at (0,0) {$\scriptstyle\color{black} #1$};
\end{tikzpicture}}

\newtheorem{theo}{Theorem}[section]

\newtheorem{lem}[theo]{Lemma}
\newtheorem{cor}[theo]{Corollary}
\newtheorem{conj}[theo]{Conjecture}

\theoremstyle{definition}
\newtheorem{defin}[theo]{Definition}

\newtheorem{rem}[theo]{Remark}

\numberwithin{equation}{section}
\allowdisplaybreaks

\title[Ibraid group symmetries I]{Triangulated equivalences from ibraid group symmetries I: the nil-Brauer split rank one case}

\author{Jonathan Brundan}
\address[J.B.]{Department of Mathematics, University of Oregon, Eugene, OR, USA
}
\urladdr{\href{https://pages.uoregon.edu/brundan}{https://pages.uoregon.edu/brundan}, \textrm{\textit{ORCiD}:} \href{https://orcid.org/0009-0009-2793-216X}{0009-0009-2793-216X}}
\email{brundan@uoregon.edu}

\author{Linliang Song}
\address[L.S.]{School of Mathematical Science, Tongji University, Shanghai, 200092, China} \email{llsong@tongji.edu.cn}

\author{Weiqiang Wang}
\address[W.W.]{Department of Mathematics, University of Virginia, Charlottesville, VA, USA}
\urladdr{\href{https://uva.theopenscholar.com/weiqiang-wang}{
https://uva.theopenscholar.com/weiqiang-wang}}
\email{ww9c@virginia.edu}

\thanks{J.B. is supported in part by NSF grant DMS-2348840.
W.W. is supported in part by the NSF grant DMS-2401351.}


\begin{document}

\begin{abstract}
There are three quasi-split rank one iquantum groups of finite type. 
One of them is the diagonal type
$\mathfrak{sl}_2$, which
was categorified by Chuang and Rouquier. They used a generalization of the Rickard complex to construct derived equivalences of $\mathfrak{sl}_2$-categorifications which lift the underlying braid group symmetry on Grothendieck groups.
In this paper, we consider the split rank one case, which is categorified by the nil-Brauer category. We introduce an analog of the Chuang-Rouquier-Rickard complex, and show that it induces triangulated equivalences 
of nil-Brauer categorifications 
lifting the underlying ibraid group symmetry on Grothendieck groups. As an intermediate step, we identify cyclotomic quotients of the nil-Brauer category with certain categories of singular Soergel bimodules, settling a conjecture of Bodish, Brundan and Elias. 
\end{abstract}

\maketitle
\tableofcontents

\setcounter{section}{0}

\section{Introduction}

This paper is the first of two articles developing iquantum group analogs of the derived equivalences constructed by Chuang and Rouquier \cite{ChuangRouquier-2008}, which they used to complete the proof of Brou\'e's Abelian Defect Group Conjecture for symmetric groups. A little later, in \cite{Rou}, Rouquier recast the original construction using the general framework of 2-quantum groups, that is, the categorified quantum groups from \cite{KL3,Rou}. In
this new approach, the generalized Rickard complex from \cite{ChuangRouquier-2008} becomes
what we propose to call 
the {\em Chuang-Rouquier-Rickard complex},
a certain chain complex of 1-morphisms in the Karoubi envelope of the 2-quantum group $\UU$ associated to $\mathfrak{sl}_2$.
Keeping track of the natural internal grading, the Euler characteristic of the Chuang-Rouquier-Rickard complex recovers a well-known formula due to Lusztig which defines an action of the generator of the underlying braid group on integrable representations of quantum $\mathfrak{sl}_2$.

Quantum $\mathfrak{sl}_2$ is one of the three
rank one quasi-split iquantum groups of finite type --- it is the one of diagonal type with Satake diagram
$\begin{tikzpicture}[scale=1.5,anchorbase]
\draw[<->,red] (0.01,.05) to [out=90,in=90,looseness=1.4] (0.49,.05);
\opendot{0,0};\opendot{.5,0};
\end{tikzpicture}$.
The other two are the split rank one iquantum group with Satake diagram
$\begin{tikzpicture}[centerzero]
\opendot{0,0};
\end{tikzpicture}\ $,
and the quasi-split rank one iquantum group
with Satake diagram
$\begin{tikzpicture}[scale=1.5,anchorbase]
\draw[thick] (0,0) to (.5,0);
\draw[<->,red] (0.01,.05) to [out=90,in=90,looseness=1.4] (0.49,.05);
\opendot{0,0};\opendot{.5,0};
\end{tikzpicture}$.
In \cite{WZibraid}, the third author and Zhang provided explicit formulas for braid group symmetries for these iquantum groups, generalizing Lusztig \cite{Lubook} for quantum $\mathfrak{sl}_2$. Both iquantum groups have also been categorified:
the quasi-split rank one case is treated in \cite{BSWW} and, by the results of \cite{BWWiquantum}, the split rank one iquantum group 
is categorified by the {\em nil-Brauer categories} $\NB_t$ introduced in \cite{BWWnilBrauer} for a parameter $t$ which is either $0$ or $1$; see \cref{nilbrauerdef}.
In view of these developments, it is natural to hope that there is a categorification of the ibraid group symmetries in the two new cases.
In this paper, we present such a construction in the split rank one case. The remaining quasi-split rank one case will be treated in the sequel \cite{BSW-II}.

From now on, we work over an algebraically closed field $\kk$ of characteristic $\neq 2$.
Chuang and Rouquier's approach to the $\mathfrak{sl}_2$ case is built around certain 2-representations $\catV(l)\:(l \geq 0)$ which are the universal categorifications of the finite-dimensional irreducible $\mathfrak{sl}_2$-modules. 
The categorical 
action of the 2-quantum group $\UU$
on $\catV(l)$ descends to an action of
the Schur 2-category
$\SCHUR(2,l)$ which, following \cite{WebsterSchur-2017}, is 
a quotient 2-category of a certain 
thickening of $\UU$, and also has a natural realization in terms of singular Soergel bimodules associated to Grassmannians.
The counterpart of $\SCHUR(2,l)$ for the nil-Brauer category is 
the {\em cyclotomic nil-Brauer category}
$\CNB_l$ for $l \geq 0$ with $l \equiv t\pmod{2}$, which
is a strict graded monoidal category defined as a quotient of a thickening $\NB_t^{[2]}$ of the nil-Brauer category; see 
\cref{cyclonilbrauerdef}.
The counterpart of the 2-representation $\catV(l)$
for nil-Brauer is the same category $\CNB_l$, but viewed instead as a strict left $\NB_t$-module category rather than as a monoidal category. This coincidence 
reflects the commutativity of the split rank one iquantum group.

The cyclotomic nil-Brauer category $\CNB_l$ was studied in 
\cite{BBE-cyclotomic} by exploiting a 
monoidal functor 
$$
\Theta_l\colon\CNB_l \longrightarrow \Soergel
$$ 
to a monoidal category $\Soergel$ 
of graded bimodules over the graded algebra 
$A \coloneq \kk[x_1,\dots,x_l]^{S_l}$;
the variables $x_i$ are all in degree 2.
The objects of $\Soergel$
are the tensor powers $B^{\otimes n}\:(n \geq 0)$ of the graded $(A,A)$-bimodule
$B$ that is
$\kk[x_1,\dots,x_l]^{S_1 \times S_{l-1}}$ shifted down in degree by $l-1$.
The right action of $A$ on $B$ is the natural one, but the left action is twisted by the automorphism
$s_0$ of $\kk[x_1,\dots,x_l]$ sending $x_1$ to $-x_1$ and fixing $x_2,\dots,x_l$;
when $l=0$, we take $A=\kk$ and $B=0$.
For algebraic formulae for the images of the generating morphisms of $\CNB_l$ under $\Theta_l$, see \cref{newformulae}; this is new in the case of the crossing.
The bimodule $B$ is a singular Soergel bimodule of type A$_{l-1} \backslash $D$_l / $A$_{l-1}$ twisted on one side by the graph automorphism. 
The functor $\Theta_l$
was used in \cite{BBE-cyclotomic} to classify the indecomposable objects in the graded Karoubi envelope of $\CNB_l$ by relating them to indecomposable singular Soergel bimodules of this type: up to isomorphism and grading shift, they are the summands $B^{(n)}$ of the grading-shifted powers $q^{\binom{n}{2}}B^{\star n}$ of the generating object $B$
defined by certain primitive idempotents
$\e_n$ for $n=0,1,\dots,l$; see \cref{endef,chainrule}.
Our first main result was conjectured in \cite{BBE-cyclotomic}:

\begin{theo}\label{theorem1}
The graded monoidal functor
$\Theta_l$ is an equivalence of categories.
\end{theo}

To prove \cref{theorem1}, we use the standard technique of generic base change. Both of the monoidal categories
$\CNB_l$ and $\Soergel$ are linear over the algebra $C \coloneq \kk[x_1^2,\dots,x_l^2]^{S_l}$, that is, the  algebra of invariants for the Weyl group of type B$_l$. The base change $\Soergel\otimes_C \bK$ of $\Soergel$ to the field $\bK \coloneq \kk(x_1,\dots,x_l)$ has a particularly neat description: letting $Q$ be the quiver associated to the $l$-dimensional hypercube with directed edges in both directions along each undirected edge of the hypercube, and
$\bK Q = \bigoplus_{n\geq 0} \bK Q_n$ 
be its path algebra
graded by path length, $\Soergel\otimes_C \bK$ is isomorphic to
the monoidal category $\cQ$ of
$(\bK Q_0, \bK Q_0)$-bimodules generated by
the bimodule $\bK Q_1$; see \cref{closed}.
Using this, it is straightforward to prove that the functor $\Theta_l$ is full after base change; see \cref{BBE-proof}. 
To complete the proof of \cref{theorem1},
following a suggestion of Elias,
we prove an explicit straightening rule to construct homogeneous spanning sets 
for the morphism spaces $\Hom_{\CNB_l}(B^{\star 2n}, \one) \e_{2n}$ 
of the appropriate degrees;
see \cref{sundaynight}. A graded determinant argument then upgrades surjectivity after base change to an isomorphism before base change, yielding full faithfulness of $\Theta_l$; see \cref{conj-red}. 

\medskip

The nil-Brauer counterpart of the Chuang-Rouquier-Rickard complex is the complex
\begin{equation*}
\Omega_t\coloneq
\cdots \stackrel{\partial_{n+1}}{\longrightarrow}
q^{n} B^{(2n+t)}
\stackrel{\partial_{n}}{\longrightarrow}
q^{n-1} B^{(2n-2+t)}\stackrel{\partial_{n-1}}{\longrightarrow}
\cdots \stackrel{\partial_2}{\longrightarrow} qB^{(2+t)} \stackrel{\partial_1}{\longrightarrow}
B^{(t)}\stackrel{\partial_0}{\longrightarrow} 0
\end{equation*}
in the graded Karoubi envelope of $\NB_t$.
Its graded Euler characteristic 
$$
\sum_{n\geq0}(-q)^n[B^{(2n+t)}]
$$
recovers the split rank one ibraid group formula from \cite{WZibraid} recalled in \cref{omega-recall}. Under \cref{iso1}, the class $[B^{(k)}]$
corresponds to the idivided power $b^{(k)}$ of \cite{BeW18}, which is a rank one
icanonical basis element by \cite{BW18QSP}.
For $n \geq 1$, the differential $\partial_n$ is defined diagrammatically by
\begin{equation*} 
\begin{tikzpicture}[NB,scale=5,anchorbase]
\draw(-.6,-.15) to (-.6,0);
\draw(-.4,-.15) to (-.4,0);
\draw(.4,-.15) to (.4,0);
\draw(.6,-.15) to (.6,0);
\node at (0,-.1) {$\cdots$};
\draw (0.1,0) to[out=90,in=90,looseness=3] (-.1,0);
\draw (-0.32,.18) to (-.32,0);
\draw (-0.6,.18) to (-.6,0);
\draw (0.32,.18) to (.32,0);
\draw (0.6,.18) to (.6,0);
\node at (-.46,.1) {$\cdots$};
\node at (.46,.1) {$\cdots$};
\node[draw,fill=whitish,inner sep=1.6pt] at (0,0) {$\hspace{27mm}\e_{2n+t}\hspace{27mm}$};
\multcloseddot{-.05,.153}{east}{\!2n-1+t};
\draw[decorate,decoration={brace,mirror,amplitude=8pt},thick] (-.64,-.17) -- (.64,-.17) node[midway,below=5pt] {$2n+t\text{ strings}$};
\draw[decorate,decoration={brace,mirror,amplitude=8pt},thick] (.62,.21) -- (.31,.21) node[midway,above=5pt] {$b\text{ strings}$};
\draw[decorate,decoration={brace,amplitude=8pt},thick] (-.62,.21) -- (-.31,.21) node[midway,above=5pt] {$a\text{ strings}$};
\end{tikzpicture}
\end{equation*}
for $a,b \geq 0$ with $a+b=2n-2+t$ (all choices yield the same morphism). 

By a {\em nil-Brauer categorification} of type $t$,
we mean a strict left $\NB_t$-module category $\catR$ which is either
a locally finite Karoubian category (i.e., it is additive and idempotent complete, and all morphism spaces are finite-dimensional) or a locally finite Abelian category (i.e., it is Abelian with all objects of finite length, and endomorphism algebras of irreducible objects are one-dimensional).
We have forgotten about the natural grading on $\NB_t$ at this point, so $\catR$ is simply a $\kk$-linear category.
There are many interesting examples of Abelian 
nil-Brauer categorifications in 
the representation theory of orthogonal or spin groups and their Lie algebras,
thanks to the general constructions of
\cite{BSW-biq,GRS-2026,GRSW-2026}.

If $\catR$ is a nil-Brauer categorification,
the chain complex $\Omega_t$ can be viewed as a complex of $\kk$-linear endofunctors of $\catR$ (we are ignoring the grading shifts).
We can apply this complex of functors
to a bounded chain complex in $\catR$
to produce a double complex, 
then pass to the total complex. 
Although $\Omega_t$ is unbounded, \cref{boundedity} 
shows that $B^{(n)}V=0$ for all sufficiently large $n$, for every $V \in \catR$,
so this total complex is bounded.
Thus, $\Omega_t$ defines a triangulated endofunctor
$\Omega_t\colon K^b(\catR) \rightarrow K^b(\catR)$
of the bounded homotopy category of $\catR$.
In the Abelian case, the same construction defines a triangulated endofunctor of the bounded derived category $D^b(\catR)$.

\begin{theo}\label{theorem2}
For any nil-Brauer categorification
$\catR$, the functor $\Omega_t\colon K^b(\catR) \rightarrow K^b(\catR)$ is an equivalence,
as is
$\Omega_t\colon D^b(\catR) \rightarrow D^b(\catR)$
in the case that $\catR$ is an Abelian nil-Brauer categorification.
In fact, in the Abelian case, $\Omega_t$ defines a {\em perverse equivalence}\footnote{See \cref{perv-main} for the explicit description of the required filtration of $\catR$ by Serre subcategories and the perversity function.} in the sense of \cite{ChuangRouquier-perverse}.
\end{theo}

\cref{theorem2} produces auto-equivalences rather than equivalences between different categories. 
Although we cannot yet point to an immediately striking application comparable to the ones in Chuang and Rouquier’s work, the theorem is an essential step towards a general theory of categorical ibraid group actions. 
Indeed, by \cite{WZibraid},
the rank one ibraid group symmetries generate the {\em relative braid groups} of quasi-split iquantum groups (see \cite[Sec.~2.3]{WZibraid} for the definition of the relative Weyl group).
In view of the constructions of \cite{BSW-biq,GRS-2026,GRSW-2026}, 
the auto-equivalences from \cref{theorem2}, the Chuang-Rouquier equivalences, and the equivalences from the forthcoming paper \cite{BSW-II}
should combine to define actions of these groups on the derived categories of many classically important
categories in representation theory of classical groups and their Lie algebras.
Establishing such actions will also require verifying the ibraid relations up to natural isomorphism. 

Another possible avenue for future research is to investigate the permutations of irreducible objects induced by the perverse equivalences provided by the theorem in concrete examples. 
When the results of the sequel \cite{BSW-II} are available, we hope that it will be possible to develop
analogs of the combinatorial constructions in \cite{HLLY-2023}. This problem motivates some further development of the theory of icrystal bases for integrable representations of iquantum groups.

The proof of \cref{theorem2} is of independent interest as it requires some new ideas compared to the Chuang-Rouquier case:
\begin{itemize}
\item 
The first part of the proof is analogous: the complex $\Omega_t$
induces a bounded complex $\Omega_l$ for the cyclotomic nil-Brauer category $\CNB_l$ which, in view of \cref{theorem1}, corresponds to an explicit complex of (possibly twisted) singular Soergel bimodules of type A$_{l-1}\backslash$D$_l /$ A$_{l-1}$. In \cref{realizedhomology}, we show that the homology of this complex is concentrated in a single degree, and in that degree it is an invertible bimodule. 
This is done by identifying the complex
with the singular-singular Rouquier complex
associated to a core for the Hermitian symmetric pair $(D_l,A_{l-1})$.
In the $\mathfrak{sl}_2$ case, the Chuang-Rouquier-Rickard complex
has an analogous description for the Hermitian symmetric pair
$(A_{l-1},A_{n-1}\times A_{l-n-1})$.
These connections with singular Rouquier complexes are explained in \cite{BEP}.
\item
After that, the proof proceeds in a way that is more complicated than the argument in \cite{Rou}:
we argue by induction on the cyclotomic level $l$, using minimal complexes and the elementary description given in \cref{awaylem}
of the bimodules $\Theta_l(B^{(l-1)})$ and
$\Theta_l(B^{(l)})$ which correspond to the top two indecomposables of the graded Karoubi envelope of $\CNB_l$. This alternative approach is necessitated by the absence of a highest weight theory playing the same role as in the $\mathfrak{sl}_2$ argument. 
\end{itemize}

\vspace{2mm}
\noindent
{\em Conventions.}
We write $\Vec$ and $\gVec$ for the symmetric monoidal categories
of vector spaces and graded vector spaces, respectively, over the fixed algebraically closed field $\kk$ with $\operatorname{char} \kk \neq 2$.
As usual, the term ``$\kk$-linear'' means something that is enriched over $\Vec$,
and we use ``graded'' to indicate enrichment over $\gVec$.
In graded settings, we use $\cong$ to denote a homogeneous isomorphism of degree 0.
We denote the upward degree shift functor by $q$, 
so $(q V)_n = V_{n-1}$ for a 
graded vector space $V = \bigoplus_{n \in \Z} V_n$.

For a $\kk$-linear category $\catR$,
we denote the category of bounded chain complexes in $\catR$ by
$\Ch(\catR)$,
and its bounded homotopy category is $K^b(\catR)$.
For $V\in \catR$, we may also write $V$ for the chain complex consisting of $V$ concentrated in degree 0. For a chain complex $X$,
its translation $X[s]$ is defined by
$(X[s])_n\coloneq X_{n-s}$ with differential $(-1)^s\partial_X$. 
The {\em Karoubi envelope} $\Kar(\catR)$
is the idempotent completion of the additive envelope of $\catR$.

For a graded category $\catR$, its
graded additive envelope is defined in a similar way to its additive envelope, incorporating formal grading shifts $q^d V\:(d \in \Z)$ of objects $V \in \catR$ as well as formal finite direct sums.
The {\em graded Karoubi envelope}
$\gKar(\catR)$ is obtained from the graded additive envelope by adjoining additional objects which are the images of homogeneous idempotents of degree 0.
It comes equipped with a strictly invertible 
grading shift functor $q\colon\gKar(\catR) \rightarrow \gKar(\catR)$.
We also write $\uKar(\catR)$ for the underlying $\kk$-linear category consisting of the same objects as $\gKar(\catR)$ but only the morphisms that are homogeneous of degree 0.
This is not the same as $\Kar(\catR)$, the ordinary Karoubi envelope of $\catR$ viewed as a $\kk$-linear category by forgetting the grading. However, there is a faithful $\kk$-linear functor
\begin{equation}\label{philadelphia}
U\colon\uKar(\catR) \rightarrow \Kar(\catR)
\end{equation}
which forgets grading shifts, so $U\circ q = U$.
Any graded functor $F\colon\catR \rightarrow \catS$ from a graded category $\catR$ to a graded Karoubian category $\catS$ extends to a graded functor $\gKar(\catR) \rightarrow \catS$ which commutes with the grading shift functors.
We will use the same notation $F$ for this induced functor.

We define the Grothendieck group
$K_0(\catR)$ of a graded category $\catR$ 
to be the usual split Grothendieck group of $\uKar(\catR)$.
This is naturally a $\Z[q,q^{-1}]$-module with
$q[X] = [q X]$.
If $\catC$ is a graded monoidal category then
$\uKar(\catC)$ is a $\kk$-linear monoidal category, and the tensor product induces a multiplication making $K_0(\catC)$ into a $\Z[q,q^{-1}]$-algebra.

Finally, some combinatorics.
We denote the set of partitions
$\lambda = (\lambda_1\geq\lambda_2 \geq \cdots)$
with $\lambda_{n+1}=0$ by $\Par_n$.
For $0 \leq n \leq m$, let 
$\Par_{n,m}$ be the subset of $\Par_n$ consisting of
partitions $\lambda$ with $\lambda_1 \leq m-n$.
These are the partitions whose Young diagram fits into an $n \times (m-n)$ rectangle.
It is well known that
\begin{equation}\label{grassmannian}
\sum_{\lambda \in \Par_{n,m}} q^{2|\lambda|}
= q^{(m-n)n}\qbinom{m}{n}_q,
\end{equation}
where $|\lambda|$ denotes the sum of the parts of $\lambda$ and
\begin{align}
[n]_q &\coloneq \frac{q^n-q^{-n}}{q-q^{-1}},
&
[n]^!_q &\coloneq [n]_q \cdots [2]_q [1]_q,
&
\qbinom{m}{n}_q &\coloneq \frac{[m]^!_q}{[n]^!_q [m-n]^!_q}.
\end{align}

\vspace{2mm}
\noindent
{\em Acknowledgements.} The first author would like to thank Ben Elias for many insightful suggestions towards the proof of \cref{theorem1} when we were working on \cite{BBE-cyclotomic}.

\vspace{2mm}
\noindent
{\em AI declaration.} We used ChatGPT Sol 6.1 extensively in this research. The text was written by the authors and checked using AI tools.
\setcounter{section}{1}

\section{Nil-Brauer categories}\label{sec-nilbrauer}

In this section, we recall the definition of the nil-Brauer category $\NB_t$ from \cite{BWWnilBrauer}, and its cyclotomic quotient $\CNB_l$ from \cite{BBE-cyclotomic},
for $t \in \{0,1\}$ and $l \in \N$ with $l \equiv t \pmod{2}$. 
Then we prove a straightening rule for certain morphism 
spaces.

\subsection{Definition of the nil-Brauer category}\label{NB-def}
We begin with reminders about the nil-Brauer category.
\medskip
\begin{center}
\fbox{
\begin{minipage}{0.63\textwidth}
We assume that a fixed choice of $t \in \{0,1\}$ has been made.
\end{minipage}
}
\end{center}
\medskip
\begin{defin}\label{nilbrauerdef}
The {\em nil-Brauer category} $\NB_t$ is the strict 
$\kk$-linear monoidal category
with one generating object $B$, whose identity endomorphism $\id_B$ is denoted by the string $\obj$, and four generating morphisms
\begin{align*}
\begin{tikzpicture}[NB,anchorbase]
\draw (0.08,-.3) to (0.08,.4);
\closeddot{0.08,.05};
\end{tikzpicture}
&\colon B\rightarrow B,&
\begin{tikzpicture}[NB,anchorbase]
\draw (0.28,-.3) to (-0.28,.4);
\draw (-0.28,-.3) to (0.28,.4);
\end{tikzpicture}
&\colon B\star B \rightarrow B \star B,
&
\begin{tikzpicture}[NB,anchorbase]
\draw (0.4,0) to[out=90, in=0] (0.1,0.4);
\draw (0.1,0.4) to[out = 180, in = 90] (-0.2,0);
\end{tikzpicture}
&\colon B \star B\rightarrow\one,&
\begin{tikzpicture}[NB,anchorbase]
\draw (0.4,0.4) to[out=-90, in=0] (0.1,0);
\draw (0.1,0) to[out = 180, in = -90] (-0.2,0.4);
\end{tikzpicture}
&\colon\one\rightarrow B\star B
\end{align*}
subject to the following relations:
\begin{align}
\label{rels2}
\begin{tikzpicture}[NB,anchorbase]
\draw (0.3,0) to (0.3,.4);
\draw (0.3,0) to[out=-90, in=0] (0.1,-0.2);
\draw (0.1,-0.2) to[out = 180, in = -90] (-0.1,0);
\draw (-0.1,0) to[out=90, in=0] (-0.3,0.2);
\draw (-0.3,0.2) to[out = 180, in =90] (-0.5,0);
\draw (-0.5,0) to (-0.5,-.4);
\end{tikzpicture}
&=
\begin{tikzpicture}[NB,anchorbase]
\draw (0,-0.4) to (0,.4);
\end{tikzpicture}
=\begin{tikzpicture}[NB,anchorbase]
\draw (0.3,0) to (0.3,-.4);
\draw (0.3,0) to[out=90, in=0] (0.1,0.2);
\draw (0.1,0.2) to[out = 180, in = 90] (-0.1,0);
\draw (-0.1,0) to[out=-90, in=0] (-0.3,-0.2);
\draw (-0.3,-0.2) to[out = 180, in =-90] (-0.5,0);
\draw (-0.5,0) to (-0.5,.4);
\end{tikzpicture}
\:,&
\begin{tikzpicture}[NB,baseline=-2.5mm]
\draw (0,-.15) circle (.3);
\end{tikzpicture}
&= t\id_\one,
\\\label{rels3}
\begin{tikzpicture}[NB,anchorbase,scale=1.1]
\draw (0.5,0) to[out=90, in=0] (0.1,0.5);
\draw (0.1,0.5) to[out = 180, in = 90] (-0.3,0);
\draw (0.1,0) to[out=90,in=-90] (-.3,.7);
\end{tikzpicture}
&=
\begin{tikzpicture}[NB,anchorbase,scale=1.1]
\draw (0.5,0) to[out=90, in=0] (0.1,0.5);
\draw (0.1,0.5) to[out = 180, in = 90] (-0.3,0);
\draw (0.1,0) to[out=90,in=-90] (.5,.7);
\end{tikzpicture}\:,&
\begin{tikzpicture}[NB,anchorbase,scale=1.1]
\draw (0.35,.3)  to [out=90,in=-90] (-.1,.9) to [out=90,in=180] (.1,1.1);
\draw (-.15,.3)  to [out=90,in=-90] (.3,.9) to [out=90,in=0] (.1,1.1);
\end{tikzpicture}
&=0
\:,\\
\label{rels4}
\begin{tikzpicture}[NB,anchorbase,scale=1.1]
\draw (0.4,0) to[out=90, in=0] (0.1,0.5);
\draw (0.1,0.5) to[out = 180, in = 90] (-0.2,0);
\closeddot{.38,.2};
\end{tikzpicture}
&=
-\begin{tikzpicture}[NB,anchorbase,scale=1.1]
\draw (0.4,0) to[out=90, in=0] (0.1,0.5);
\draw (0.1,0.5) to[out = 180, in = 90] (-0.2,0);
\closeddot{-.18,.2};
\end{tikzpicture}
\:,&
\begin{tikzpicture}[NB,anchorbase,scale=1.4]
\draw (0.25,.3) to (-0.25,-.3);
\draw (0.25,-.3) to (-0.25,.3);
\closeddot{-0.12,0.145};
\end{tikzpicture}
-
\begin{tikzpicture}[NB,anchorbase,scale=1.4]
\draw (0.25,.3) to (-0.25,-.3);
\draw (0.25,-.3) to (-0.25,.3);
\closeddot{.12,-0.145};
\end{tikzpicture}
&=
\begin{tikzpicture}[NB,anchorbase,scale=1.4]
\draw (0,-.3) to (0,.3);
\draw (-.3,-.3) to (-0.3,.3);
\end{tikzpicture}
-
\begin{tikzpicture}[NB,anchorbase,scale=1.4]
\draw (-0.15,-.3) to[out=90,in=180] (0,-.05) to[out=0,in=90] (0.15,-.3);
\draw (-0.15,.3) to[out=-90,in=180] (0,.05) to[out=0,in=-90] (0.15,.3);
\end{tikzpicture}
\:,
\\
\label{rels1}
\begin{tikzpicture}[NB,anchorbase]
\draw (0.28,0) to[out=90,in=-90] (-0.28,.6);
\draw (-0.28,0) to[out=90,in=-90] (0.28,.6);
\draw (0.28,-.6) to[out=90,in=-90] (-0.28,0);
\draw (-0.28,-.6) to[out=90,in=-90] (0.28,0);
\end{tikzpicture}
&=0,
&\begin{tikzpicture}[NB,anchorbase]
\draw (0.45,.6) to (-0.45,-.6);
\draw (0.45,-.6) to (-0.45,.6);
\draw (0,-.6) to[out=90,in=-90] (-.45,0);
\draw (-0.45,0) to[out=90,in=-90] (0,0.6);
\end{tikzpicture}
&=
\begin{tikzpicture}[NB,anchorbase]
\draw (0.45,.6) to (-0.45,-.6);
\draw (0.45,-.6) to (-0.45,.6);
\draw (0,-.6) to[out=90,in=-90] (.45,0);
\draw (0.45,0) to[out=90,in=-90] (0,0.6);
\end{tikzpicture}\:.
\end{align}
There is a $\Z$-grading on $\NB_t$ defined by letting the dot have degree 2, the crossing have degree $-2$ and the cup and cap have degree 0. This makes $\NB_t$ into a strict 
graded monoidal category.
\end{defin}

The strict graded monoidal functors
from \cite[(2.10)--(2.11)]{BWWnilBrauer} give some useful symmetries:
\begin{align}
\Rsym\colon\NB_t &\rightarrow \NB_t^{\rev}, &B &\mapsto B, & s &\mapsto (-1)^{\operatorname{dots}(s)} s^{\rotatebox{90}{$\scriptstyle\div$}},
\label{R}\\\label{T}
\Tsym\colon\NB_t &\rightarrow \NB_t^{\op}, &B &\mapsto B, & s &\mapsto s^{\div}
\end{align}
where, for a string diagram $s$,
we use $s^{\div}$ 
and $s^{\rotatebox{90}{$\scriptstyle\div$}}$ to denote
its reflection in horizontal or vertical axes, respectively,
and $\operatorname{dots}(s)$ denotes 
the total number of dots 
in the diagram.
The content here is that the mirror images of the relations \cref{rels2,rels3,rels4,rels1} in a horizontal axis may all be deduced from these relations.
It follows that the category $\NB_t$ is pivotal with duality functor $\Dsym \coloneq \Rsym \circ \Tsym = \Tsym \circ \Rsym$.

The labelled dot
$\begin{tikzpicture}[NB,centerzero]
\draw (0,.25) to (0,-.25);
\multcloseddot{0,0}{west}{n};
\end{tikzpicture}$
means the vertical composition of $n$ dots at that point.
We use the notation for {\em pins} introduced in \cite[Sec.~3.2]{BWWiquantum}, in which a monomial $x^n$ pinned to a dot on a string indicates $n$ dots at that point,
and a polynomial pinned to a dot means the corresponding linear combination of monomials.
Also useful are the {\em dot generating functions}
\begin{align}\label{dotgenfuncs}
\begin{tikzpicture}[NB,centerzero,scale=1.5]
\draw (0,-0.3) -- (0,0.3);
\circled{0,0}{u};
\end{tikzpicture}
&\coloneq
\begin{tikzpicture}[NB,centerzero,scale=1.5]
\draw (0,-0.3) -- (0,0.3);
\pin{0,0}{0.5,0}{\frac{1}{u-x}};
\end{tikzpicture}\ ,&
\begin{tikzpicture}[NB,centerzero,scale=1.5]
\draw (0,-0.3) -- (0,0.3);
\circledbar{0,0}{u};
\end{tikzpicture}
&\coloneq
\begin{tikzpicture}[NB,centerzero,scale=1.5]
\draw (0,-0.3) -- (0,0.3);
\pin{0,0}{0.5,0}{\frac{1}{u+x}};
\end{tikzpicture}\ ,
\end{align}
where $u$ is a formal variable and the rational functions should be expanded as formal power series in $u^{-1}$.
These are fixed by $\Tsym$ and interchanged by $\Rsym$.
Another reason we need both generating functions is that moving one across a cup or a cap switches the label between $u$ and $\overline{u}$ because of the sign change in 
the dot slide relation in \cref{rels4}.
The second relation from \cref{rels4} describing how to commute a dot past a crossing implies that
\begin{align}
\begin{tikzpicture}[anchorbase,scale=1.4]
\draw[-] (0.25,.3) to (-0.25,-.3);
\draw[-] (0.25,-.3) to (-0.25,.3);
\circled{-.12,.145}{u};
\end{tikzpicture}
-\begin{tikzpicture}[anchorbase,scale=1.4]
\draw[-] (0.25,.3) to (-0.25,-.3);
\draw[-] (0.25,-.3) to (-0.25,.3);
\circled{.12,-.145}{u};
\end{tikzpicture}
&=
\:\begin{tikzpicture}[anchorbase,scale=1.4]
 \draw[-] (0,-.3) to (0,.3);
\draw[-] (-.3,-.3) to (-0.3,.3);
\circled{0,-.15}{u};
\circled{-.3,.15}{u};
\end{tikzpicture}
\:-\:\begin{tikzpicture}[anchorbase,scale=1.4]
\draw[-] (-0.15,-.3) to[out=90,in=180] (0,-.05) to[out=0,in=90] (0.15,-.3);
 \draw[-] (-0.15,.3) to[out=-90,in=180] (0,.05) to[out=0,in=-90] (0.15,.3);
\circled{-.12,.15}{u};
\circled{.12,-.15}{u};
\end{tikzpicture}\;,
\label{rels10}&
\begin{tikzpicture}[anchorbase,scale=1.4]
\draw[-] (0.25,.3) to (-0.25,-.3);
\draw[-] (0.25,-.3) to (-0.25,.3);
\circled{-.12,-.145}{u};
\end{tikzpicture}
-\begin{tikzpicture}[anchorbase,scale=1.4]
\draw[-] (0.25,.3) to (-0.25,-.3);
\draw[-] (0.25,-.3) to (-0.25,.3);
\circled{.12,.145}{u};
\end{tikzpicture}
&=
\:\begin{tikzpicture}[anchorbase,scale=1.4]
\draw[-] (0,-.3) to (0,.3);
\draw[-] (-.3,-.3) to (-0.3,.3);
\circled{0,.15}{u};
\circled{-.3,-.15}{u};
\end{tikzpicture}\:-\:\begin{tikzpicture}[anchorbase,scale=1.4]
\draw[-] (-0.15,-.3) to[out=90,in=180] (0,-.05) to[out=0,in=90] (0.15,-.3);
\draw[-] (-0.15,.3) to[out=-90,in=180] (0,.05) to[out=0,in=-90] (0.15,.3);
\circled{-.12,-.15}{u};
\circled{.12,.15}{u};
\end{tikzpicture}\:,\\
\begin{tikzpicture}[anchorbase,scale=1.4]
\draw[-] (0.25,.3) to (-0.25,-.3);
\draw[-] (0.25,-.3) to (-0.25,.3);
\circledbar{-.12,.145}{u};
\end{tikzpicture}
-\begin{tikzpicture}[anchorbase,scale=1.4]
\draw[-] (0.25,.3) to (-0.25,-.3);
\draw[-] (0.25,-.3) to (-0.25,.3);
\circledbar{.12,-.145}{u};
\end{tikzpicture}
&=
\:\begin{tikzpicture}[anchorbase,scale=1.4]
\draw[-] (-0.15,-.3) to[out=90,in=180] (0,-.05) to[out=0,in=90] (0.15,-.3);
\draw[-] (-0.15,.3) to[out=-90,in=180] (0,.05) to[out=0,in=-90] (0.15,.3);
\circledbar{-.12,.15}{u};
\circledbar{.12,-.15}{u};
\end{tikzpicture}
\:-\;
\begin{tikzpicture}[anchorbase,scale=1.4]
\draw[-] (0,-.3) to (0,.3);
\draw[-] (-.3,-.3) to (-0.3,.3);
\circledbar{0,-.15}{u};
\circledbar{-.3,.15}{u};
\end{tikzpicture},
\label{rels11}&
\begin{tikzpicture}[anchorbase,scale=1.4]
\draw[-] (0.25,.3) to (-0.25,-.3);
\draw[-] (0.25,-.3) to (-0.25,.3);
\circledbar{-.12,-.145}{u};
\end{tikzpicture}
-\begin{tikzpicture}[anchorbase,scale=1.4]
\draw[-] (0.25,.3) to (-0.25,-.3);
\draw[-] (0.25,-.3) to (-0.25,.3);
\circledbar{.12,.145}{u};
\end{tikzpicture}
&=
\:\begin{tikzpicture}[anchorbase,scale=1.4]
 \draw[-] (-0.15,-.3) to[out=90,in=180] (0,-.05) to[out=0,in=90] (0.15,-.3);
 \draw[-] (-0.15,.3) to[out=-90,in=180] (0,.05) to[out=0,in=-90] (0.15,.3);
\circledbar{-.12,-.15}{u};
\circledbar{.12,.15}{u};
\end{tikzpicture}\:-\:\begin{tikzpicture}[anchorbase,scale=1.4]
\draw[-] (0,-.3) to (0,.3);
\draw[-] (-.3,-.3) to (-0.3,.3);
\circledbar{0,.15}{u};
\circledbar{-.3,-.15}{u};
\end{tikzpicture}\:.
\end{align}
See \cite[Lem.~2.4]{BWWnilBrauer}, where these identities are justified.

Let $\Lambda$ be the algebra of symmetric functions over $\kk$.
It is freely generated by either the
elementary symmetric functions $e_r\:(r \geq 1)$ or the complete symmetric functions
$h_r\:(r \geq 1)$, and $e_0 = h_0 \coloneq 1$.
We view $\Lambda$ as a graded algebra so that $e_r$ and $h_r$ are of degree $2r$.
As usual when working with symmetric functions, we use generating functions, setting
\begin{align}
e(u) &\coloneq \sum_{r \geq 0} e_r u^{-r},&
h(u) &\coloneq \sum_{r \geq 0} h_r u^{-r},
\end{align}
viewed as elements of $1+u^{-1}\Lambda \llbracket u^{-1} \rrbracket$
for a formal variable $u$.
Then we have that $h(u) = e(-u)^{-1}$.
Let $\Gamma$ be the subalgebra of 
$\Lambda$ generated
by Schur's $q$-functions $q_r\:(r \geq 1)$, which are defined by
\begin{equation}\label{qfunc}
q(u) = \sum_{r \geq 0} q_r u^{-r} \coloneq e(u) h(u).
\end{equation}
As an algebra, $\Gamma$ is freely generated by
$q_{2r-1}\:(r \geq 1)$.
It is known that $\End_{\NB_t}(\one)$ is isomorphic to $\Gamma$
via an explicit isomorphism which takes $q_r \in \Gamma$ to
$2(-1)^{t+1} 
\begin{tikzpicture}[NB,baseline=-2.5mm]
\draw (0,-.15) circle (.2);
\multcloseddot{0.2,-0.15}{west}{r};
\end{tikzpicture}
$
for $r \geq 1$; see \cite[Cor.~5.4]{BWWnilBrauer}.
We denote the image of $f \in \Gamma$ under this isomorphism simply by the bubble $\ \Bubble{f}\ $.

The morphism space $\Hom_{\NB_t}(B^{\star n}, B^{\star m})$
can be made into a $(\Gamma,\Gamma)$-bimodule with the left (resp., right) action of $f \in \Gamma$ being by horizontal composition on the left (resp., right) with $\ \Bubble{f}\ $.
The two actions are related by the identity
\begin{equation}
\begin{tikzpicture}[NB,anchorbase]
\node at (-.7,.4) {$\Bubble{q(u)}$};
\draw (0,0) to (0,.8);
\circled{0,.22}{u};
\circled{0,.58}{u};
\end{tikzpicture}
=
\begin{tikzpicture}[NB,anchorbase]
\node at (.7,.4) {$\Bubble{q(u)}$};
\draw (0,0) to (0,.8);
\circledbar{0,.22}{u};
\circledbar{0,.58}{u};
\end{tikzpicture}\label{popular}
\end{equation}
from \cite[Th.~3.3]{BWWiquantum}.

The {\em Basis Theorem} for $\NB_t$
proved in \cite[Th.~5.1]{BWWnilBrauer} shows that
each morphism space $\Hom_{\NB_t}(B^{\star n}, B^{\star m})$ is free as a right $\Gamma$-module 
with a basis given by certain reduced dotted nil-Brauer diagrams.

\subsection{Primitive idempotents and a straightening rule}
A thick string $\,\begin{tikzpicture}[NB,anchorbase]
\draw[ultra thick] (0,.2) to (0,-.2)\botlabel{n};
\end{tikzpicture}\,$
labelled by $n$ indicates $n$ parallel thin strings, i.e., it is the identity endomorphism of $B^{\star n}$.
For $\alpha = (\alpha_1,\dots,\alpha_n) \in \N^n$, let
$$
\begin{tikzpicture}[NB,anchorbase,scale=1]
\draw[ultra thick] (0,.4) to (0,-.4)\botlabel{n};
\multcloseddot{0,0}{west}{\alpha};
\end{tikzpicture}
\coloneq
\begin{tikzpicture}[NB,anchorbase,scale=1]
\draw[semithick,-] (-0.2,.4) to (-0.2,-.4);
\draw[semithick,-] (0.4,.4) to (0.4,-.4);
\draw[semithick,-] (1.2,.4) to (1.2,-.4);
\node at (.65,0) {$\scriptstyle .$};
\node at (.8,0) {$\scriptstyle .$};
\node at (.95,0) {$\scriptstyle .$};
\multcloseddot{-0.2,0}{east}{\alpha_1\!};
\multcloseddot{0.4,0}{east}{\alpha_2\!};
\multcloseddot{1.2,0}{west}{\!\alpha_n};
\end{tikzpicture}\ .
$$
We use merges and splits
whenever it is necessary to convert a thick string into parallel thinner strings. For example, the two-fold merge
$\begin{tikzpicture}[NB,anchorbase,scale=.8]
\draw[-,line width=1pt] (0.28,-.3)\botlabel{b} to (0.08,0.04);
\draw[-,line width=1pt] (-0.12,-.3) \botlabel{a}to (0.08,0.04);
\draw[-,line width=2pt] (0.08,.4)\toplabel{a+b} to (0.08,0);
\end{tikzpicture}$
and the two-fold split
$\begin{tikzpicture}[NB,anchorbase,scale=.8]
\draw[-,line width=2pt] (0.08,-.3)\botlabel{a+b} to (0.08,0.04);
\draw[-,line width=1pt] (0.28,.4) \toplabel{b}to (0.08,0);
\draw[-,line width=1pt] (-0.12,.4)\toplabel{a} to (0.08,0);
\end{tikzpicture}$
are both simply equal to the identity endomorphism
$\id_{B^{\star(a+b)}}$.
The crossing of two thick strings denotes the minimal length composition of crossings of thin strings:
$$\begin{tikzpicture}[NB,baseline=-1.5pt,scale=.9]
\draw [ultra thick] (-.3,-.4)\botlabel{a} to (.3,.4);
\draw [ultra thick] (-.3,0.4) to (.3,-.4)\botlabel{b};
\end{tikzpicture}
=
\begin{tikzpicture}[NB,baseline=-1.5pt,scale=.9]
\draw [semithick,-] (-.3,-.4) to (.45,.4);
\draw [semithick,-] (-.45,-.4) to (.3,.4);
\draw [semithick,-] (-.6,-.4) to (0.15,.4);
\draw [semithick,-] (-.3,0.4) to (.3,-.4);
\draw [semithick,-] (-.6,0.4) to (0,-.4);
\draw [semithick,-] (-.45,0.4) to (.15,-.4);
\draw [semithick,-] (-.15,0.4) to (.45,-.4);
\stringlabel{-.45,-.55}{a};
\stringlabel{.3,-.55}{b};
\end{tikzpicture}\:.$$
We draw a cross $\begin{tikzpicture}[NB,centerzero]
\draw[ultra thick] (0,.25) to (0,-.25)\botlabel{n};
\cross{0,0};
\end{tikzpicture}$ on a string of thickness $n$
to indicate the composition of thin crossings
according to a reduced expression for the longest element of the symmetric group $S_n$.
The braid and pitchfork relations mean that crosses can be moved freely around strings, and we will do that without comment subsequently.

The following identities are established in
\cite[Cor.~3.5, Lem.~4.2, Cor.~4.3]{BWWiquantum}, the third being a consequence of the first two:
\begin{align}
\begin{tikzpicture}[NB,anchorbase,scale=1.1]
\draw (0.35,.3)  to [out=90,in=-90] (-.1,.9) to [out=90,in=180] (.1,1.1);
\draw (-.15,.3)  to [out=90,in=-90] (.3,.9) to [out=90,in=0] (.1,1.1);
\multcloseddot{.3,.9}{west}{r+1};
\end{tikzpicture}&=\begin{dcases}
\sum_{s=0}^{r-1} (-1)^s \ 
\begin{tikzpicture}[NB,anchorbase,scale=.8]
\draw (0.4,0) to[out=90, in=0] (0.1,0.5);
\draw (0.1,0.5) to[out = 180, in = 90] (-0.2,0);
\multcloseddot{.38,.2}{west}{s};
\draw (.1,.9) circle (.28);
\multcloseddot{.38,.9}{west}{r-s};
\end{tikzpicture}\!
-\ 
\begin{tikzpicture}[NB,anchorbase,scale=1]
\draw (0.4,0) to[out=90, in=0] (0.1,0.5);
\draw (0.1,0.5) to[out = 180, in = 90] (-0.2,0);
\multcloseddot{.38,.2}{west}{r};
\end{tikzpicture}&\text{if $r\equiv t \pmod{2}$}\\
\sum_{s=0}^{r-1} (-1)^s \ 
\begin{tikzpicture}[NB,anchorbase,scale=.8]
\draw (0.4,0) to[out=90, in=0] (0.1,0.5);
\draw (0.1,0.5) to[out = 180, in = 90] (-0.2,0);
\multcloseddot{.38,.2}{west}{s};
\draw (.1,.9) circle (.28);
\multcloseddot{.38,.9}{west}{r-s};
\end{tikzpicture}
&\text{if $r\not\equiv t \pmod{2}$,}
\end{dcases}\label{quiz1}\\
\begin{tikzpicture}[NB,anchorbase,scale=.9]
\draw (0.4,-.5) to (0.4,-.1) to[out=90, in=0] (0.1,0.4);
\draw (0.1,0.4) to[out = 180, in = 90] (-0.2,-0.1) to (-.2,-.5);
\draw[ultra thick] (-.5,-.5)\botlabel{n} to[out=90,in=90] (.7,-.5);
\multcloseddot{.38,.1}{west}{r};
\cross{.1,-.15};
\end{tikzpicture}&=
\begin{dcases}
(-1)^r
\begin{tikzpicture}[NB,anchorbase,scale=.9]
\draw[ultra thick] (-.4,-.5)\botlabel{n+1} to[out=90,in=90,looseness=2] (.6,-.5);
\cross{.1,.08};
\end{tikzpicture}\hspace{24mm}&\text{if $r=n$}\\
0&\text{if $0 \leq r < n$,}
\end{dcases}\label{quiz2}\\
\begin{tikzpicture}[NB,anchorbase,scale=1.2]
\draw (0.35,.3)  to [out=90,in=-90] (-.1,.9) to [out=90,in=180] (.1,1.1);
\draw (-.15,.3)  to [out=90,in=-90] (.3,.9) to [out=90,in=0] (.1,1.1);
\multcloseddot{.3,.9}{west}{r};
\draw[ultra thick] (-.4,.3)\botlabel{n} to[out=90,in=90,looseness=1.7] (.6,.3);
\cross{.1,.79};
\end{tikzpicture}&=
\begin{dcases}
(-1)^{r}
\begin{tikzpicture}[NB,anchorbase,scale=.9]
\draw[ultra thick] (-.4,-.5)\botlabel{n+1} to[out=90,in=90,looseness=2] (.6,-.5);
\cross{.1,.08};
\end{tikzpicture}\hspace{21mm}\!&\text{if $r = n+1\not\equiv t \pmod{2}$}\\
0&\text{if $0 \leq r \leq n$ or $r = n+1 \equiv t\pmod{2}$.}
\end{dcases}\label{quiz3}
\end{align}
An equivalent formulation of \cref{quiz3}, bending some strings upwards, is that
\begin{align}
\label{quiz4}
\begin{tikzpicture}[NB,anchorbase,scale=1.4]
\draw[line width=2.2pt] 
(0,.3)\botlabel{a+2+b} to (0,.605);
\multcloseddot{.08,.9}{west}{\!r};
\draw[thick] (0.02,.6) to (.6,1)\toplabel{b};
\draw[thick] (-0.02,.6) to (-.6,1)\toplabel{a};
\draw(.005,.6) to [out=60,in=0,looseness=1] (0,1) to [out=180,in=120,looseness=1] (-.005,.6);
\cross{0,.45};
\end{tikzpicture}=
\begin{tikzpicture}[NB,anchorbase,scale=1.13]
\draw (0.3,.3)  to [out=90,in=-90] (-.1,.9) to [out=90,in=180] (.1,1.1);
\draw (-.1,.3)  to [out=90,in=-90] (.3,.9) to [out=90,in=0] (.1,1.1);
\multcloseddot{.27,1}{west}{\!r};
\draw[thick] (-.45,.3)\botlabel{a} to[out=45,in=-135](.9,1.2)\toplabel{\phantom{a}};
\draw[thick] (.65,.3)\botlabel{b} to[out=135,in=-45](-.7,1.2);
\cross[80]{-.2,.51};
\cross[-80]{.4,.51};
\end{tikzpicture} &= \begin{dcases}
(-1)^{r}\ 
\begin{tikzpicture}[NB,anchorbase,scale=1.3]
\draw (0.4,.3)  to [out=100,in=80,looseness=1] (-.4,.3);
\draw[ultra thick] (0,.3)\botlabel{a+b} to (0,.9);
\cross{0,.7};
\end{tikzpicture}&\text{if $r = a+b+1\not\equiv t\pmod{2}$}\\
0&\text{otherwise,}
\end{dcases}
\end{align}
for $a,b \geq 0$ and $0 \leq r \leq a+b+1$.
Applying $\Tsym$ gives several more useful identities.

For $n \geq 0$, we define
\begin{equation}\label{endef}
\e_n \coloneq
\begin{tikzpicture}[NB,baseline=-1.5pt]
\draw[ultra thick] (0,.4) to (0,-.4)\botlabel{n};
\multcloseddot{0,-0.2}{west}{\rho_n};
\cross{0,.1};
\end{tikzpicture}\:\in \End_{\NB_t}\big(B^{\star n}\big),
\end{equation}
where $\rho_n \coloneq(n-1,\cdots,2,1,0) \in \N^n$.
This is the image of the element denoted $\e_n$ in \cite{BWWiquantum,BBE-cyclotomic} under the symmetry $\Tsym$
(and, of course, $\Tsym$ will be applied to all subsequent results involving it which are pulled from these two papers). The reason for this change in convention is that the present definition of $\e_n$ is better suited for the ibraid complex defined in \cref{sec-ibraid}, although that is another 
binary choice which could be switched.
For example:
\begin{align*}
\e_0 &= \id_\one,&
\e_1
&= 
\begin{tikzpicture}[NB,anchorbase,scale=1.4]
\draw[semithick] (0,-.4) to (0,.4);
\end{tikzpicture}\:,&
\e_2 &=
\begin{tikzpicture}[NB,anchorbase,scale=1.4]
\draw[semithick] (0.3,-.4) to (-.3,.4);
\draw[semithick] (-.3,-.4) to (0.3,.4);
\closeddot{-.15,-.2};
\end{tikzpicture}\:,&
\e_3 &=
\begin{tikzpicture}[NB,anchorbase,scale=1.4]
\draw[semithick] (0.3,-.4) to (-.3,.4);
\draw[semithick] (-.3,-.4) to (0.3,.4);
\draw[semithick] (0,.4) to[out=-45,in=90] (.3,0) to[out=-90,in=45] (0,-.4);
\closeddot{.08,-.33};
\closeddot{-.25,-.33};
\closeddot{-.14,-.19};
\end{tikzpicture}\:\;,&
\e_4 &=
\begin{tikzpicture}[NB,anchorbase,scale=1.4]
\draw[semithick] (0.3,-.4) to (-.3,.4);
\draw[semithick] (-.3,-.4) to (0.3,.4);
\draw[semithick] (.1,.4) to[out=-50,in=90,looseness=.75] (.3,.15) to[out=-90,in=35,looseness=.75] (-.1,-.4);
\draw[semithick] (-.1,.4) to[out=-35,in=90,looseness=.75] (.3,-.15) to[out=-90,in=50,looseness=.75] (.1,-.4);
\closeddot{-.26,-.345};
\closeddot{-0.03,-.345};
\closeddot{.15,-.345};
\closeddot{.07,-.25};
\closeddot{-.19,-.25};
\closeddot{-.12,-.16};
\end{tikzpicture}\:\;.
\end{align*}
The following
fundamental identity is proved in \cite[Cor.~4.4]{BWWiquantum}:
\begin{equation}\begin{tikzpicture}[NB,baseline=-1.5pt]
\draw[ultra thick] (0,.4) to (0,-.4)\botlabel{n};
\multcloseddot{0,0}{west}{\rho_n};
\cross{0,-.25};
\cross{0,.25};
\end{tikzpicture}=
\begin{tikzpicture}[NB,baseline=-1.5pt]
\draw[ultra thick] (0,.4) to (0,-.4)\botlabel{n};
\cross{0,0};
\end{tikzpicture}\ .\label{goodman}
\end{equation}
It implies that $\e_n$ is an idempotent. 

\begin{theo}[{\cite[Th.~4.21, Cor.~4.24]{BWWiquantum}}]\label{aboutidempotents}
For $n \geq 0$,
$\e_n$ is a primitive homogeneous idempotent, and any primitive homogeneous idempotent in $\NB_t$ is isomorphic to $\e_n$ for a unique $n\geq 0$.
Moreover, letting 
\begin{equation}\label{idividedpower-categorification}
B^{(n)} \coloneq q^{\binom{n}{2}}[B^{\star n}, \e_n]
\end{equation}
in the graded Karoubi envelope $\gKar(\NB_t)$ of $\NB_t$, we have that
$B^{(0)} = \one, B^{(1)} = B$, and
\begin{equation}\label{tensorproductrule}
B \star B^{(n)}
\cong 
\begin{cases}
[n+1]_q B^{(n+1)} \oplus [n]_q B^{(n-1)}&\text{if $n \equiv t \pmod{2}$}\\
[n+1]_q B^{(n+1)}&\text{if $n \not\equiv t \pmod{2}$}
\end{cases}
\end{equation}
for $n \geq 1$.
\end{theo}

We proceed to prove some further properties of the idempotents $\e_n$.

\begin{lem}\label{toosmall}
For $a,b \geq 0$, $0 \leq r \leq a+b+1$
and $0 \leq s \leq a+b+3$, we have that
\begin{align}
\begin{tikzpicture}[NB,scale=1.8,centerzero]
\draw[line width=2.1pt] (0,-.3)\botlabel{a+2+b} to (0,-.1);
\draw (0.1,0.1) to[out=90,in=90,looseness=3] (-.1,0.1);
\draw[line width=1.1pt] (-0.3,.3)\toplabel{a} to (-.3,0);
\draw[line width=1.1pt] (0.3,.3)\toplabel{b} to (.3,0);
\node[draw,fill=whitish,inner sep=1.6pt] at (0,0) {$\ \e_{a+2+b}\ $};
\multcloseddot{.08,.2}{west}{\!r};
\end{tikzpicture}
\ &=
\begin{dcases}
(-1)^{r}\ 
\begin{tikzpicture}[NB,scale=1.8,anchorbase]
\draw[line width=2.1pt] (0,-.7)\botlabel{a+2+b} to (0,-.49);
\draw (0.1,-.25) to[out=90,in=90,looseness=2] (-.1,-.25);
\draw (.1,-.25) to [out=-90,in=40] (.01,-.5);
\draw (-.1,-.25) to [out=-90,in=140] (-.01,-.5);
\draw[ultra thick] (0,.1)\toplabel{a+b} to (0,-.5);
\multcloseddot{0,-.6}{west}{\rho_{a+2+b}};
\cross{0,0};
\node at (0,-.6){$\bullet$};
\end{tikzpicture}&\text{if $r = a+b+1 \not\equiv t\pmod{2}$}\\
0&\text{otherwise},
\end{dcases}\label{riemann}\\\label{differential}
\begin{tikzpicture}[NB,scale=1.8,anchorbase]
\draw[line width=2.5pt] (0,-.8)\botlabel{a+4+b} to (0,-.5);
\draw (0.1,0.1) to[out=90,in=90,looseness=3] (-.1,0.1);
\draw (0.1,-0.4) to[out=90,in=90,looseness=3] (-.1,-0.4);
\draw[line width=1.1pt] (-0.3,.3)\toplabel{a} to (-.3,0);
\draw[line width=1.1pt] (0.3,.3)\toplabel{b} to (.3,0);
\draw[ultra thick] (-0.3,-.5) to (-.3,0);
\draw[ultra thick] (0.3,-.5) to (.3,0);
\node[draw,fill=whitish,inner sep=1.6pt] at (0,0) {$\ \e_{a+2+b}\ $};
\node[draw,fill=whitish,inner sep=1.6pt] at (0,-.5) {$\ \e_{a+4+b}\ $};
\multcloseddot{.08,-.3}{west}{\!s};
\multcloseddot{.08,.2}{west}{\!r};
\stringlabel{.47,-.24}{b+1};
\stringlabel{-.47,-.24}{a+1};
\end{tikzpicture}
&=\ 
\begin{tikzpicture}[NB,scale=1.8,anchorbase]
\draw[line width=2.5pt] (0,-.3)\botlabel{a+4+b} to (0,-.1);
\draw (0.1,0.1) to[out=90,in=90,looseness=3] (-.1,0.1);
\draw (0.3,0.1) to[out=90,in=90,looseness=2] (-.3,0.1);
\draw[line width=1.1pt] (-0.5,.5)\toplabel{a} to (-.5,0);
\draw[line width=1.1pt] (0.5,.5)\toplabel{b} to (.5,0);
\node[draw,fill=whitish,inner sep=1.6pt] at (0,0) {$\ \ \ \e_{a+4+b}\ \ \ $};
\multcloseddot{.08,.2}{west}{\!s};
\multcloseddot{.26,.3}{west}{\!r};
\end{tikzpicture}
\ =0.
\end{align}
\end{lem}

\begin{proof}
The first identity follows from \cref{quiz4} on composing on the bottom 
with $\begin{tikzpicture}[NB,centerzero]
\draw[ultra thick] (0,-.25) to (0,.25);
\multcloseddot{0,0}{west}{\rho_{a+2+b}};
\end{tikzpicture}$.
To prove the second identity, everything is zero by \cref{riemann} unless $s = a+b+3\not\equiv t \pmod{2}$,
so assume that is the case.
In view of \cref{goodman}, the expression on the right-hand side of \cref{riemann} absorbs the idempotent $\e_{a+b}$ on the top. The first equality in \cref{differential} follows using this (with $a, b, r$ replaced by $a+1,b+1,s$).
Everything is zero unless $r = a+b+1$, so assume this holds too.
Using \cref{riemann} for the cap decorated by $s$ dots and \cref{quiz4} for the cap decorated by $r$ dots gives the first of the following equalities:
$$
\begin{tikzpicture}[NB,scale=1.8,anchorbase]
\draw[line width=2.5pt] (0,-.3)\botlabel{a+4+b} to (0,-.1);
\draw (0.1,0.1) to[out=90,in=90,looseness=3] (-.1,0.1);
\draw (0.3,0.1) to[out=90,in=90,looseness=2] (-.3,0.1);
\draw[line width=1.1pt] (-0.5,.5)\toplabel{a} to (-.5,0);
\draw[line width=1.1pt] (0.5,.5)\toplabel{b} to (.5,0);
\node[draw,fill=whitish,inner sep=1.6pt] at (0,0) {$\ \ \ \e_{a+4+b}\ \ \ $};
\multcloseddot{.08,.2}{west}{\!s};
\multcloseddot{.26,.3}{west}{\!r};
\end{tikzpicture}=
\begin{tikzpicture}[NB,scale=1.4,anchorbase]
\draw[ultra thick] (0,-1) to (0,-.79);
\draw (0.1,-.55) to[out=90,in=90,looseness=2] (-.1,-.55);
\draw (.1,-.55) to [out=-90,in=40] (.01,-.8);
\draw (-.1,-.55) to [out=-90,in=140] (-.01,-.8);
\draw[ultra thick] (0,-.2)\toplabel{a+b} to (0,-.8);
\cross{0,-.3};
\draw[line width=2.5pt] (0,-1.5)\botlabel{a+4+b} to (0,-1.29);
\draw (0.1,-1.05) to[out=90,in=90,looseness=2] (-.1,-1.05);
\draw (.1,-1.05) to [out=-90,in=40] (.02,-1.3);
\draw (-.1,-1.05) to [out=-90,in=140] (-.02,-1.3);
\draw[line width=2.1pt] (0,-.79) to (0,-1.3);
\multcloseddot{0,-1.4}{west}{\rho_{a+4+b}};
\node at (0,-1.4){$\bullet$};
\end{tikzpicture}
=
\begin{tikzpicture}[NB,scale=1.8,anchorbase]
\draw[line width=2.8pt] (0,-1.5)\botlabel{a+4+b} to (0,-1.29);
\draw (0.15,-1.1) to[out=90,in=90,looseness=2] (-.15,-1.1);
\draw (.15,-1.1) to [out=-90,in=40] (.02,-1.3);
\draw (-.15,-1.1) to [out=-90,in=140] (-.02,-1.3);
\draw (.1,-.95) to [out=-90,in=40] (.02,-1.15);
\draw (-.1,-.95) to [out=-90,in=140] (-.02,-1.15);
\draw (0.1,-.95) to[out=90,in=90,looseness=2] (-.1,-.95);
\draw[ultra thick] (0,-.5)\toplabel{a+b} to (0,-1.3);
\cross{0,-.7};
\draw[line width=2.1pt] (0,-1.14) to (0,-1.3);
\multcloseddot{0,-1.4}{west}{\rho_{a+4+b}};
\node at (0,-1.4){$\bullet$};
\end{tikzpicture} = 0,
$$
the last equality following because
$\begin{tikzpicture}[anchorbase,scale=1.2]
\draw(-.4,-.4) to [out=90,in=90] (.4,-.4);
\draw(-.3,-.4) to [out=90,in=180](0,0) to [out=0,in=90] (.3,-.4);
\end{tikzpicture}=0$. This proves \cref{differential}.
\end{proof}

\begin{lem}\label{triviality}
$\begin{tikzpicture}[NB,scale=1.8,centerzero]
\draw (0.1,.4) to (-.1,0) to (-.1,-.4);
\draw (-0.1,.4) to (.1,0) to (.1,-.4);
\node[draw,fill=whitish,inner sep=1.6pt] at (0,-.06) {$\:\e_{2}\:$};
\end{tikzpicture}=0$.
\end{lem}

\begin{proof}
From the definition, we have that
$\begin{tikzpicture}[NB,scale=1.6,centerzero]
\draw (0.1,.4) to (-.1,0) to (-.1,-.4);
\draw (-0.1,.4) to (.1,0) to (.1,-.4);
\node[draw,fill=whitish,inner sep=1.6pt] at (0,-.06) {$\:\e_{2}\:$};
\end{tikzpicture}
=
\begin{tikzpicture}[NB,centerzero,scale=.8]
\draw (0.2,0) to[out=90,in=-90] (-0.2,.8);
\draw (-0.2,0) to[out=90,in=-90] (0.2,.8);
\draw (0.2,-.8) to[out=90,in=-90] (-0.2,0);
\draw (-0.2,-.8) to[out=90,in=-90] (0.2,0);
\closeddot{-.12,-.55};
\end{tikzpicture}\ ,
$
which is 0 by \cref{rels1}.
\end{proof}

\begin{lem}[Idempotent absorption]
\label{absorption}
For $a,n,b \geq 0$, we have that
\begin{align}
\begin{tikzpicture}[NB,scale=1.8,centerzero]
\draw[ultra thick] (0,-.4)\botlabel{a+n+b} to (0,-.1);
\draw[thick] (0,.4)\toplabel{n} to (0,-.1);
\draw[semithick] (-0.3,.4)\toplabel{a} to (-.3,-.1);
\draw[semithick] (0.3,.4)\toplabel{b} to (.3,-.1);
\node[draw,fill=whitish,inner sep=1.6pt] at (0,-.1) {$\ \e_{a+n+b}\ $};
\node[draw,fill=whitish,inner sep=1.6pt] at (0,.2) {$\ \scriptstyle\e_n\ $};
\end{tikzpicture}
\ &=\ 
\begin{tikzpicture}[NB,scale=1.8,centerzero]
\draw[ultra thick] (0,-.4)\botlabel{a+n+b} to (0,0);
\draw[thick] (0,.4)\toplabel{n} to (0,0);
\draw[semithick] (-0.3,.4)\toplabel{a} to (-.3,0);
\draw[semithick] (0.3,.4)\toplabel{b} to (.3,0);
\node[draw,fill=whitish,inner sep=1.6pt] at (0,0) {$\ \e_{a+n+b}\ $};
\end{tikzpicture}\ .
\end{align}
\end{lem}

\begin{proof}
It suffices to prove this in the cases $a=0,b=1$ and $a=1,b=0$; then the general case follows by induction on $a+b$.
The following proves the result in the $a=0,b=1$ case:
$$
\begin{tikzpicture}[NB,anchorbase,scale=2]
\draw[-,line width=2pt] (0.08,-.3)\botlabel{n+1} to (0.08,0.04);
\draw[-] (0.28,.4)to (0.08,0);
\draw[-,line width=1.5pt] (-0.11,.4)\toplabel{n} to (0.09,0.01);
\cross{.08,-.15};
\cross[-18]{-.05,.28};
\multcloseddot{0.04,.11}{east}{\rho_n\!};
\end{tikzpicture}=
\begin{tikzpicture}[NB,anchorbase,scale=2]
\draw[line width=2pt] (0,-.3)\botlabel{n+1} to (0,-.09);
\draw[line width=1.5pt] (0,-.1) to[out=45,in=-60] (-.2,.4)\toplabel{n};
\draw (-.01,-.1) to[out=135,in=-120] (.2,.4);
\cross[-9]{-.165,.35};\cross[-9]{-.05,.2};
\multcloseddot{-.11,.28}{east}{\rho_n\!};
\end{tikzpicture}
\stackrel{\cref{goodman}}{=}
\begin{tikzpicture}[NB,anchorbase,scale=2]
\draw[line width=2pt] (0,-.3)\botlabel{n+1} to (0,-.09);
\draw[line width=1.5pt] (0,-.1) to[out=45,in=-60] (-.2,.4)\toplabel{n};
\draw (-.01,-.1) to[out=135,in=-120] (.2,.4);
\cross[-9]{-.11,.28};
\end{tikzpicture}\ =\ 
\begin{tikzpicture}[NB,anchorbase,scale=1.8]
\draw[line width=2pt] (0,-.3)\botlabel{n+1} to (0,.4)\toplabel{\phantom{n}};
\cross{0,.05};
\end{tikzpicture}\ .
$$
The proof in the $a=1,b=0$ case is similar.
\end{proof}

Using idempotent absorption to introduce $\e_2$ just below the crossing and then applying \cref{triviality}, we obtain
\begin{align}\label{easyzero}
\begin{tikzpicture}[NB,scale=1.8,centerzero]
\draw[ultra thick] (0,-.4)\botlabel{a+2+b} to (0,-.1);
\draw (0.1,.4) to (-.1,0);
\draw (-0.1,.4) to (.1,0);
\draw[semithick] (-0.3,.4)\toplabel{a} to (-.3,0);
\draw[semithick] (0.3,.4)\toplabel{b} to (.3,0);
\node[draw,fill=whitish,inner sep=1.6pt] at (0,-.06) {$\ \e_{a+2+b}\ $};
\end{tikzpicture}
\ &=0\ 
\end{align}
for any $a,b \geq 0$.
We will use this sort of argument several times subsequently.

\begin{lem}\label{whoknows}
For $r \geq 0$, the morphism 
$\ \begin{tikzpicture}[NB,scale=2,baseline=-.3mm]
\draw (.1,-.1) to (.1,.1);
\draw (-.1,-.1) to (-.1,.1);
\draw (0.1,0.2) to [out=90,in=90,looseness=3] (-.1,0.2);
\node[draw,fill=whitish,inner sep=1.6pt] at (0,.14) {$\:\e_{2}\:$};
\multcloseddot{.08,.3}{west}{r};
\end{tikzpicture}$
is a $\Gamma$-linear combination of 
$\ \begin{tikzpicture}[NB,scale=2,baseline=-.3mm]
\draw (.1,-.1) to (.1,.1);
\draw (-.1,-.1) to (-.1,.1);
\draw (0.1,0.2) to [out=90,in=90,looseness=3] (-.1,0.2);
\node[draw,fill=whitish,inner sep=1.6pt] at (0,.14) {$\:\e_{2}\:$};
\multcloseddot{.08,.3}{west}{s};
\end{tikzpicture}$
for $0 \leq s \leq r$ with $s \not\equiv t \pmod{2}$.
\end{lem}

\begin{proof}
Attaching a crossing and a dot to the bottom of the identity \cref{quiz1} in the case that $r \equiv t \pmod{2}$
gives the identity
$$
\begin{tikzpicture}[NB,anchorbase,scale=1.1]
\draw (0.35,.3)  to [out=90,in=-90] (-.1,.9) to [out=90,in=180] (.1,1.1);
\draw (-.15,.3)  to [out=90,in=-90] (.3,.9) to [out=90,in=0] (.1,1.1);
\multcloseddot{.3,.9}{west}{r};
\closeddot{-.05,.5};
\end{tikzpicture}=
\sum_{s=0}^{r-1} (-1)^s \ 
\begin{tikzpicture}[NB,anchorbase,scale=1.1]
\draw (0.35,.3)  to [out=90,in=-90] (-.1,.9) to [out=90,in=180] (.1,1.1);
\draw (-.15,.3)  to [out=90,in=-90] (.3,.9) to [out=90,in=0] (.1,1.1);
\multcloseddot{.3,.9}{west}{\!s};
\closeddot{-.05,.5};
\draw (.8,.8) circle (.2);
\multcloseddot{1,.8}{west}{r-s};
\end{tikzpicture}\ .
$$
This shows for $r \equiv t \pmod{2}$ that
$\ \begin{tikzpicture}[NB,scale=2,baseline=-.3mm]
\draw (.1,-.1) to (.1,.1);
\draw (-.1,-.1) to (-.1,.1);
\draw (0.1,0.2) to [out=90,in=90,looseness=3] (-.1,0.2);
\node[draw,fill=whitish,inner sep=1.6pt] at (0,.14) {$\:\e_{2}\:$};
\multcloseddot{.08,.3}{west}{r};
\end{tikzpicture}$
is a $\Gamma$-linear combination of 
$\begin{tikzpicture}[NB,scale=2,baseline=-.3mm]
\draw (.1,-.1) to (.1,.1);
\draw (-.1,-.1) to (-.1,.1);
\draw (0.1,0.2) to [out=90,in=90,looseness=3] (-.1,0.2);
\node[draw,fill=whitish,inner sep=1.6pt] at (0,.14) {$\:\e_{2}\:$};
\multcloseddot{.08,.3}{west}{s};
\end{tikzpicture}$ for $0 \leq s < r$.
Now we prove the lemma by 
induction on $r$.
For the base case $r=0$, when $t=0$, the displayed identity says that the morphism is zero, and there is nothing to do when $t=1$ since 
$r$ already has the correct parity.
For the induction step, we only need to consider 
$r \equiv t \pmod{2}$, in which case the displayed identity gives a $\Gamma$-linear combination of morphisms labelled by 
$s<r$, and induction applies.
\end{proof}

\begin{lem}\label{easyslide}
For any $r \geq 0$, we have that
\begin{align}\label{easyslide1}
\begin{tikzpicture}[NB,scale=2.2,centerzero]
\draw (0,-.3) to (0,0);
\draw (-.3,-.3) to (-.3,0);
\draw (.3,-.3) to (.3,0);
\draw (.3,0) to (.3,0);
\draw (-.3,0) to (-.3,.3);
\draw (.3,0) to[out=90,in=90,looseness=3] (0,0);
\multcloseddot{.25,.2}{west}{r};
\node[draw,fill=whitish,inner sep=1.6pt] at (0,-.05) {$\ \quad\e_{3}\ \quad$};
\end{tikzpicture}\ &=\ 
\begin{tikzpicture}[NB,scale=2.2,centerzero]
\draw (0,-.3) to (0,0);
\draw (-.3,-.3) to (-.3,0);
\draw (.3,-.3) to (.3,0);
\draw (.3,0) to (.3,0);
\draw (.3,0) to (.3,.3);
\draw (-.3,0) to[out=90,in=90,looseness=3] (0,0);
\multcloseddot{-.05,.2}{west}{r};
\node[draw,fill=whitish,inner sep=1.6pt] at (0,-.05) {$\ \quad\e_{3}\ \quad$};
\end{tikzpicture}
\ +\ 
2\sum_{k=1}^{r}
\begin{tikzpicture}[NB,scale=2.2,centerzero]
\draw (0,-.3) to (0,0);
\draw (-.3,-.3) to (-.3,0);
\draw (.3,-.3) to (.3,0);
\draw (.3,0) to (.3,.3);
\draw (-.3,0) to[out=90,in=90,looseness=3] (0,0);
\multcloseddot{-.05,.2}{west}{\!r-k};
\multcloseddot{.3,.2}{west}{k};
\node[draw,fill=whitish,inner sep=1.6pt] at (0,-.05) {$\ \quad\e_{3}\ \quad$};
\end{tikzpicture}\ ,\\
\begin{tikzpicture}[NB,scale=2.2,centerzero]
\draw (0,-.3) to (0,0);
\draw (-.3,-.3) to (-.3,0);
\draw (.3,-.3) to (.3,0);
\draw (.3,0) to (.3,0);
\draw (.3,0) to (.3,.3);
\draw (-.3,0) to[out=90,in=90,looseness=3] (0,0);
\multcloseddot{-.05,.2}{west}{r};
\node[draw,fill=whitish,inner sep=1.6pt] at (0,-.05) {$\ \quad\e_{3}\ \quad$};
\end{tikzpicture}
\ &=\ 
\begin{tikzpicture}[NB,scale=2.2,centerzero]
\draw (0,-.3) to (0,0);
\draw (-.3,-.3) to (-.3,0);
\draw (.3,-.3) to (.3,0);
\draw (.3,0) to (.3,0);
\draw (-.3,0) to (-.3,.3);
\draw (.3,0) to[out=90,in=90,looseness=3] (0,0);
\multcloseddot{.25,.2}{west}{r};
\node[draw,fill=whitish,inner sep=1.6pt] at (0,-.05) {$\ \quad\e_{3}\ \quad$};
\end{tikzpicture}
\ +\ 
2\sum_{k=1}^{r} (-1)^k
\begin{tikzpicture}[NB,scale=2.2,centerzero]
\draw (0,-.3) to (0,0);
\draw (-.3,-.3) to (-.3,0);
\draw (.3,-.3) to (.3,0);
\draw (.3,0) to (.3,0);
\draw (-.3,0) to (-.3,.3);
\draw (.3,0) to[out=90,in=90,looseness=3] (0,0);
\multcloseddot{.25,.2}{west}{r-k};
\multcloseddot{-.3,.2}{west}{k};
\node[draw,fill=whitish,inner sep=1.6pt] at (0,-.05) {$\ \quad\e_{3}\ \quad$};
\end{tikzpicture}\ .
\label{easyslide2}
\end{align}
\end{lem}

\begin{proof}
Using \cref{easyzero} a couple of times, 
we have that
\begin{align*}
0&=\ 
\begin{tikzpicture}[NB,scale=2.2,centerzero]
\draw (0,-.3) to (0,0);
\draw (-.3,-.3) to (-.3,0);
\draw (.3,-.3) to (.3,0);
\draw (.3,0) to (.3,0);
\draw (0,0) to (-.3,.4);
\draw (.3,0) to[out=90,in=90,looseness=1.7] (-.3,0);
\circled{.23,.19}{u};
\node[draw,fill=whitish,inner sep=1.6pt] at (0,-.05) {$\ \quad\e_{3}\ \quad$};
\end{tikzpicture}
\ =\ 
\begin{tikzpicture}[NB,scale=2.2,centerzero]
\draw (0,-.3) to (0,0);
\draw (-.3,-.3) to (-.3,0);
\draw (.3,-.3) to (.3,0);
\draw (.3,0) to (.3,0);
\draw (0,0) to (-.3,.4);
\draw (.3,0) to[out=90,in=90,looseness=1.7] (-.3,0);
\circledbar{-.07,.28}{u};
\node[draw,fill=whitish,inner sep=1.6pt] at (0,-.05) {$\ \quad\e_{3}\ \quad$};
\end{tikzpicture}
\;\stackrel{\cref{rels11}}{=}\;
\begin{tikzpicture}[NB,scale=2.2,centerzero]
\draw (0,-.3) to (0,0);
\draw (-.3,-.3) to (-.3,0);
\draw (.3,-.3) to (.3,0);
\draw (.3,0) to (.3,0);
\draw (0,0) to (-.3,.4);
\draw (.3,0) to[out=90,in=90,looseness=1.7] (-.3,0);
\circledbar{-.25,.16}{u};
\node[draw,fill=whitish,inner sep=1.6pt] at (0,-.05) {$\ \quad\e_{3}\ \quad$};
\end{tikzpicture}+
\begin{tikzpicture}[NB,scale=2.2,centerzero]
\draw (0,-.3) to (0,0);
\draw (-.3,-.3) to (-.3,0);
\draw (.3,-.3) to (.3,0);
\draw (.3,0) to (.3,0);
\draw (-.3,0) to (-.3,.3);
\draw (.3,0) to[out=90,in=90,looseness=3] (0,0);
\circledbar{.08,.2}{u};
\circledbar{-.3,.2}{u};
\node[draw,fill=whitish,inner sep=1.6pt] at (0,-.05) {$\ \quad\e_{3}\ \quad$};
\end{tikzpicture}-
\begin{tikzpicture}[NB,scale=2.2,centerzero]
\draw (0,-.3) to (0,0);
\draw (-.3,-.4) to (-.3,0);
\draw (.3,-.3) to (.3,0);
\draw (.3,0) to (.3,0);
\draw (.3,0) to[out=90,in=20] (.15,.25) to [out=-160,in=-90,looseness=1.3](-.3,.4);
\draw (-.3,0) to[out=90,in=90,looseness=1.9] (0,0);
\circledbar{.08,.23}{u};
\circledbar{-.24,.11}{u};
\node[draw,fill=whitish,inner sep=1.6pt] at (0,-.05) {$\ \quad\e_{3}\ \quad$};
\end{tikzpicture}\\
&=\ 
\begin{tikzpicture}[NB,scale=2.2,centerzero]
\draw (0,-.3) to (0,0);
\draw (-.3,-.3) to (-.3,0);
\draw (.3,-.3) to (.3,0);
\draw (.3,0) to (.3,0);
\draw (0,0) to (.3,.4);
\draw (.3,0) to[out=90,in=90,looseness=1.7] (-.3,0);
\circledbar{-.25,.16}{u};
\node[draw,fill=whitish,inner sep=1.6pt] at (0,-.05) {$\ \quad\e_{3}\ \quad$};
\end{tikzpicture}+
\begin{tikzpicture}[NB,scale=2.2,centerzero]
\draw (0,-.3) to (0,0);
\draw (-.3,-.3) to (-.3,0);
\draw (.3,-.3) to (.3,0);
\draw (.3,0) to (.3,0);
\draw (-.3,0) to (-.3,.4);
\draw (.3,0) to[out=90,in=90,looseness=3] (0,0);
\circled{.24,.2}{u};
\circledbar{-.3,.2}{u};
\node[draw,fill=whitish,inner sep=1.6pt] at (0,-.05) {$\ \quad\e_{3}\ \quad$};
\end{tikzpicture}-
\begin{tikzpicture}[NB,scale=2.2,centerzero]
\draw (0,-.3) to (0,0);
\draw (-.3,-.3) to (-.3,0);
\draw (.3,-.3) to (.3,0);
\draw (.3,0) to (.3,0);
\draw (.3,0) to[out=90,in=20] (.15,.25) to [out=-160,in=-90,looseness=1.3](-.3,.4);
\draw (-.3,0) to[out=90,in=90,looseness=1.9] (0,0);
\circled{.25,.18}{u};
\circled{-.05,.11}{u};
\node[draw,fill=whitish,inner sep=1.6pt] at (0,-.05) {$\ \quad\e_{3}\ \quad$};
\end{tikzpicture}\ =\ 
\begin{tikzpicture}[NB,scale=2.2,centerzero]
\draw (0,-.3) to (0,0);
\draw (-.3,-.3) to (-.3,0);
\draw (.3,-.3) to (.3,0);
\draw (.3,0) to (.3,0);
\draw (-.3,0) to (-.3,.4);
\draw (.3,0) to[out=90,in=90,looseness=3] (0,0);
\circled{.24,.2}{u};
\circledbar{-.3,.2}{u};
\node[draw,fill=whitish,inner sep=1.6pt] at (0,-.05) {$\ \quad\e_{3}\ \quad$};
\end{tikzpicture}-
\begin{tikzpicture}[NB,scale=2.2,centerzero]
\draw (0,-.3) to (0,0);
\draw (-.3,-.3) to (-.3,0);
\draw (.3,-.3) to (.3,0);
\draw (.3,0) to (.3,0);
\draw (.3,0) to(.3,.4);
\draw (-.3,0) to[out=90,in=90,looseness=3] (0,0);
\circled{.3,.2}{u};
\circled{-.05,.2}{u};
\node[draw,fill=whitish,inner sep=1.6pt] at (0,-.05) {$\ \quad\e_{3}\ \quad$};
\end{tikzpicture}\ .
\end{align*}
Thus, we have proved that
$$
\begin{tikzpicture}[NB,scale=2.2,centerzero]
\draw (0,-.3) to (0,0);
\draw (-.3,-.3) to (-.3,0);
\draw (.3,-.3) to (.3,0);
\draw (.3,0) to (.3,0);
\draw (-.3,0) to (-.3,.4);
\draw (.3,0) to[out=90,in=90,looseness=3] (0,0);
\circled{.24,.2}{u};
\node[draw,fill=whitish,inner sep=1.6pt] at (0,-.05) {$\ \quad\e_{3}\ \quad$};
\pin{-.3,.2}{-.6,.2}{\frac{1}{u+x}};
\end{tikzpicture}\ =\ 
\begin{tikzpicture}[NB,scale=2.2,centerzero]
\draw (0,-.3) to (0,0);
\draw (-.3,-.3) to (-.3,0);
\draw (.3,-.3) to (.3,0);
\draw (.3,0) to (.3,0);
\draw (.3,0) to(.3,.4);
\draw (-.3,0) to[out=90,in=90,looseness=3] (0,0);
\pin{.3,.2}{.6,.2}{\frac{1}{u-x}};
\circled{-.05,.2}{u};
\node[draw,fill=whitish,inner sep=1.6pt] at (0,-.05) {$\ \quad\e_{3}\ \quad$};
\end{tikzpicture}\ .
$$
This is equivalent to each of the following:
\begin{align*}
\begin{tikzpicture}[NB,scale=2.2,centerzero]
\draw (0,-.3) to (0,0);
\draw (-.3,-.3) to (-.3,0);
\draw (.3,-.3) to (.3,0);
\draw (.3,0) to (.3,0);
\draw (-.3,0) to (-.3,.4);
\draw (.3,0) to[out=90,in=90,looseness=3] (0,0);
\circled{.24,.2}{u};
\node[draw,fill=whitish,inner sep=1.6pt] at (0,-.05) {$\ \quad\e_{3}\ \quad$};
\end{tikzpicture}&\ =\ 
\begin{tikzpicture}[NB,scale=2.2,centerzero]
\draw (0,-.3) to (0,0);
\draw (-.3,-.3) to (-.3,0);
\draw (.3,-.3) to (.3,0);
\draw (.3,0) to (.3,0);
\draw (.3,0) to(.3,.4);
\draw (-.3,0) to[out=90,in=90,looseness=3] (0,0);
\pin{.3,.2}{.6,.2}{\frac{u+x}{u-x}};
\circled{-.05,.2}{u};
\node[draw,fill=whitish,inner sep=1.6pt] at (0,-.05) {$\ \quad\e_{3}\ \quad$};
\end{tikzpicture}\ ,&
\begin{tikzpicture}[NB,scale=2.2,centerzero]
\draw (0,-.3) to (0,0);
\draw (-.3,-.3) to (-.3,0);
\draw (.3,-.3) to (.3,0);
\draw (.3,0) to (.3,0);
\draw (.3,0) to(.3,.4);
\draw (-.3,0) to[out=90,in=90,looseness=3] (0,0);
\circled{-.05,.2}{u};
\node[draw,fill=whitish,inner sep=1.6pt] at (0,-.05) {$\ \quad\e_{3}\ \quad$};
\end{tikzpicture}&\ =
\begin{tikzpicture}[NB,scale=2.2,centerzero]
\draw (0,-.3) to (0,0);
\draw (-.3,-.3) to (-.3,0);
\draw (.3,-.3) to (.3,0);
\draw (.3,0) to (.3,0);
\draw (-.3,0) to (-.3,.4);
\draw (.3,0) to[out=90,in=90,looseness=3] (0,0);
\circled{.24,.2}{u};
\pin{-.3,.2}{-.6,.2}{\frac{u-x}{u+x}};
\node[draw,fill=whitish,inner sep=1.6pt] at (0,-.05) {$\ \quad\e_{3}\ \quad$};
\end{tikzpicture}\ .
\end{align*}
Equating coefficients of $u^{-r-1}$ in the first of these identities yields \cref{easyslide1}, and equating coefficients in the second proves \cref{easyslide2}.
\end{proof}

\begin{lem}\label{reorder}
For any $r,s \geq 0$, we have that
\begin{align*}
\begin{tikzpicture}[NB,scale=2.2,centerzero]
\draw (.15,-.3) to (.15,0);
\draw (.45,-.3) to (.45,0);
\draw (-.45,-.3) to (-.45,0);
\draw (-.15,-.3) to (-.15,0);
\draw (-.45,0) to[out=90,in=90,looseness=3] (-.15,0);
\draw (.45,0) to[out=90,in=90,looseness=3] (.15,0);
\multcloseddot{.4,.2}{west}{s};
\multcloseddot{-.2,.2}{west}{r};
\node[draw,fill=whitish,inner sep=1.6pt] at (0,-.05) {$\quad\quad\e_{4}\quad\quad$};
\end{tikzpicture}\ &=\ \begin{tikzpicture}[NB,scale=2.2,centerzero]
\draw (.15,-.3) to (.15,0);
\draw (.45,-.3) to (.45,0);
\draw (-.45,-.3) to (-.45,0);
\draw (-.15,-.3) to (-.15,0);
\draw (-.45,0) to[out=90,in=90,looseness=3] (-.15,0);
\draw (.45,0) to[out=90,in=90,looseness=3] (.15,0);
\multcloseddot{.4,.2}{west}{r};
\multcloseddot{-.2,.2}{west}{s};
\node[draw,fill=whitish,inner sep=1.6pt] at (0,-.05) {$\quad\quad\e_{4}\quad\quad$};
\end{tikzpicture}.
\end{align*}
\end{lem}

\begin{proof}
Using idempotent absorption and \cref{easyslide1},
we obtain
$$
\begin{tikzpicture}[NB,scale=2.1,centerzero]
\draw (-.15,-.3) to (-.15,0);
\draw (-.45,-.3) to (-.45,0);
\draw (.15,-.3) to (.15,0);
\draw (.15,0) to (.15,0);
\draw (-.45,0) to (-.45,.3);
\draw (.45,-.3) to (.45,.3);
\draw (.15,0) to[out=90,in=90,looseness=3] (-.15,0);
\multcloseddot{.1,.2}{west}{r};
\node[draw,fill=whitish,inner sep=1.6pt] at (0,-.05) {$\ \qquad\e_{4}\ \qquad$};
\end{tikzpicture}\ =\ 
\begin{tikzpicture}[NB,scale=2.1,centerzero]
\draw (-.15,-.3) to (-.15,0);
\draw (-.45,-.3) to (-.45,0);
\draw (.15,-.3) to (.15,0);
\draw (.45,-.3) to (.45,0);
\draw (.15,0) to (.15,0);
\draw (.15,0) to (.15,.3);
\draw (.45,0) to (.45,.3);
\draw (-.45,0) to[out=90,in=90,looseness=3] (-.15,0);
\multcloseddot{-.2,.2}{west}{r};
\node[draw,fill=whitish,inner sep=1.6pt] at (0,-.05) {$\ \qquad\e_{4}\ \qquad$};
\end{tikzpicture}
\ +\ 
2\sum_{k=1}^{r}
\begin{tikzpicture}[NB,scale=2.1,centerzero]
\draw (-.15,-.3) to (-.15,0);
\draw (-.45,-.3) to (-.45,0);
\draw (.15,-.3) to (.15,0);
\draw (.15,0) to (.15,.3);
\draw (.45,-.3) to (.45,.3);
\draw (-.45,0) to[out=90,in=90,looseness=3] (-.15,0);
\multcloseddot{-.2,.2}{west}{\!r-k};
\multcloseddot{.15,.2}{west}{k};
\node[draw,fill=whitish,inner sep=1.6pt] at (0,-.05) {$\ \qquad\e_{4}\ \qquad$};
\end{tikzpicture}\ .
$$
Then we put $s$ dots onto the top-right strand and close with a cap to obtain the identity
$$
\begin{tikzpicture}[NB,scale=2,centerzero]
\draw (-.15,-.3) to (-.15,0);
\draw (-.45,-.3) to (-.45,0);
\draw (.45,-.3) to (.45,0);
\draw (.15,-.3) to (.15,0);
\draw (.15,0) to (.15,0);
\draw (-.45,0) to[out=90,in=90,looseness=2] (.45,0);
\draw (.15,0) to[out=90,in=90,looseness=3] (-.15,0);
\multcloseddot{.1,.2}{west}{r};
\multcloseddot{.43,.2}{west}{s};
\node[draw,fill=whitish,inner sep=1.6pt] at (0,-.05) {$\ \qquad\e_{4}\ \qquad$};
\end{tikzpicture}\ =\ 
\begin{tikzpicture}[NB,scale=2,centerzero]
\draw (-.15,-.3) to (-.15,0);
\draw (-.45,-.3) to (-.45,0);
\draw (.15,-.3) to (.15,0);
\draw (.45,-.3) to (.45,0);
\draw (.15,0) to (.15,0);
\draw (.15,0) to[out=90,in=90,looseness=3] (.45,0);
\draw (-.45,0) to[out=90,in=90,looseness=3] (-.15,0);
\multcloseddot{-.2,.2}{west}{r};
\multcloseddot{.4,.2}{west}{s};
\node[draw,fill=whitish,inner sep=1.6pt] at (0,-.05) {$\ \qquad\e_{4}\ \qquad$};
\end{tikzpicture}
\ +\ 
2\sum_{k=1}^{r}(-1)^k\ 
\begin{tikzpicture}[NB,scale=2,centerzero]
\draw (-.15,-.3) to (-.15,0);
\draw (-.45,-.3) to (-.45,0);
\draw (.45,-.3) to (.45,0);
\draw (.15,-.3) to (.15,0);
\draw (.15,0) to[out=90,in=90,looseness=3] (.45,0);
\draw (-.45,0) to[out=90,in=90,looseness=3] (-.15,0);
\multcloseddot{-.2,.2}{west}{\!r-k};
\multcloseddot{.4,.2}{west}{s+k};
\node[draw,fill=whitish,inner sep=1.6pt] at (0,-.05) {$\ \qquad\e_{4}\ \qquad$};
\end{tikzpicture}\ .
$$
A similar argument starting from \cref{easyslide2} shows that
$$
\begin{tikzpicture}[NB,scale=2,centerzero]
\draw (-.15,-.3) to (-.15,0);
\draw (-.45,-.3) to (-.45,0);
\draw (.45,-.3) to (.45,0);
\draw (.15,-.3) to (.15,0);
\draw (.15,0) to (.15,0);
\draw (-.45,0) to[out=90,in=90,looseness=2] (.45,0);
\draw (.15,0) to[out=90,in=90,looseness=3] (-.15,0);
\multcloseddot{.1,.2}{west}{r};
\multcloseddot{.43,.2}{west}{s};
\node[draw,fill=whitish,inner sep=1.6pt] at (0,-.05) {$\ \qquad\e_{4}\ \qquad$};
\end{tikzpicture}\ =\ 
\begin{tikzpicture}[NB,scale=2,centerzero]
\draw (-.15,-.3) to (-.15,0);
\draw (-.45,-.3) to (-.45,0);
\draw (.15,-.3) to (.15,0);
\draw (.45,-.3) to (.45,0);
\draw (.15,0) to (.15,0);
\draw (.15,0) to[out=90,in=90,looseness=3] (.45,0);
\draw (-.45,0) to[out=90,in=90,looseness=3] (-.15,0);
\multcloseddot{-.2,.2}{west}{s};
\multcloseddot{.4,.2}{west}{r};
\node[draw,fill=whitish,inner sep=1.6pt] at (0,-.05) {$\ \qquad\e_{4}\ \qquad$};
\end{tikzpicture}
\ +\ 
2\sum_{k=1}^{r}(-1)^k\ 
\begin{tikzpicture}[NB,scale=2,centerzero]
\draw (-.15,-.3) to (-.15,0);
\draw (-.45,-.3) to (-.45,0);
\draw (.45,-.3) to (.45,0);
\draw (.15,-.3) to (.15,0);
\draw (.15,0) to[out=90,in=90,looseness=3] (.45,0);
\draw (-.45,0) to[out=90,in=90,looseness=3] (-.15,0);
\multcloseddot{-.2,.2}{west}{\!s+k};
\multcloseddot{.4,.2}{west}{r-k};
\node[draw,fill=whitish,inner sep=1.6pt] at (0,-.05) {$\ \qquad\e_{4}\ \qquad$};
\end{tikzpicture}\ .
$$
Hence,
$$
\begin{tikzpicture}[NB,scale=2,centerzero]
\draw (-.15,-.3) to (-.15,0);
\draw (-.45,-.3) to (-.45,0);
\draw (.15,-.3) to (.15,0);
\draw (.45,-.3) to (.45,0);
\draw (.15,0) to (.15,0);
\draw (.15,0) to[out=90,in=90,looseness=3] (.45,0);
\draw (-.45,0) to[out=90,in=90,looseness=3] (-.15,0);
\multcloseddot{-.2,.2}{west}{r};
\multcloseddot{.4,.2}{west}{s};
\node[draw,fill=whitish,inner sep=1.6pt] at (0,-.05) {$\ \qquad\e_{4}\ \qquad$};
\end{tikzpicture}
\ +\ 
2\sum_{k=1}^{r}(-1)^k\ 
\begin{tikzpicture}[NB,scale=2,centerzero]
\draw (-.15,-.3) to (-.15,0);
\draw (-.45,-.3) to (-.45,0);
\draw (.45,-.3) to (.45,0);
\draw (.15,-.3) to (.15,0);
\draw (.15,0) to[out=90,in=90,looseness=3] (.45,0);
\draw (-.45,0) to[out=90,in=90,looseness=3] (-.15,0);
\multcloseddot{-.2,.2}{west}{\!r-k};
\multcloseddot{.4,.2}{west}{s+k};
\node[draw,fill=whitish,inner sep=1.6pt] at (0,-.05) {$\ \qquad\e_{4}\ \qquad$};
\end{tikzpicture}=
\begin{tikzpicture}[NB,scale=2,centerzero]
\draw (-.15,-.3) to (-.15,0);
\draw (-.45,-.3) to (-.45,0);
\draw (.15,-.3) to (.15,0);
\draw (.45,-.3) to (.45,0);
\draw (.15,0) to (.15,0);
\draw (.15,0) to[out=90,in=90,looseness=3] (.45,0);
\draw (-.45,0) to[out=90,in=90,looseness=3] (-.15,0);
\multcloseddot{-.2,.2}{west}{s};
\multcloseddot{.4,.2}{west}{r};
\node[draw,fill=whitish,inner sep=1.6pt] at (0,-.05) {$\ \qquad\e_{4}\ \qquad$};
\end{tikzpicture}
\ +\ 
2\sum_{k=1}^{r}(-1)^k\ 
\begin{tikzpicture}[NB,scale=2,centerzero]
\draw (-.15,-.3) to (-.15,0);
\draw (-.45,-.3) to (-.45,0);
\draw (.45,-.3) to (.45,0);
\draw (.15,-.3) to (.15,0);
\draw (.15,0) to[out=90,in=90,looseness=3] (.45,0);
\draw (-.45,0) to[out=90,in=90,looseness=3] (-.15,0);
\multcloseddot{-.2,.2}{west}{\!s+k};
\multcloseddot{.4,.2}{west}{r-k};
\node[draw,fill=whitish,inner sep=1.6pt] at (0,-.05) {$\ \qquad\e_{4}\ \qquad$};
\end{tikzpicture}\!\!.
$$
The lemma follows from this identity using induction on $r$.
\end{proof}

\begin{theo}\label{saturdaynight}
Suppose that $n \geq 0$ and let $b \coloneq 2n+t-1$.
As a right $\Gamma$-module, the space $\Hom_{\NB_t}(B^{\star 2n},\one) \e_{2n}$
is generated by the morphisms
$$
\begin{tikzpicture}[NB,scale=3,centerzero]
\draw[ultra thick] (0,-.2)\botlabel{2n} to (0,0);
\draw (-1,0) to[out=90,in=90,looseness=3] (-.7,0);
\multcloseddot{-.75,.2}{west}{\!b+2\lambda_1};
\multcloseddot{-.2,.2}{west}{\!b+2\lambda_2};
\multcloseddot{.95,.2}{west}{\!b+2\lambda_n};
\draw (-.45,0) to[out=90,in=90,looseness=3] (-.15,0);
\draw (.7,0) to[out=90,in=90,looseness=3] (1,0);
\node at (.32,.1) {$\cdots$};
\node[draw,fill=whitish,inner sep=1.6pt] at (0,-.05) {$\qquad\qquad\qquad\quad\e_{2n}\quad\qquad\qquad\qquad$};
\end{tikzpicture}
$$
for all $\lambda \in \Par_n$.
\end{theo}

\begin{proof}
Let $\operatorname{S}(n)$ be a set of 
reduced string diagrams, each with
$n$ caps with endpoints lying on a horizontal line at the bottom of the picture,
which are representatives for the
perfect matchings of $2n$ points.
Let $\operatorname{C}(n) \subseteq \operatorname{S}(n)$ be the subset consisting of all crossingless matchings.
Let
$M_0 \in \operatorname{C}(n)$ be the crossingless
matching consisting of $n$ caps placed side by side. 
For $M \in
\operatorname{S}(n)$ and $r_1,\dots,r_n \geq 0$, 
let $M(x_1^{r_1}\cdots x_n^{r_n}) \in \Hom_{\NB_t}(B^{\star 2n},\one)$ be the morphism obtained from $M$ by
putting $r_i$ dots at a distinguished point which is 
close to the bottom right endpoint of the $i$th cap for each $i=1,\dots,n$, ordering the bottom right endpoints of the $n$ caps in $M$ from left to right.

\medskip
\noindent
{\underline{Claim 1}:}
{\em For any crossingless matching $M \in \operatorname{C}(n)$,
the morphism $M(x_1^{r_1} \cdots x_n^{r_n}) \e_{2n}$
can be written as a $\kk$-linear combination of
morphisms $M_0(x_1^{r'_1} \cdots x_n^{r'_n}) \e_{2n}$
for $r'_1,\dots,r'_n \geq 0$.}

\medskip
\noindent
{\underline{Proof}:}
We define the {\em nesting number} of a cap in a crossingless matching $M\in \operatorname{C}(n)$ to be the number of caps above it separating it from the outermost 2-cell. We define the nesting number of $M$ itself to be the sum of the nesting numbers of all of its caps.
The crossingless matching $M_0$ is the unique crossingless matching of nesting number 0.
Arguing by induction on nesting number, 
it suffices to show for $M \in \operatorname{C}(n) - \{M_0\}$
that $M(x_1^{r_1} \cdots x_n^{r_n}) \e_{2n}$
can be written as a $\kk$-linear combination
of morphisms
$M'(x_1^{r'_1} \cdots x_n^{r'_n}) \e_{2n}$
for $M' \in \operatorname{C}(n)$ with nesting number
that is strictly smaller than the nesting number of $M$.
To prove this, consider the caps in $M$ with the greatest nesting number. Amongst those, the leftmost one
in $M(x_1^{r_1} \cdots x_n^{r_n}) \e_{2n}$
must be in a configuration which is locally of the form
$$
\begin{tikzpicture}[NB,scale=3.5,centerzero]
\draw (-.2,0) to[out=90,in=90,looseness=3.5] (0,0);
\draw (.2,0) to[out=90,in=90,looseness=3.5] (.4,0);
\draw (.8,0) to[out=90,in=90,looseness=3.5] (1,0);
\draw (-.4,0) to[out=90,in=90,looseness=.9] (1.2,0);
\draw[ultra thick] (0.4,-.15)\botlabel{2n} to (0.4,0);
\node at (.7,.1) {$\dots$};
\node at (-.55,.1) {$\dots$};
\node at (1.35,.1) {$\dots$};
\node at (.4,.56) {$\vdots$};
\node[draw,fill=whitish,inner sep=2pt] at (.4,-.02) {$\qquad\qquad\qquad\qquad \e_{2n}\qquad\qquad\qquad\qquad$};
\multcloseddot{1.135,.18}{west}{\!r_{i+j+1}};
\multcloseddot{-.015,.12}{west}{\!r_{i}};
\multcloseddot{.385,.12}{west}{\!r_{i+1}};
\multcloseddot{.985,.12}{west}{\!r_{i+j}};
\end{tikzpicture}
$$
for some $j \geq 0$.
Using idempotent absorption to introduce an $\e_3$ on the left, then \cref{easyslide1}, then idempotent absorption to remove the $\e_3$, this can be rewritten as
$$
\begin{tikzpicture}[NB,scale=3.2,centerzero]
\draw (-.2,0) to[out=90,in=90,looseness=3.5] (-.4,0);
\draw (.2,0) to[out=90,in=90,looseness=3.5] (.4,0);
\draw (.8,0) to[out=90,in=90,looseness=3.5] (1,0);
\draw (0,0) to[out=90,in=90,looseness=1.05] (1.2,0);
\draw[ultra thick] (0.4,-.15)\botlabel{2n} to (0.4,0);
\node at (.7,.1) {$\dots$};
\node at (-.52,.1) {$\dots$};
\node at (1.35,.1) {$\dots$};
\node at (.6,.5) {$\vdots$};
\node[draw,fill=whitish,inner sep=2pt] at (.4,-.02) {$\qquad\qquad\quad\qquad\e_{2n}\qquad\quad\qquad\qquad$};
\multcloseddot{1.135,.18}{west}{\!r_{\!i+j+1}};
\multcloseddot{-.215,.12}{west}{\!r_{\!i}};
\multcloseddot{.385,.12}{west}{\!r_{\!i+1}};
\multcloseddot{.985,.12}{west}{\!\!r_{\!i+j}};
\end{tikzpicture}
+2\sum_{k=1}^{r_i}(-1)^k
\begin{tikzpicture}[NB,scale=3.2,centerzero]
\draw (-.2,0) to[out=90,in=90,looseness=3.5] (-.4,0);
\draw (.2,0) to[out=90,in=90,looseness=3.5] (.4,0);
\draw (.8,0) to[out=90,in=90,looseness=3.5] (1,0);
\draw (0,0) to[out=90,in=90,looseness=1.05] (1.2,0);
\draw[ultra thick] (0.4,-.15)\botlabel{2n} to (0.4,0);
\node at (.7,.1) {$\dots$};
\node at (-.52,.1) {$\dots$};
\node at (1.35,.1) {$\dots$};
\node at (.6,.5) {$\vdots$};
\node[draw,fill=whitish,inner sep=2pt] at (.4,-.02) {$\qquad\qquad\quad\qquad\e_{2n}\quad\qquad\qquad\qquad$};
\multcloseddot{1.135,.18}{west}{\!r_{\!i+j+1}+k};
\multcloseddot{-.215,.12}{west}{\!r_{\!i}-k};
\multcloseddot{.385,.12}{west}{\!r_{\!i+1}};
\multcloseddot{.985,.12}{west}{\!\!r_{\!i+j}};
\end{tikzpicture}\!\!\!\!.
$$
These crossingless matchings have nesting number that is
strictly smaller than that of $M$. So the claim is proved.

\medskip
\noindent
{\underline{Claim 2}:}
{\em The space
$\Hom_{\NB_t}(B^{\star 2n},\one) \e_{2n}$ is generated as a
right $\Gamma$-module 
by the morphisms $M_0(x_1^{r_1} \cdots x_n^{r_n}) \e_{2n}$ for
$r_1,\dots,r_n \geq 0$.}

\medskip
\noindent
{\underline{Proof}:}
The Basis Theorem (\cite[Th.~5.1]{BWWnilBrauer})
implies that
the morphisms $M(x_1^{r_1} \cdots x_n^{r_n})$
for all $M\in \operatorname{S}(n)$ and $r_1,\dots,r_n \geq 0$ give a basis\footnote{Actually, we only need the spanning part of this assertion, which is much easier to prove than the linear independence.} for
$\Hom_{\NB_t}(B^{\star 2n},\one)$ as a 
free right $\Gamma$-module.  Using this and
Claim 1, it therefore suffices to show for any $M \in \operatorname{S}(n)$
and $r_1,\dots,r_n \geq 0$ that
$M(x_1^{r_1} \cdots x_n^{r_n})\e_{2n}$ can be written as a $\Gamma$-linear combination of the morphisms
$M'(x_1^{r'_1} \cdots x_n^{r'_n}) \e_{2n}$
for crossingless matchings $M' \in \operatorname{C}(n)$.
Arguing by induction on the number of crossings, this follows if we can show that 
$M(x_1^{r_1} \cdots x_n^{r_n})\e_{2n}$
can be written as a $\Gamma$-linear combination of
the morphisms
$M'(x_1^{r'_1} \cdots x_n^{r'_n}) \e_{2n}$
for $M' \in \operatorname{S}(n)$
with strictly fewer crossings than $M$
and $r_1',\dots,r'_n \geq 0$.
The string diagram $M(x_1^{r_1} \cdots x_n^{r_n}) \e_{2n}$
in the neighborhood of a lowest crossing looks like
$$
\begin{tikzpicture}[NB,scale=2.8,centerzero]
\draw (-.7,.6) to[out=0,in=90,looseness=1] (.7,0);
\draw (.7,.6) to[out=180,in=90,looseness=1] (-.7,0);
\draw[ultra thick] (0,-.2)\botlabel{2n} to (0,0);
\draw[dotted](-.7,.6) to (-.9,.6);
\draw[dotted](.7,.6) to (.9,.6);
\node at (1,.3) {$\dots$};
\node at (-1,.3) {$\dots$};
\draw[thick] (0,0) to (0,.2);
\stringlabel{.09,.09}{2m};
\node[draw,fill=whitish,inner sep=1.6pt] at (0,-.06) {$\qquad\qquad\qquad\quad\qquad\qquad\qquad\e_{2n}\qquad\qquad\qquad\quad\qquad\qquad\qquad$};
\node[draw,fill=whitish,inner sep=1.6pt] at (0,.27) {$ N(x_1^{s_1}\cdots x_m^{s_m})$};
\multcloseddot{-.68,.15}{east}{r};
\multcloseddot{.68,.15}{west}{s};
\node at (0,.75) {$\vdots$};
\end{tikzpicture}
$$
for some $0 \leq m \leq n-1$, $r,s,s_1,\dots,s_m \geq 0$, 
and a crossingless matching $N \in \operatorname{C}(m)$.
Let $N_0 \in \operatorname{C}(m)$ be the crossingless matching consisting of $m$ caps placed side by side.
By idempotent absorption and Claim 1 (with $n$ replaced by $m$), we can expand this morphism as a $\kk$-linear combination
of 
$$
\begin{tikzpicture}[NB,scale=2.8,centerzero]
\draw (-.7,.6) to[out=0,in=90,looseness=1] (.7,0);
\draw (.7,.6) to[out=180,in=90,looseness=1] (-.7,0);
\draw[ultra thick] (0,-.2)\botlabel{2n} to (0,0);
\draw[dotted](-.7,.6) to (-.9,.6);
\draw[dotted](.7,.6) to (.9,.6);
\node at (1,.3) {$\dots$};
\node at (-1,.3) {$\dots$};
\draw[thick] (0,0) to (0,.2);
\stringlabel{.09,.09}{2m};
\node[draw,fill=whitish,inner sep=1.6pt] at (0,-.06) {$\qquad\qquad\qquad\quad\qquad\qquad\qquad\e_{2n}\qquad\qquad\qquad\quad\qquad\qquad\qquad$};
\node[draw,fill=whitish,inner sep=1.6pt] at (0,.27) {$ N_0(x_1^{s'_1}\cdots x_m^{s'_m})$};
\multcloseddot{-.68,.15}{east}{r};
\multcloseddot{.68,.15}{west}{s};
\node at (0,.75) {$\vdots$};
\end{tikzpicture}
$$
for $s_1',\dots,s_m' \geq 0$. 
Then, to each of these morphisms, we apply \cref{easyslide1} $m$ times to expand further as a linear combination of morphisms
$$
\begin{tikzpicture}[NB,scale=2.8,centerzero]
\draw (-.7,.6) to[out=0,in=90,looseness=1] (.7,0);
\draw (.7,.6) to[out=180,in=90,looseness=1] (.2,0);
\draw[ultra thick] (0,-.2)\botlabel{2n} to (0,0);
\draw[dotted](-.7,.6) to (-.9,.6);
\draw[dotted](.7,.6) to (.9,.6);
\node at (1,.3) {$\dots$};
\node at (-1.2,.3) {$\dots$};
\draw[thick] (-.45,0) to (-.45,.2);
\stringlabel{-.36,.09}{2m};
\node[draw,fill=whitish,inner sep=1.6pt] at (0,-.06) {$\qquad\qquad\qquad\quad\qquad\qquad\qquad\e_{2n}\qquad\qquad\qquad\quad\qquad\qquad\qquad$};
\node[draw,fill=whitish,inner sep=1.6pt] at (-.45,.27) {$ N_0(x_1^{s_1''}\cdots x_m^{s_m''})$};
\multcloseddot{.22,.15}{east}{r'};
\multcloseddot{.68,.15}{west}{s};
\node at (.35,.75) {$\vdots$};
\end{tikzpicture}
$$
for $r',s_1'',\dots,s_m'' \geq 0$.
Now there are no caps in the 2-cell immediately below the lowest crossing.
Then we commute the $r'+s$ dots upwards past this crossing. The term in which all dots have commuted past the crossing is 0 by \cref{easyzero}.
All of the other terms produced have one fewer crossing. 
In each of these terms, apply the straightening procedure from the
proof of \cite[Th.~5.1]{BWWnilBrauer} to the diagram above $\e_{2n}$.
This expresses it as a right $\Gamma$-linear combination of the chosen
reduced dotted diagrams without increasing the number of crossings, proving the claim.

\medskip
Finally, we can prove the theorem.
By Claim 2, 
$\Hom_{\NB_t}(B^{\star 2n},\one) \e_{2n}$ is spanned
by $M_0(x_1^{r_1} \cdots x_n^{r_n}) \e_{2n}$ for
all $r_1,\dots,r_n \geq 0$.
By \cref{whoknows} and idempotent absorption, we deduce that
$\Hom_{\NB_t}(B^{\star 2n},\one) \e_{2n}$ is spanned
by $M_0(x_1^{r_1} \cdots x_n^{r_n}) \e_{2n}$ for
all $r_1,\dots,r_n \geq 0$ with $r_1,\dots,r_n \not\equiv t \pmod{2}$.
By \cref{toosmall}, 
$M_0(x_1^{r_1} \cdots x_n^{r_n}) \e_{2n}$ is zero unless
$r_1,\dots,r_n \geq b$. Using that $b \not\equiv t \pmod{2}$, it follows that
$\Hom_{\NB_t}(B^{\star 2n},\one) \e_{2n}$ is spanned
by $M_0(x_1^{b+2\lambda_1} \cdots x_n^{b+2\lambda_n}) 
\e_{2n}$ for 
all $\lambda_1,\dots,\lambda_n \geq 0$.
Finally, we use \cref{reorder} 
and idempotent absorption to see that 
we can restrict to $\lambda$ with $\lambda_1\geq \cdots \geq \lambda_n$, i.e., $\lambda \in \Par_n$.
\end{proof}

\begin{rem}\label{sazorak}
Results proved later in the article imply 
that the spanning set in \cref{saturdaynight}
is actually a basis for
$\Hom_{\NB_t}(B^{\star 2n},\one) \e_{2n}$
as a free right $\Gamma$-module; see \cref{rorysball}.
\end{rem}

\subsection{Cyclotomic quotients}
By \cite[Lem.~2.1]{BBE-cyclotomic}, we have that $\Lambda = \Gamma \otimes \Lambda^{[2]}$ where $\Lambda^{[2]}$ is the subalgebra of $\Lambda$ generated freely
by the symmetric functions
$e_r^{[2]}\:(r \geq 1)$ defined from
\begin{align}
e^{[2]}(u) &=\sum_{r \geq 0} (-1)^r e_r^{[2]} u^{-2r} \coloneq e(u) e(-u).
\end{align}
It is natural to consider the thickened nil-Brauer category $\NB_t^{[2]} \coloneq \NB_t \otimes \Lambda^{[2]}$, which is a $\Lambda^{[2]}$-linear category.
In the thickened category, 
$\End_{\NB_t^{[2]}}(\one)$ is identified with the full algebra $\Lambda$ of symmetric functions; hence, the bubble notation
$\ \Bubble{f}\ $ can be extended to include
all $f \in \Lambda$.
To illustrate this notation, in $\NB_t^{[2]}$, we have that
\begin{align}
\begin{tikzpicture}[NB,anchorbase]
\node at (-.7,.4) {$\Bubble{e(u)}$};
\draw (0,0) to (0,.8);
\circled{0,.4}{u};
\end{tikzpicture}
&=
\begin{tikzpicture}[NB,anchorbase]
\node at (.7,.4) {$\Bubble{e(u)}$};
\draw (0,0) to (0,.8);
\circledbar{0,.4}{u};
\end{tikzpicture},&
\begin{tikzpicture}[NB,anchorbase]
\node at (-.7,.4) {$\Bubble{h(u)}$};
\draw (0,0) to (0,.8);
\circled{0,.4}{u};
\end{tikzpicture}
&=
\begin{tikzpicture}[NB,anchorbase]
\node at (.7,.4) {$\Bubble{h(u)}$};
\draw (0,0) to (0,.8);
\circledbar{0,.4}{u};
\end{tikzpicture}.
\label{popularity}
\end{align} 
These identities are deduced from \cref{popular} in \cite[Lem.~2.8]{BBE-cyclotomic}.

The Basis Theorem extends immediately to the thickened nil-Brauer category:
each morphism space
$\Hom_{\NB_t^{[2]}}(B^{\star n}, B^{\star m})$ 
is free as a right $\Lambda$-module 
with a basis given by reduced dotted nil-Brauer diagrams.
\medskip
\begin{center}
\fbox{
\begin{minipage}{0.92\textwidth}
We assume from now on that we are given $l \geq 0$
with $l \equiv t \pmod{2}$. Let $m \coloneq (l-t)/2$.
\end{minipage}
}
\end{center}
\medskip
\begin{defin}\label{cyclonilbrauerdef}
Let $\catI_l$ be the left tensor ideal of $\NB_t^{[2]}$ generated
by the morphisms
$\ \Bubble{e_{r}}\ $ for $r > l$ and
the morphism
\begin{equation}
\frac{1}{2}\left(\displaystyle\Bubble{e_l}\:
\begin{tikzpicture}[NB,anchorbase]
\draw[semithick,-] (0,-.3) to (0,.5);
\end{tikzpicture}
\:+\:
\begin{tikzpicture}[NB,anchorbase]
\draw[semithick,-] (0,-.3) to (0,.5);
\end{tikzpicture}\:\Bubble{e_l}\right)
=
\sum_{r=0}^l
\Bubble{e_{l-r}}
\begin{tikzpicture}[NB,anchorbase]
\node at (.18,.1) {$\scriptstyle r$};
\closeddot{0,.1};
\draw[semithick,-] (0,-.3) to (0,.5);
\end{tikzpicture}=\sum_{r=0}^l (-1)^r
\begin{tikzpicture}[NB,anchorbase]
\node at (.18,.1) {$\scriptstyle r$};
\closeddot{0,.1};
\draw[semithick,-] (0,-.3) to (0,.5);
\end{tikzpicture}\Bubble{e_{l-r}}\:.\label{cyclorel}
\end{equation}
The equalities in \cref{cyclorel} are proved in 
\cite[Cor.~2.9]{BBE-cyclotomic}.
The {\em cyclotomic nil-Brauer category} $\CNB_l$
is the quotient $\NB_t^{[2]} \big/\,\catI_l$.
According to this definition, $\CNB_l$ is a strict graded $\Lambda^{[2]}$-linear left $\NB_t$-module category. 
By \cite[Th.~2.10]{BBE-cyclotomic}, $\catI_l$ is a two-sided tensor ideal; hence,
$\CNB_l$ is also a 
strict graded $\Lambda^{[2]}$-linear monoidal category.
\end{defin}

\begin{rem}\label{quotients}
Note that $\catI_t \supset \catI_{2+t} \supset \cdots \supset \catI_{l-2} \supset \catI_l\supset\catI_{l+2}\supset\cdots$.
This is completely obvious from the first form of the relation \cref{cyclorel}.
Hence, there are induced quotient functors 
$$\cdots \twoheadrightarrow
\CNB_{l+2} \twoheadrightarrow \CNB_l
\twoheadrightarrow \CNB_{l-2}\twoheadrightarrow\cdots\twoheadrightarrow
\CNB_{2+t} \twoheadrightarrow \CNB_t.
$$
\end{rem}

Introduce the algebras of symmetric polynomials
\begin{align}\label{ACdef}
A&\coloneq\kk[x_1,\dots,x_l]^{S_l},&
C&\coloneq \kk[x_1^2,\dots,x_l^2]^{S_l},
\end{align}
which are graded with each $x_i$ of degree 2 and $C\subset A$. Let
\begin{equation}\label{itfactors}
\ev_l\colon\Lambda \twoheadrightarrow A
\end{equation}
be the usual homomorphism mapping $e_r$ to $e_r(x_1,\dots,x_l)$, that is, the $r$th elementary symmetric polynomial in $x_1,\dots,x_l$.
We also write $h_r(x_1,\dots,x_l)$
for the $r$th complete symmetric polynomial in these variables.
We use the convention that
$e_r(x_1,\dots,x_l)=h_r(x_1,\dots,x_l) = 0$ if $r < 0$.
By \cite[Rem.~2.2]{BBE-cyclotomic}, we have that
\begin{equation}
\ev_l\big(e_r^{[2]}\big)
= e_r(x_1^2,\dots,x_l^2).
\end{equation}
Hence, the image of the subalgebra $\Lambda^{[2]}$ of $\Lambda$
under $\ev_l$ is the subalgebra
$C$ of $A$.
Since
$\ \Bubble{e_{r}}\ = 0$ in $\CNB_l$ 
for $r > l$, the left and right actions of $\Lambda$
on any morphism space of $\CNB_l$ factor through the quotient $A$.
Similarly, the action of the base ring 
$\Lambda^{[2]}$ factors through the quotient $C$, so it is natural to view
$\CNB_l$ as a strict graded $C$-linear monoidal category.

\begin{theo}[{\cite[Th.~5.5, Lem.~2.12]{BBE-cyclotomic}}]\label{chainrule}
The images of  $\e_0,\dots,\e_l$
are primitive homogeneous idempotents in $\CNB_l$, and any primitive homogeneous idempotent in $\CNB_l$ is isomorphic to 
$\e_n$ for a unique $0 \leq n \leq l$.
The image of $\e_n$ in
$\End_{\CNB_l}(B^{\star n})$ is 0 if $n > l$.
\end{theo}

Recall that $m = (l-t)/2$.
The following is a consequence of \cref{saturdaynight}: 

\begin{cor}\label{sundaynight}
Suppose that $0 \leq n \leq m$,
and let $b \coloneq 2n+t-1$.
As a right $A$-module, the space $\Hom_{\CNB_l}(B^{\star 2n},\one) \e_{2n}$
is generated by the morphisms
$$
M_\lambda \coloneq
\begin{tikzpicture}[NB,scale=3,centerzero]
\draw[ultra thick] (0,-.2)\botlabel{2n} to (0,0);
\node[draw,fill=whitish,inner sep=1.6pt] at (0,-.05) {$\qquad\qquad\qquad\quad\e_{2n}\quad\qquad\qquad\qquad$};
\draw (-1,0) to[out=90,in=90,looseness=3] (-.7,0);
\multcloseddot{-.75,.2}{west}{\!b+2\lambda_1};
\multcloseddot{-.2,.2}{west}{\!b+2\lambda_2};
\multcloseddot{.95,.2}{west}{\!b+2\lambda_n};
\draw (-.45,0) to[out=90,in=90,looseness=3] (-.15,0);
\draw (.7,0) to[out=90,in=90,looseness=3] (1,0);
\node at (.32,.1) {$\cdots$};
\end{tikzpicture}
$$
for all $\lambda \in \Par_{n,m}$.
\end{cor}

\begin{proof}
By \cref{saturdaynight}, 
the morphisms $M_\lambda$ for all $\lambda \in \Par_n$
generate
$\Hom_{\CNB_l}(B^{\star 2n},\one) \e_{2n}$ as a right $A$-module.
To deduce the corollary, we show by induction on $|\lambda|$
that any $M_\lambda$ 
can be 
written as an $A$-linear combination of $M_\mu$
for $\mu \in \Par_{n,m}$.
Take $\lambda \in \Par_n$. 
We can assume that $\lambda_1 \geq m-n+1$.
Then $b+2\lambda_1 \geq 2n+t-1+2(m-n+1) = l+1$.
By \cref{cyclorel}, we have that
\begin{equation}\label{beatles}
\begin{tikzpicture}[NB,anchorbase]
\node at (.18,.1) {$\scriptstyle l$};
\closeddot{0,.1};
\draw[semithick,-] (0,-.3) to (0,.5);
\end{tikzpicture}=
\sum_{r=0}^{l-1} (-1)^{l+r+1}
\begin{tikzpicture}[NB,anchorbase]
\node at (.18,.1) {$\scriptstyle r$};
\closeddot{0,.1};
\draw[semithick,-] (0,-.3) to (0,.5);
\end{tikzpicture}\Bubble{e_{l-r}}
\end{equation}
in $\CNB_l$.
Applying this relation to $l$ of the dots on the first cap
and using the straightening arguments explained in the last paragraph of the proof of \cref{saturdaynight}, it follows that $M_\lambda$
can be written as an $A$-linear combination of the morphisms
$M_\mu$ for $\mu \in \Par_n$. 
Moreover, every bubble coefficient arising from \cref{beatles} has positive degree, since $r<l$. Hence, by degree considerations, every $M_\mu$ occurring after straightening satisfies $|\mu|<|\lambda|$.
To complete the proof, it just remains to apply the induction hypothesis to each of these $M_\mu$.
\end{proof}

For $\lambda \in \Par_{n,m}$, let
\begin{equation}\label{dlambda}
d_\lambda \coloneq \deg(M_\lambda)
=
2n(2n+t-1) + 4 |\lambda|.
\end{equation}

\begin{lem}\label{aianswers}
$\sum_{\lambda \in \Par_{n,m}} q^{d_\lambda} = q^{2n(m+n+t-1)}\qbinom{m}{n}_{q^2}$.
\end{lem}

\begin{proof}
We have that
$\sum_{\lambda \in \Par_{n,m}}
q^{d_\lambda}
=
q^{2n(m+n+t-1)} 
\sum_{\lambda \in \Par_{n,m}}
(q^2)^{2|\lambda|-n(m-n)}$. Now the lemma follows from \cref{grassmannian}.
\end{proof}

\begin{rem}\label{rorysball}
In the next section, we will show that
$\Hom_{\CNB_l}(B^{\star 2n},\one) \e_{2n}$ is a free graded right $A$-module of graded rank 
$q^{2n(m+n+t-1)}\qbinom{m}{n}_{q^2}$; see \cref{remsproved}.
In view of \cref{aianswers}, this implies that
the spanning set in \cref{sundaynight}
is actually a basis for
$\Hom_{\CNB_l}(B^{\star 2n},\one) \e_{2n}$
as a free right $A$-module.
The assertion made in \cref{sazorak} follows from this, as follows.
Suppose for a contradiction that there is a 
non-trivial $\Gamma$-linear relation between some of the $\NB_t$ morphisms
in \cref{saturdaynight}. 
Choose $l$ to be sufficiently large to ensure 
that all of the partitions indexing morphisms in the relation lie in $\Par_{n,m}$, and 
that $\ev_l|_\Gamma\colon\Gamma \rightarrow A$
is injective on $\bigoplus_{i=0}^d \Gamma_i$ for $d$ that is the maximum of the degrees of the coefficients in the relation.
Then we apply the composite
functor $\NB_t\hookrightarrow \NB_t^{[2]} \twoheadrightarrow \CNB_l$ to the linear relation and use the $A$-linear independence of $M_\lambda\:(\lambda \in \Par_{n,m})$ to obtain the desired contradiction.
\end{rem}

\setcounter{section}{2}

\section{The BBE conjecture}\label{sec-BBE}

In this section, we prove a conjecture formulated in the introduction of \cite{BBE-cyclotomic} asserting that
$\CNB_l$ is monoidally equivalent to a monoidal category $\Soergel$ constructed from certain singular Soergel bimodules of type D$_l$.
Continue with the fixed choices of $t \in \{0,1\}$ and $l,m \in \N$ 
with $l \equiv t \pmod{2}$ and $m = (l-t)/2$.
The cyclotomic nil-Brauer category in the 
case $l=0$ is trivial:
the endomorphism algebra $\End_{\CNB_0}(\one)$ is the ground field $\kk$, 
and all positive powers $B^{\star n}$ are zero objects
in $\CNB_0$.
\medskip
\begin{center}
\fbox{
\begin{minipage}{0.5\textwidth}
We assume throughout the section that $l \geq 1$.
\end{minipage}
}
\end{center}
\medskip
In \cite{BBE-cyclotomic} we also excluded the nearly trivial case $l=1$ but we continue to allow it here, noting as explained in \cite[Sec.~2.7]{BBE-cyclotomic}
that 
$\begin{tikzpicture}[NB,anchorbase,scale=.7]
\draw (0.2,-.3) to (-0.2,.35);
\draw (-0.2,-.3) to (0.2,.35);
\end{tikzpicture}=0$ in $\CNB_1$.

\subsection{Statement of the BBE conjecture}\label{subsec-BBE}

We begin by reviewing more of the setup from \cite{BBE-cyclotomic}. The algebras $C \subset A$ from \cref{ACdef} are graded subalgebras of the graded algebra 
\begin{equation}\label{Rdef}
R \coloneq \kk[x_1,\dots,x_l],
\end{equation}
with $x_i$ in degree 2. 

Let $\widehat{W}$ be the Weyl group of type B$_l$ with Coxeter generators
$s_0,s_1,\dots,s_{l-1}$ 
acting on $R$ by algebra automorphisms as follows:
\begin{itemize}
\item $s_0(x_1) = -x_1$ and $s_0(x_j) = x_j$ for $j \in \{2,\dots,l\}$;
\item 
for $1 \leq i \leq l-1$,
$s_i(x_i) = x_{i+1}$,
$s_i(x_{i+1}) = x_i$ and $s_i(x_j) = x_j$
for $j \neq i,i+1$.
\end{itemize}
For $0 \leq n \leq l$, 
let $W_n = S_n \times S_{l-n} < \widehat{W}$ be the parabolic subgroup 
generated by the simple reflections
$\{s_i\:|\:1 \leq i \leq l-1, i \neq n\}$.

We have that $A = R^{W_0}$ and $C = R^{\widehat{W}}$. These algebras are generated by elementary symmetric
polynomials in $x_1,\dots,x_l$ and in $x_1^2,\dots,x_l^2$, respectively.
Also, the ring of invariants
$R^{W_1}$ for the parabolic subgroup
$W_1 = S_1 \times S_{l-1}$
is generated by
$x_1$ and $e_r(x_2,\dots,x_l)$ for $r=1,\dots,l-1$.
Let
\begin{equation}\label{Bdef}
B \coloneq q^{1-l} R^{W_1}
\end{equation}
viewed as a graded $(A,A)$-bimodule
with the right action of $A$ defined by restricting the right regular action of $R^{W_1}$ along
the natural inclusion $A \hookrightarrow R^{W_1}$, 
and the left action defined by restricting the left regular action of $R^{W_1}$ along the twisted
embedding $A \hookrightarrow R^{W_1}, f \mapsto s_0(f)$. Since $s_0$ centralizes $W_1$, it preserves $R^{W_1}$.

Let $\gbim{A}{A}$ be the graded Karoubian
monoidal category of graded $(A,A)$-bimodules,
with $-\otimes- \coloneq -\otimes_A -$. 
Morphisms are finite sums of homogeneous bimodule homomorphisms of arbitrary degrees.
We also write $\ubim{A}{A}$ for the subcategory
of $\gbim{A}{A}$ consisting of all graded $(A,A)$-bimodules but only the bimodule homomorphisms that are homogeneous of degree 0.
Similarly, we use $\gmod{A}$ and $\umod{A}$
for the category of graded left $A$-modules
with graded homomorphisms or homogeneous homomorphisms of degree 0, respectively.

Let $\Soergel$ be the full 
monoidal subcategory of $\gbim{A}{A}$
generated by the graded $(A,A)$-bimodule $B$.
The objects of $\Soergel$ are the tensor powers $B^{\otimes n}$ for $n \geq 0$, which are some fixed choices of $n$-fold tensor products.
Since the left and right actions of $C \subset A$ on $B$ coincide, $\Soergel$ is a graded $C$-linear monoidal category.
In \cite{BBE-cyclotomic}, 
we introduced a graphical calculus for working with 2-morphisms in $\Soergel$ when $l \geq 2$, 
which is a mild extension of the usual diagrammatic calculus for working with singular Bott-Samelson bimodules of type D$_l$ developed in \cite{ESW}. Since it will not be needed, we omit any further explanation.

The notation $B$ for the graded $(A,A)$-bimodule just introduced conflicts with the earlier meaning of $B$ as the generating object of $\CNB_l$. 
This is justified by the main result of \cite{BBE-cyclotomic}, which asserts that there is a graded $C$-linear monoidal functor
\begin{equation}\label{thefunctor}
\Theta_l\colon\CNB_l \rightarrow \Soergel
\end{equation}
mapping $\one$ to $A$, $B$ to $B$, and 
$B^{\star n}$ to the chosen $n$-fold tensor product 
$B^{\otimes n}$
for each $n \geq 2$.
Explicit formulae for the images of the generating morphisms of $\CNB_l$ expressed in terms of the diagrammatic calculus are given in \cite[Th.~5.1]{BBE-cyclotomic}; see also \cref{newformulae} below.
Since we are allowing the degenerate case $l=1$ excluded in \cite{BBE-cyclotomic},
we should also note that the definition of $\Theta_l$ when $l=1$ is as in \cite[Th.~5.1]{BBE-cyclotomic} for dots, caps, cups and bubbles, and the crossing is 0.
All of the other results cited from \cite{BBE-cyclotomic} below are trivial to extend to the $l=1$ case, and will be assumed below without further mention.
One can also define a graded monoidal equivalence $\Theta_0:\CNB_0 \rightarrow \Soergel$,
taking $A=C=\Bbbk$ and $B=0$ in the definition of $\Soergel$.

\begin{conj}[{\cite{BBE-cyclotomic}}]\label{BBE-conj}
The functor $\Theta_l$ is an equivalence of 
graded $C$-linear monoidal categories.
\end{conj}

Evidence for this conjecture was obtained in \cite{BBE-cyclotomic}. 
Most compellingly, \cite[Th.~5.3]{BBE-cyclotomic} showed that the homogeneous idempotents
\begin{equation}\label{fidempotents}
\f_n \coloneq \Theta_l(\e_n) \in \End_{A\dash A}(B^{\otimes n})\:
\end{equation}
are primitive for $0 \leq n \leq l$, and $\f_n = 0$ for $n > l$.
Moreover, letting $B^{[n]}$ be the summand of
$q^{\binom{n}{2}} B^{\otimes n}$
that is the image of $\f_n$, which is 
indecomposable if $0 \leq n \leq l$ and zero if $n > l$,
we have that
\begin{equation}\label{evenity}
B^{\otimes n} \cong 
[n]^!_q B^{[n]} \oplus (\text{an $\N[q,q^{-1}]$-linear combination of $B^{[n-2i]}$ for $1 \leq i \leq \lfloor \tfrac{n}{2}\rfloor$}).
\end{equation}
A precise description of the lower order terms in \cref{evenity}
is given in \cite[Th.~5.3]{BBE-cyclotomic}, but we will not need it here.

\begin{rem}\label{remsproved}
By \cite[Cor.~5.4]{BBE-cyclotomic}, which is a consequence of the Soergel-Williamson hom formula, 
$\Hom_{A\dash A}(B^{\otimes 2n}, A) \f_{2n}$ is free as a graded right $A$-module with graded rank
\begin{equation}\label{sw}
\operatorname{rk}_q \Hom_{A\dash A}(B^{\otimes 2n}, A) \f_{2n} = 
q^{2n(m+n+t-1)} 
\qbinom{m}{n}_{q^2}
\end{equation}
for $0 \leq n \leq m$.
Hence, if \cref{BBE-conj} is true, then 
$\Hom_{\CNB_l}(B^{\star 2n},\one) \e_{2n}$ is a free graded right $A$-module of graded rank 
$q^{2n(m+n+t-1)}\qbinom{m}{n}_{q^2}$.
\end{rem}

\subsection{Proof of the BBE conjecture}\label{subsec-bbe-proof}
We continue with the general setup from the previous subsection.
In particular, $R = \kk[x_1,\dots,x_l]$,
$A = R^{W_0}$, $B = q^{1-l} 
R^{W_1}$ and $C = R^{\widehat{W}}$.
We are viewing $B$ as a graded $(A,A)$-bimodule with the natural right action and the left action twisted by the automorphism $s_0$.

\begin{lem}\label{thetaprops}
\begin{enumerate}
\item 
For $f\in A$, the functor $\Theta_l$ maps the endomorphism of $\one$
defined by $\ \Bubble{f}\ $ to the endomorphism of $A$ given by multiplication by $f$.
\item
The image of
$\begin{tikzpicture}[NB,anchorbase]
\draw (0.08,-.2) to (0.08,.3);
\closeddot{0.08,.05};
\end{tikzpicture}\colon B \rightarrow B$
under $\Theta_l$ is the endomorphism of the $(A,A)$-bimodule $B$
defined by right multiplication by $x_1$.
\end{enumerate}
\end{lem}

\begin{proof}
Both statements follow from \cite[Th.~5.1]{BBE-cyclotomic}.
\end{proof}

We use the notation
\begin{equation}
\Theta_l^{m,n}\colon
\Hom_{\CNB_l}(B^{\star n}, B^{\star m}) \rightarrow
\Hom_{A\dash A}(B^{\otimes n}, B^{\otimes m})
\end{equation}
to denote the $C$-linear map
defined by the functor $\Theta_l$.
In fact, by \cref{thetaprops}(1), 
$\Theta_l^{m,n}$
is a homogeneous $(A,A)$-bimodule homomorphism of degree 0
for all $m,n \geq 0$. 
The content of \cref{BBE-conj} is that $\Theta_l^{m,n}$ is an isomorphism for all $m,n \geq 0$. The case $m=n=0$ is easy to deduce from \cref{thetaprops}(1):

\begin{cor}\label{CNBone}
$\Theta_l^{0,0}\colon\End_{\CNB_l}(\one) \rightarrow A$ is an algebra isomorphism.
\end{cor}

\begin{proof}
By \cref{itfactors}, the commutative algebra
$\End_{\CNB_l}(\one)$ is generated
by the bubbles $\ \Bubble{e_r}\ $ for $1 \leq r \leq l$.
The corollary follows from this because
the commutative algebra 
$A$ is freely generated by the elementary symmetric
polynomials, that is, the images of the bubbles
$\ \Bubble{e_r}\ $ under $\Theta_l^{0,0}$.
\end{proof}

Let $\bK \coloneq \kk(x_1,\dots,x_l)$ be the field of fractions of $R$.
When working over the field $\bK$,
we will ignore the grading.
Let
\begin{align}
R_\bK &\coloneq R \otimes_C \bK,&
A_\bK &\coloneq A \otimes_C \bK,&
B_\bK &\coloneq B \otimes_C \bK.
\end{align}
Let $\widehat{W}$ act on $R_{\bK}$ by $\bK$-algebra automorphisms
via its action on the first tensor factor.
For any subgroup $G$ of $\widehat{W}$,
flatness of $\bK$ over $C$ implies that
the canonical map
$(R^G)\otimes_C\bK \rightarrow R_\bK^G$
is an isomorphism. 
We use it to identify $(R^G) \otimes_C \bK$ with $R_\bK^G$.
In particular,
$A_\bK= R_\bK^{W_0}$ and $B_\bK=R_\bK^{W_1}$.
We view $B_\bK$ as an $(A_\bK, A_\bK)$-bimodule
with the natural right action and the left action that is twisted by $s_0$.
\medskip
\begin{center}
\fbox{
\begin{minipage}{0.92\textwidth}
From now on, we denote the elements 
$x_i \otimes 1$ and $1 \otimes x_i$ of $R_\bK$ 
by $x_i$ and $y_i$, respectively.
\end{minipage}
}
\end{center}
\medskip
Thus, the big field
$\bK$ is identified with $\kk(y_1,\dots,y_l)$.

\begin{lem}\label{conj-red}
The restriction of $\Theta_l^{0,2n}$ is a homogeneous $(A,A)$-bimodule homomorphism
$\bar\Theta_l^{0,2n}\colon
\Hom_{\CNB_l}(B^{\star 2n}, \one)\e_{2n}
\rightarrow\Hom_{A\dash A}(B^{\otimes 2n},A)\f_{2n}$
of degree 0
for each $0 \leq n \leq (l-t)/2$.
Moreover, the following are equivalent:
\begin{enumerate}
\item $\Theta_l^{0,2k}\otimes \id\colon
\Hom_{\CNB_l}(B^{\star 2k}, \one)\otimes_C \bK
\rightarrow \Hom_{A\dash A}(B^{\otimes 2k}, A)\otimes_C \bK$
is surjective for $k \geq 0$.
\item
$\bar\Theta_l^{0,2n}\otimes\id\colon\Hom_{\CNB_l}(B^{\star 2n}, \one) \e_{2n}\otimes_C \bK
\rightarrow \Hom_{A\dash A}(B^{\otimes 2n}, A) \f_{2n}\otimes_C \bK$
is surjective for $0 \leq n \leq (l-t)/2$.
\item $\bar\Theta_l^{0,2n}\colon\Hom_{\CNB_l}(B^{\star 2n}, \one) \e_{2n}
\rightarrow \Hom_{A\dash A}(B^{\otimes 2n}, A) \f_{2n}$
is an isomorphism for $0 \leq n \leq (l-t)/2$.
\item $\Theta_l^{0,2k}\colon\Hom_{\CNB_l}(B^{\star 2k}, \one)
\rightarrow \Hom_{A\dash A}(B^{\otimes 2k}, A)$
is an isomorphism for $k \geq 0$.
\item 
$\Theta_l^{m,n}\colon\Hom_{\CNB_l}(B^{\star n}, B^{\star m})
\rightarrow \Hom_{A\dash A}(B^{\otimes n}, B^{\otimes m})$
is an isomorphism for $m,n \geq 0$,
i.e., \cref{BBE-conj} holds.
\end{enumerate}
\end{lem}

\begin{proof}
The first statement follows because 
$\Theta_l^{0,2n}$ is a homogeneous $(A,A)$-bimodule homomorphism of degree 0 and $\Theta_l(\e_{2n}) = \f_{2n}$.
This also gives the implication  (1)$\Rightarrow$(2).
The proofs of the other implications are as follows:

\vspace{2mm}
\noindent
(2)$\Rightarrow$(3).
Let $m \coloneq (l-t)/2$
and $0 \leq n \leq m$.
By \cref{sundaynight}, 
$\Hom_{\CNB_l}(B^{\star 2n}, \one) \e_{2n}$
is generated as a right $A$-module by the morphisms
$M_\lambda\:(\lambda \in \Par_{n,m})$.
By \cref{sw} and \cref{aianswers},
there exists a homogeneous basis $N_\lambda\:(\lambda \in \Par_{n,m})$ for
$\Hom_{A\dash A}(B^{\otimes 2n}, A) \f_{2n}$ as a graded right $A$-module
such that $\deg(N_\lambda) = d_\lambda = \deg(M_\lambda)$ for each $\lambda$.
Let $X = (x_{\lambda,\mu})_{\lambda,\mu \in \Par_{n,m}}$
be the matrix of homogeneous elements of $A$
defined by 
$$
\bar\Theta_l^{0,2n}(M_\mu) = \sum_{\lambda \in \Par_{n,m}} x_{\lambda,\mu} N_\lambda.
$$
Since $\bar\Theta_l^{0,2n}$ preserves degrees of morphisms,
we have that $\deg(x_{\lambda,\mu}) = d_\mu - d_\lambda$. Hence, for any permutation $w$ of the set $\Par_{n,m}$, the monomial $\prod_{\lambda \in \Par_{n,m}} x_{\lambda, w(\lambda)}$ is of degree 0.
So $\det X \in A_0 = \kk$. 
It follows that the matrix $X$ is invertible over $A$
if and only if $\det X \neq 0$. 
This is implied by the 
surjectivity of $\bar\Theta_l^{0,2n}\otimes \id$ from (2),
hence, $\bar\Theta_l^{0,2n}$ is an isomorphism.

\vspace{2mm}
\noindent
(3)$\Rightarrow$(4).
Let $m \coloneq (l-t)/2$ again.
\cref{chainrule}
implies that a complete set of indecomposable objects
in $\gKar(\CNB_l)$ 
up to isomorphism and grading shift is given by
the objects $B^{(n)} = q^{\binom{n}{2}}[B^{\star n}, \e_n]\:(0 \leq n \leq l)$. As $\Theta_l(\e_n) = \f_n$, we have that
$\Theta_l B^{(n)} = B^{[n]}$, where $B^{[n]}$ is the bimodule defined between \cref{fidempotents,evenity}.

Now take any $k \geq 0$. In $\gKar(\CNB_l)$, 
we have that $B^{\star 2k} \cong \bigoplus_{n=0}^m y_n(q) B^{(2n)}$ for some $y_n(q) \in \N[q,q^{-1}]$, using 
\cref{tensorproductrule}.
It follows that
$B^{\otimes 2k} \cong \bigoplus_{n =0}^m y_{n}(q) B^{[2n]}$,
with the isomorphism 
obtained by applying $\Theta_l$ to the isomorphism
$B^{\star 2k} \cong \bigoplus_{n=0}^m y_n(q) B^{(2n)}$.
Assuming that (3) holds, the
map $\Hom_{\gKar(\CNB_l)}(B^{(2n)}, \one)
\rightarrow \Hom_{A\dash A}(B^{[2n]}, A)$ 
defined by the functor 
$\Theta_l$ is an isomorphism for all $0 \leq n \leq m$. These isomorphisms combine to give the isomorphism at the bottom of the following commutative diagram:
$$
\begin{tikzcd}
\Hom_{\CNB_l}(B^{\star 2k}, \one)\arrow[d,"{\rotatebox[origin=c]{-90}{$\sim$}}" left]\arrow[r,"\Theta_l^{0,2k}"]&\Hom_{A\dash A}(B^{\otimes 2k}, A)\arrow[d,"{\rotatebox[origin=c]{90}{$\sim$}}" right]\\
 \Hom_{\gKar(\CNB_l)}
(\bigoplus_{n=0}^m y_n(q)B^{(2n)},\one)\arrow[r,"\sim" above]&
\Hom_{A\dash A}
(\bigoplus_{n=0}^m y_n(q) B^{[2n]},A)
\end{tikzcd}
$$
From this, we deduce that the top map is an isomorphism because the maps on the other three sides are isomorphisms.

\vspace{2mm}
\noindent
(4)$\Rightarrow$(5).
If $m+n$ is even then this follows by a standard argument 
exploiting the self-duality of $B$.
The case in which $m+n$ is odd is trivial since
both hom spaces are zero. 
Indeed, $\Hom_{\CNB_l}(B^{\star n}, B^{\star m}) = 0$
when $m \not\equiv n \pmod{2}$ by the definition of $\CNB_l$.
To prove the analogous vanishing property
for $\Hom_{A\dash A}(B^{\otimes n}, B^{\otimes m})$,
note for all non-zero $v \in B^{\otimes n}$
that $x_1 \cdots x_l \cdot v = (-1)^n v \cdot x_1 \cdots x_l \neq 0$.
Hence, if 
$\Hom_{A\dash A}(B^{\otimes n}, B^{\otimes m})$
is non-zero, there exists a non-zero $w \in B^{\otimes m}$
such that 
$x_1 \cdots x_l \cdot w = (-1)^n w \cdot x_1 \cdots x_l$.
Since $x_1 \cdots x_l \cdot w = (-1)^m w \cdot x_1\cdots x_l \neq 0$,
this implies that $m \equiv n\pmod{2}$.

\vspace{2mm}
\noindent
(5)$\Rightarrow$(1).
This is trivial.
\end{proof}

Let $\bim{A_\bK}{A_\bK}$ be the $\bK$-linear monoidal category of $(A_\bK,A_\bK)$-bimodules,
using the symbol 
$-\circledast-$ to denote $-\otimes_{A_\bK}-$.
Let $\Soergel_\bK$ be the full $\bK$-linear monoidal subcategory
of $\bim{A_\bK}{A_\bK}$ generated by the $(A_\bK, A_\bK)$-bimodule $B_\bK$.

\begin{lem}\label{obviousforonce}
For $m, n \geq 0$,
the obvious map
is a $\bK$-linear isomorphism
\begin{equation}\label{itttt}
\Hom_{A\dash A}(B^{\otimes n}, B^{\otimes m})
\otimes_C \bK \iso
\Hom_{A_\bK\dash A_\bK}(B_\bK^{\circledast n}, B_\bK^{\circledast m}).
\end{equation}
\end{lem}

\begin{proof}
This follows because $\bK$ is flat over $C$, so
$A_{\bK} \otimes_\bK A_{\bK}$ is flat over the Noetherian ring $A \otimes_C A$.
Moreover, $B^{\otimes n}$ and $B^{\otimes m}$ are finitely generated, hence, finitely presented, as $A\otimes_C A$-modules. 
\end{proof}

\cref{obviousforonce} implies 
that the base change
$\Soergel\otimes_C \bK$ is isomorphic
to $\Soergel_\bK$ as a $\bK$-linear monoidal category. Under this isomorphism,
$\Theta_l \otimes\id\colon\CNB_l \otimes_C \bK
\rightarrow \Soergel\otimes_C \bK$
corresponds to a $\bK$-linear monoidal functor
\begin{equation}\label{bruce}
\Theta_{l,\bK}\colon
\CNB_l\otimes_C \bK
\rightarrow \Soergel_\bK.
\end{equation}
In view of \cref{conj-red}, to prove \cref{BBE-conj}, it suffices to show that 
\begin{equation*}
\Theta_{l,\bK}^{0,2k}\colon\Hom_{\CNB_l}(B^{\star 2k}, \one)\otimes_C \bK
\rightarrow \Hom_{A_\bK\dash A_\bK}(B_\bK^{\circledast 2k}, A_\bK)
\end{equation*}
is surjective for all $k \geq 0$.
We will prove this in \cref{BBE-proof} below.
First, we need to develop a more explicit
description of the $\bK$-linear category 
$\Soergel_\bK$.

Let $Q$ be 
the quiver obtained from the $l$-dimensional hypercube by
replacing each undirected edge by a pair of directed edges with opposite orientations.
We identify the vertex set of $Q$ with the set 
$\vertices \coloneq\{\pm \}^l$
of $l$-tuples
$\eps = (\eps_1,\dots,\eps_l)$ of signs.
The edges are $\eps \rightarrow t_i(\eps)$
for all $\eps \in \vertices$ and $1 \leq i \leq l$,
where $t_i(\eps)$ is obtained from $\eps$ by 
reversing its $i$th sign.
Let $\bK Q = \bigoplus_{n \geq 0} \bK Q_n$ be the path algebra of $Q$ over the field $\bK$ decomposed according to path length.
We denote the idempotent in $\bK Q_0$ corresponding to 
the vertex $\eps \in \vertices$ by $1_\eps$, and the path 
of length 1 corresponding to the edge 
$\eps \rightarrow t_i(\eps)$
by $p_i 1_\eps = 1_{t_i(\eps)} p_i$.
Let
\begin{align}
g(u) &\coloneq (u-x_1)(u-x_2) \cdots (u-x_l)
\in A_\bK[u]
\end{align}
be the generic polynomial of degree $l$, and
\begin{align}
d(u)&\coloneq (-1)^l (u^2-y_1^2)(u^2-y_2^2) \cdots (u^2-y_l^2).
\end{align}
In $A_\bK[u]$, we have that
$$
d(u) = g(u) g(-u).
$$
Denoting the derivatives of $g(u)$ and $d(u)$ by 
$g'(u)$ and $d'(u)$, we have that
\begin{align}\label{good}
g(y_i) g(-y_i) &= d(y_i) = 0,\\\label{bad}
g'(y_i) g(-y_i) - g(y_i) g'(-y_i) &= d'(y_i)
= (-1)^l 2y_i \prod_{j \neq i} (y_i^2-y_j^2) \in \bK^\times
\end{align}
for each $i=1,\dots,l$.
Let
\begin{align}\label{lunatic}
z_i^+ &\coloneq \frac{g'(y_i) g(-y_i)}{d'(y_i)},&
z_i^- &\coloneq -\frac{g(y_i) g'(-y_i)}{d'(y_i)},&
z_i &\coloneq z_i^+ - z_i^-,
&
e_\eps &\coloneq \frac{1}{2^l} \prod_{i=1}^l (1+\eps_i z_i)
\end{align}
for $i=1,\dots,l$ and $\eps \in \vertices$.

Since $x_1,\dots,x_l \in R_\bK$ are algebraically dependent over $\bK$, we sometimes use a new family $u_1,\dots,u_l$ of indeterminates permuted by the symmetric group $S_l$, writing
$\bK[u_1,\dots,u_l]^{S_l}$ for the algebra of symmetric polynomials in these new variables.
If $f \in \bK[u_1,\dots,u_l]^{S_l}$, we can evaluate $u_i$ at $x_i \in R_\bK$ for each $i$ to obtain an element
$f(x_1,\dots,x_l) \in A_\bK$.

\begin{lem}\label{everything}
There is a $\bK$-algebra isomorphism
\begin{align}\label{rolling}
\iota_0\colon A_\bK &\iso \bK Q_0, &  f(x_1,\dots,x_l) &\mapsto \sum_{\eps \in \vertices}
f(\eps_1 y_1,\dots,\eps_l y_l) 1_\eps 
\end{align}
for $f \in \bK[u_1,\dots,u_l]^{S_l}$.
Moreover,
\begin{align}\label{barking}
\iota_0(z_i^+) &= 
\sum_{\substack{\eps \in \vertices\\\eps_i=+}}  
1_\eps,
&
\iota_0(z_i^-) &= \sum_{\substack{\eps \in \vertices\\\eps_i=-}} 1_\eps,
&\iota_0(z_i) &= \sum_{\eps \in \vertices} \eps_i 1_\eps,
&\iota_0(e_\eps) &= 1_\eps
\end{align}
for $i=1,\dots,l$ and $\eps \in \vertices$.
Hence, $A_\bK = \bK[z_1,\dots,z_l] / (z_1^2-1,\dots,z_l^2-1)$.
\end{lem}

\begin{proof}
It is obvious that
there is a $\kk$-algebra homomorphism 
$A \rightarrow \bK Q_0,
f(x_1,\dots,x_l) \mapsto \sum_{\eps \in \vertices} f(\eps_1 y_1,\dots,\eps_l y_l)1_\eps$.
This extends to the
$\bK$-algebra homomorphism $\iota_0\colon A \otimes_C \bK \rightarrow \bK Q_0$
because any $f(x_1,\dots,x_l) \in C$ is a polynomial in $x_1^2,\dots,x_l^2$, so
$f(\eps_1 x_1,\dots,\eps_l x_l) = f(x_1,\dots,x_l)$
for every $\eps$, so $\sum_{\eps \in \vertices}
f(\eps_1 y_1,\dots,\eps_l y_l)1_\eps = f(y_1,\dots,y_l)$.

Next one checks that $\iota_0(z_i^+)$ and $\iota_0(z_i^-)$ are 
as described in the statement of the lemma. This is a pleasant calculation using the product rule. Hence, $\iota_0(z_i) = \sum_{\eps \in \vertices} \eps_i 1_\eps$.
It follows that the $\eps'$-component of $\iota_0(e_\eps)$
is $\frac{1}{2^l} \prod_{i=1}^l (1+\eps_i \eps'_i) = \delta_{\eps,\eps'}$, which is just what is needed to 
see that $\iota_0(e_\eps) = 1_\eps$.

Since the idempotents $1_\eps\:(\eps \in \vertices)$ are a $\bK$-basis for $\bK Q_0$, it follows that $\iota_0$ is surjective. It is also injective because
$\dim_\bK A_\bK = 2^l = \dim_\bK \bK Q_0$.
This follows because $A$ is a free $C$-module
of rank $2^l$; indeed, it is free as a graded $C$-module
with graded rank $\prod_{i=1}^l (1+q^{2i})$ by \cite[Lem.~4.2(1)]{Will}.

So $\iota_0$ is an isomorphism.
From this, we deduce that $z_i^2 = 1$ for each $i$, 
and $z_1,\dots,z_l$ generate $A_\bK$ as all of 
the basis vectors
$e_\eps\:(\eps \in \vertices)$ are polynomials in $z_1,\dots,z_l$.
The last assertion now follows because
the algebra
$\bK[z_1,\dots,z_l] / (z_1^2-1,\dots,z_l^2-1)$
is of the same dimension $2^l$ as $A_\bK$.
\end{proof}

\begin{lem}\label{units}
For $i \neq j$, 
$y_i z_i - y_j z_j$ is invertible in $A_\bK$.
\end{lem}

\begin{proof}
This follows because
$(y_i z_i - y_j z_j) (y_i z_i + y_j z_j) = 
y_i^2 z_i^2 - y_j^2 z_j^2 = y_i^2 - y_j^2 \in \bK^\times$.
\end{proof}

\begin{lem}\label{nothing}
The generic polynomial $g(u)$ factorizes as
$$
g(u) = (u-y_1 z_1) (u-y_2 z_2) \cdots (u-y_l z_l).
$$
Hence, $e_r(x_1,\dots,x_l) = e_r(y_1 z_1,\dots,y_l z_l)$
for each $r \geq 0$.
\end{lem}

\begin{proof}
We first show that $g(y_i z_i) = 0$ for any $i$.
Since $z_i^2=1$, and $z_i^+ + z_i^- = 1$ by \cref{bad}, 
we have that
$$
g(y_i z_i) =
\tfrac{g(y_i) + g(-y_i)}{2}
+ \tfrac{g(y_i)-g(-y_i)}{2} z_i
= g(y_i) \tfrac{1+z_i}{2} 
+ g(-y_i) \tfrac{1-z_i}{2}
= g(y_i) z_i^+ + g(-y_i) z_i^-.
$$
This is 0 by \cref{good} and the definitions of $z_i^+$ and $z_i^-$ from \cref{lunatic}.
So we can factor $g(u)$ as $(u-y_1 z_1) g_1(u)$.
If $l=1$ then $g_1(u) = 1$ as $g(u)$ is monic,
and the proof is complete.
Now suppose that $l > 1$.
For $2 \leq i \leq l$,
$y_i z_i-y_1 z_1$ is a unit 
by \cref{units}, so
the fact that $g(y_i z_i) = 0$ just established implies
that $g_1(y_i z_i) = 0$ too. 
So we can factor $g_1(u)$ as $(u-y_2 z_2) g_2(u)$,
and repeat. After $l$ steps, this
produces the desired factorization
$g(u) = (u-y_1 z_1) \cdots (u-y_l z_l)$.
\end{proof}

\begin{lem}\label{abitdumb}
There is a unique $A_\bK$-algebra isomorphism
\begin{align}
R_\bK &\iso \prod_{\sigma \in W_0} A_\bK,
&x_j &\mapsto \left(y_{\sigma(j)} z_{\sigma(j)}\right)_{\sigma \in W_0}
\end{align}
for $j=1,\dots,l$.
\end{lem}

\begin{proof}
Given $0 \leq n \leq l$,
let $I_n^+$ be the set of $n$-tuples
$(i_1,\dots,i_n)$ of distinct elements of $\{1,\dots,l\}$. In particular, $I^+_0 = \{()\}$ 
and $I^+_l = \{(\sigma(1),\dots,\sigma(l))\:|\:\sigma \in W_0\}$, remembering that $W_0$ is the symmetric group $S_l$.
For $(i_1,\dots,i_n) \in I_n^+$,
let $R_\bK(i_1,\dots,i_n)$
be the $A_\bK$-algebra
$R_\bK / (x_1 - y_{i_1} z_{i_1}, \dots,
x_n-y_{i_n} z_{i_n})$.
We show by induction on $n=0,\dots,l$
that the canonical homomorphism induced by the quotient maps is
an $A_\bK$-algebra isomorphism
$$
R_\bK \iso \bigoplus_{(i_1,\dots,i_n) \in I_n^+}
R_\bK(i_1,\dots,i_n).
$$
The base case $n=0$ is trivial.
For $\sigma \in W_0$, the $A_\bK$-algebra $R_\bK(\sigma(1),\dots,\sigma(l))$ is isomorphic to $A_\bK$ with isomorphism induced by the evaluation map
$x_j\mapsto y_{\sigma(j)} z_{\sigma(j)}$, so 
the case $n=l$ proves the lemma.

For the induction step, we are given $0 \leq n < l$ and $(i_1,\dots,i_n) \in I_n^+$.
Let $J \coloneq \{1,\dots,l\} - \{i_1,\dots,i_n\}$.
It suffices to show that the homomorphism
induced by the quotient maps is an $A_\bK$-algebra isomorphism
\begin{align*}
R_\bK(i_1,\dots,i_n) &\rightarrow 
\prod_{j \in J} R_\bK(i_1,\dots,i_n) / (x_{n+1}-y_j z_j).
\end{align*}
This follows by the Chinese Remainder Theorem
applied to the ideals $(x_{n+1}-y_j z_j)\:(j \in J)$, noting that
these ideals are pairwise coprime by \cref{units} and
$\prod_{j \in J} (x_{n+1}-y_j z_j) = 0$
in $R_\bK(i_1,\dots,i_n)$.
To prove the last assertion, \cref{nothing} implies that
$$
(u-x_1)\cdots(u-x_n) (u-x_{n+1}) \cdots (u-x_l)
= (u-x_1) \cdots (u-x_n) \prod_{j\in J} (u-y_j z_j)
$$
in $R_\bK(i_1,\dots,i_n)[u]$.
Since 
$(u-x_1)\cdots(u-x_n)$ is not a zero divisor in this ring, it follows that 
$(u-x_{n+1}) \cdots (u-x_l)=
\prod_{j \in J} (u-y_j z_j)$.
Evaluating $u$
at $x_{n+1}$ gives the desired identity.
\end{proof}

In this section, we only need the following corollary in the special case $n=1$, but the general case will be needed later; see \cref{genericstandard}.

\begin{cor}\label{disappointment}
For $0 \leq n \leq l$, 
let $(W_0 / W_n)_\min$ be the set of minimal 
length $W_0 / W_n$-coset representatives.
There is an $A_\bK$-algebra isomorphism
\begin{align}
R_\bK^{W_n}
&\iso
\prod_{\sigma \in (W_0 / W_n)_\min}
A_\bK,
&
f(x_1,\dots,x_l) &\mapsto \big(f(y_{\sigma(1)} z_{\sigma(1)},\dots, y_{\sigma(l)} z_{\sigma(l)})\big)_{\sigma \in 
(W_0 / W_n)_\min}
\end{align}
for any $f \in A_\bK[u_1,\dots,u_l]^{S_n \times S_{l-n}}$.
\end{cor}

\begin{proof}
Recall that $W_n = S_n \times S_{l-n}\leq S_l = W_0$.
So the image of $R_\bK^{W_n}$ under the isomorphism from \cref{abitdumb}
consists of all tuples $(f_\sigma)_{\sigma \in W_0}
\in \prod_{\sigma \in W_0} A_\bK$
such that $f_\sigma = f_{\sigma\tau}$ for all $\tau \in W_n$.  
The corollary follows from this observation;
one just needs to project onto the direct factors indexed by the distinguished
coset representatives.
\end{proof}

For $i=1,\dots,l$, let $\tau_i\colon A_\bK \rightarrow A_\bK$
be the $\bK$-algebra automorphism mapping
$z_j \mapsto (-1)^{\delta_{i,j}} z_j$ 
for $j=1,\dots,l$. This is well defined 
because of the presentation for $A_\bK$ established in \cref{everything}.
Under the isomorphism to $\bK Q_0$ from \cref{everything}, 
it corresponds to the automorphism of $\bK Q_0$ which permutes the idempotents $1_\eps$ according to the involution
$t_i$ of the vertex set.
Let $p_i A_\bK$ be the vector space
$A_\bK$ viewed as an $(A_\bK, A_\bK)$-bimodule 
with the natural right action and left action defined by restriction along $\tau_i$.

\begin{lem}\label{something}
There is a unique isomorphism of $(A_\bK, A_\bK)$-bimodules
\begin{align}\label{run}
\jmath_1\colon B_\bK &\rightarrow \bigoplus_{i=1}^l p_i A_\bK,
&
f(x_1,\dots,x_l)&\mapsto \sum_{i=1}^l p_i f(y_i z_i, y_1 z_1,\dots,\widehat{y_i z_i}, \dots, y_l z_l)
\end{align}
for $f\in A_\bK[u_1,\dots,u_l]^{S_1 \times S_{l-1}}$. (The notation $\widehat{y_i z_i}$ indicates that this term is omitted.)
\end{lem}

\begin{proof}
Since $B_\bK = R_\bK^{W_1}$, 
and the map $(W_0 / W_1)_{\min} \rightarrow \{1,\dots,l\}, \sigma \mapsto \sigma(1)$ is a bijection,
\cref{disappointment} with $n=1$ implies
that the map $\jmath_1$ defined by \cref{run}
is an isomorphism of right $A_\bK$-modules.
It remains to show that $\jmath_1$ is a left $A_\bK$-module homomorphism.
Take $f \in \bK[u_1,\dots,u_l]^{S_l}$
and $g \in A_\bK[u_1,\dots,u_l]^{S_1\times S_{l-1}}$.
We need to show that
$$
\jmath_1(f(-x_1,x_2,\dots,x_l)
g(x_1,\dots,x_l)) = \sum_{i=1}^l p_i\tau_i(f(x_1,x_2,\dots,x_l))g(y_i z_i, y_1 z_1,\dots,\widehat{y_i z_i},\dots,y_lz_l).
$$
The $i$th component of the left-hand side 
is $$
p_i f(-y_i z_i, y_1 z_1,\dots,\widehat{y_i z_i},\dots,y_l z_l)g(y_i z_i, y_1 z_1,\dots,\widehat{y_i z_i},\dots,y_lz_l).
$$
By \cref{nothing}, $f(x_1,\dots,x_l)=f(y_1z_1,\dots,y_lz_l)$, so the $i$th component of the right-hand 
side is 
$$
p_i f(y_1 z_1,\dots,-y_i z_i,\dots,y_lz_l)
g(y_i z_i, y_1 z_1,\dots,\widehat{y_i z_i},\dots,y_lz_l).
$$
This is equal to the $i$th component of the left-hand side
since $f$ is symmetric. 
\end{proof}

The component $\bK Q_n$ 
is a $(\bK Q_0, \bK Q_0)$-bimodule
with a $\bK$-basis given by paths of length $n$. 
Restricting the left and right actions along the isomorphism 
$\iota_0$ from \cref{everything}
makes $\bK Q_n$ into an $(A_\bK, A_\bK)$-bimodule.
Let 
\begin{equation}\label{me}
\iota_1\colon B_\bK \iso 
\bK Q_1
\end{equation}
be the composition of the isomorphism
$\jmath_1\colon B_\bK \iso \bigoplus_{i=1}^l p_i A_\bK$
from \cref{something} and the isomorphism
\begin{align}
\kappa\colon\bigoplus_{i=1}^l p_i A_\bK &\iso
\bK Q_1,&
\sum_{i=1}^l p_i f_i(x_1,\dots,x_l)
&\mapsto \sum_{i=1}^l \sum_{\eps \in \vertices}
f_i(\eps_1 y_1,\dots,\eps_l y_l) p_i 1_\eps 
\end{align}
for $f_i \in \bK[u_1,\dots,u_l]^{S_l}$, i.e.,
the isomorphism obtained by applying the isomorphism $\iota_0$ from \cref{everything}
to each summand.
This is an isomorphism of $(A_\bK, A_\bK)$-bimodules.
Also let \begin{equation}
T_{A_\bK}(B_\bK) = \bigoplus_{n \geq 0} T^n_{A_\bK}(B_\bK)
\end{equation}
be the tensor algebra of the $(A_\bK,A_\bK)$-bimodule $B_\bK$.

\begin{lem}\label{sun}
There is a unique $\bK$-algebra isomorphism
\begin{equation}
\iota\colon T_{A_\bK}(B_\bK) \iso
\bK Q
\end{equation}
extending the isomorphisms
$\iota_0\colon A_\bK \iso \bK Q_0$ and $\iota_1\colon B_\bK \iso \bK Q_1$
from \cref{rolling} and \cref{me}.
For every $n \geq 0$, 
the restriction $\iota_n$ of $\iota$
to $T^n_{A_\bK}(B_\bK)$ is an isomorphism
$\iota_n\colon T^n_{A_\bK}(B_\bK)\iso \bK Q_n$
of $(A_\bK, A_\bK)$-bimodules.
\end{lem}

\begin{proof}
This follows from the results so far because
the path algebra $\bK Q$ is naturally isomorphic to 
the tensor algebra
$T_{\bK Q_0}(\bK Q_1)$ of the $(\bK Q_0, \bK Q_0)$-bimodule $\bK Q_1$.
\end{proof}

Consider the $\bK$-linear category $\cQ$
with objects that are formal symbols 
$B^{n}\:(n \geq 0)$,
and morphisms defined by
\begin{equation}
\Hom_{\cQ}(B^{n}, B^{m})
\coloneq
\Hom_{\bK Q_0 \dash \bK Q_0} (\bK Q_n, \bK Q_m)
\end{equation}
for $m,n \geq 0$.
Composition $\circ$ in $\cQ$ is composition of
$(\bK Q_0, \bK Q_0)$-bimodule homomorphisms.
We have that
$$
\Hom_{\bK Q_0 \dash \bK Q_0} (\bK Q_n, \bK Q_m)
= \bigoplus_{\eps,\phi \in \vertices}
\Hom_{\bK} (1_{\phi} \bK Q_n 1_{\eps}, 1_{\phi} \bK Q_m 1_{\eps}).
$$
Let $I_n(\eps\rightarrow \phi)$ be the set of words
$\bi = i_1\dots i_n$ of length $n$ in the alphabet 
$\{1,\dots,l\}$ such that
$(t_{i_1} \circ\cdots\circ t_{i_n})(\eps) = \phi$.
Hence, the $\bK$-vector space
$1_{\phi} \bK Q_n 1_{\eps}$ has a canonical basis given by the paths 
$$
p_\bi 1_{\eps} = p_{i_1} \cdots p_{i_n} 1_{\eps}
= 1_{\phi} p_{i_1} \cdots p_{i_n} = 1_{\phi} p_\bi
$$
for $\bi \in I_n(\eps\rightarrow \phi)$, that is, paths in the quiver of length $n$ from $\eps$ to $\phi$.
The $\bK$-vector space
$\Hom_{\bK} (B^n, B^m)$
has a basis of matrix units
$e_{\bi,\bj}^{\phi,\eps}$ for $\eps,\phi \in \vertices$ and $\bi \in I_m(\eps\rightarrow\phi)$
and $\bj \in I_n(\eps\rightarrow\phi)$, where $e_{\bi,\bj}^{\phi,\eps}$ is 
the linear map
$p_{\bj'} 1_{\eps'}\mapsto\delta_{\bj,\bj'} \delta_{\eps,\eps'} p_\bi 1_{\eps}$.
We make $\cQ$ into a strict $\bK$-linear monoidal category
by defining the tensor product of objects by
$B^{n'} B^{n} \coloneq B^{n +n'}$
and the tensor product of morphisms by 
$e_{\bi',\bj'}^{\phi',\eps'} e_{\bi,\bj}^{\phi,\eps}
\coloneq \delta_{\eps',\phi} e_{\bi' \bi, \bj' \bj}^{\phi',\eps}$,
extended by bilinearity.
The following is a consequence of this definition combined with \cref{sun}:

\begin{theo}\label{closed}
There is an isomorphism of $\bK$-linear monoidal categories
$I\colon\Soergel_\bK \rightarrow \cQ$
mapping $B_\bK^{\circledast n}$ to $B^n$ and
defined on morphism spaces by the isomorphisms
\begin{align}
\Hom_{A_\bK\dash A_\bK}(B_\bK^{\circledast n}, B_\bK^{\circledast m})
&\iso
\Hom_{\bK Q_0\dash \bK Q_0}(\bK Q_n, \bK Q_m),
&
f \mapsto \iota_m \circ f \circ \iota_n^{-1}.\label{baby}
\end{align}
\end{theo}

Let $\Phi \coloneq I 
\circ\Theta_{l,\bK}\colon\CNB_l \otimes_C \bK
\rightarrow \cQ$
be the $\bK$-linear monoidal functor that is the 
composition of the $\bK$-linear monoidal 
functors from \cref{bruce,closed}.
It defines $\bK$-linear maps 
\begin{align}
\Phi^{m,n}\colon\Hom_{\CNB_l}(B^{\star n}, B^{\star m})\otimes_C \bK &\rightarrow \Hom_{\bK Q_0\dash \bK Q_0}(\bK Q_n, \bK Q_m),\\
f&\mapsto  \iota_m \circ \Theta_{l,\bK}^{m,n}(f) \circ \iota_n^{-1}
\end{align}
on morphism spaces for all $m,n \geq 0$.

\begin{lem}\label{straw}
Suppose that $1 \leq i,j \leq l$.
\begin{enumerate}
\item The endomorphism
$\operatorname{pr}_\eps\colon\bK Q_0 \rightarrow \bK Q_0$ defined by
multiplication by $1_\eps$ is in the image of $\Phi^{0,0}$
for every $\eps\in\vertices$.
\item
The projection
$\eta_i\colon\bK Q_1 \rightarrow \bK Q_1, p_{i'} 1_\eps \mapsto \delta_{i,i'} p_i 1_\eps$
is in the image of $\Phi^{1,1}$.
\item
The creation map $\gamma_i\colon\bK Q_0 \rightarrow \bK Q_2,
1_\eps \mapsto p_{ii} 1_\eps$
is in the image of $\Phi^{2,0}$.
\item The annihilation map
$\delta_i\colon\bK Q_2 \rightarrow \bK Q_0, p_{i' i''} 1_\eps \mapsto \delta_{i,i'} \delta_{i, i''} 1_\eps$
is in the image of $\Phi^{0,2}$.
\item
The flipped projection $\sigma_{i,j}\colon\bK Q_2 \rightarrow \bK Q_2,
p_{i' j'} 1_\eps \mapsto \delta_{i,i'} \delta_{j,j'} p_{ji} 1_\eps$
is in the image of $\Phi^{2,2}$.
\end{enumerate}
\end{lem}

\begin{proof}
(1). The image under $\Phi^{0,0}$
of $\;\Bubble{f}\;$
is the $\bK Q_0$-module endomorphism
of $\bK Q_0$ defined by multiplication by $\iota_0(f)$.
Hence, letting $e_\eps$ be as in \cref{lunatic}
and using the fact that $\iota_0(e_\eps) = 1_\eps$ by \cref{barking}, we have that
$\Phi^{0,0}(\;\Bubble{e_\eps}\;) = \operatorname{pr}_\eps$.

\vspace{2mm}
\noindent
(2). Let $\xi \coloneq 
\Phi^{1,1}\big(\begin{tikzpicture}[NB,anchorbase,scale=.9]
\draw (0.08,-.3) to (0.08,.3);
\closeddot{0.08,0};
\end{tikzpicture}\big)$.
Since $\Theta_{l,\bK}^{1,1}
\big(\begin{tikzpicture}[NB,anchorbase,scale=.9]
\draw (0.08,-.3) to (0.08,.3);
\closeddot{0.08,0};
\end{tikzpicture}\big)$ is right multiplication by $x_1$
by \cite[(5.1)]{BBE-cyclotomic},
the formula \cref{run} implies that 
$\xi(p_i 1_\eps) = \eps_i y_i p_i 1_\eps$
for $\eps \in \vertices$.
So $\xi^2$ acts on $p_i 1_\eps$ by multiplication by 
$y_i^2$.
Hence, $\eta_i = \prod_{j \neq i} (\xi^2-y_j^2 \id) / (y_i^2 - y_j^2)$, which is in the image of $\Phi^{1,1}$.  

\vspace{2mm}
\noindent
(3)--(4).
Let
$\gamma \coloneq \Phi^{2,0}\big(\ \begin{tikzpicture}[NB,anchorbase,scale=.8]
\draw (0.4,0.4) to[out=-90, in=0] (0.1,0);
\draw (0.1,0) to[out = 180, in = -90] (-0.2,0.4);
\end{tikzpicture}\ \big)$ and 
$\delta \coloneq \Phi^{0,2}\big(\ \begin{tikzpicture}[scale=.8,NB,anchorbase]
\draw (0.4,0) to[out=90, in=0] (0.1,0.4);
\draw (0.1,0.4) to[out = 180, in = 90] (-0.2,0);
\end{tikzpicture}\ \big)$.
We have that
$\gamma(1_\eps) = \sum_{i=1}^l c_{i,\eps} p_{ii} 1_\eps$
and
$\delta(p_{ij} 1_\eps) = \delta_{i,j} d_{i,\eps} 1_\eps$
for some scalars $c_{i,\eps}, d_{i,\eps} \in \bK$.
Applying $\Phi$ to the zig-zag identities in $\CNB_l$
and evaluating the result on $p_i 1_\eps$
gives
\begin{align}\label{fromoregon}
d_{i,t_i(\eps)} c_{i,\eps} = &
1 = d_{i,\eps} c_{i,t_i(\eps)}.
\end{align}
Hence, all of the scalars 
$c_{i,\eps}$ and $d_{i,\eps}$ are non-zero.
Then $\gamma_i = \sum_{\eps \in \vertices} 
c_{i,\eps}^{-1} (\eta_i \eta_i) \circ (\gamma \operatorname{pr}_\eps)$
and $\delta_i = \sum_{\eps \in \vertices}
d_{i,\eps}^{-1} \delta \circ (\eta_i \eta_i \operatorname{pr}_\eps)$.

\vspace{2mm}
\noindent
(5).
Let $\gamma, \delta$ be as in the previous paragraph.
Let $\sigma \coloneq \Phi^{2,2}\big(\ \begin{tikzpicture}[NB,anchorbase,scale=.7]
\draw (0.28,-.3) to (-0.28,.4);
\draw (-0.28,-.3) to (0.28,.4);
\end{tikzpicture}\ \big)$, 
$\xi_1 \coloneq 
\Phi^{2,2}\big(\begin{tikzpicture}[NB,anchorbase,scale=.7]
\draw (0.0,-.3) to (0.0,.3);
\closeddot{0.0,0};
\draw (0.4,-.3) to (0.4,.3);
\end{tikzpicture}\ \big)$
and $\xi_2 \coloneq 
\Phi^{2,2}\big(\ \begin{tikzpicture}[NB,anchorbase,scale=.7]
\draw (0.0,-.3) to (0.0,.3);
\closeddot{0.0,0};
\draw (-0.4,-.3) to (-0.4,.3);
\end{tikzpicture}\big)$.
Fix $\eps \in \vertices$ and $1 \leq i,j \leq l$
with $i \neq j$, and consider the restrictions of these endomorphisms
to $1_{t_i(t_j(\eps))} \bK Q_2 1_\eps$, which has basis
$p_{ij} 1_\eps, p_{ji} 1_\eps$.
The matrices of $\xi_1$ and $\xi_2$
on this 2-dimensional space
are
$\left(\begin{smallmatrix}
\eps_i y_i&0\\
0&\eps_j y_j
\end{smallmatrix}\right)$ and 
$\left(\begin{smallmatrix}
\eps_j y_j&0\\
0&\eps_i y_i
\end{smallmatrix}\right)$, respectively,
and the matrix of $\sigma$ is
$\left(\begin{smallmatrix}
a&b\\
c&d
\end{smallmatrix}\right)$
for some $a,b,c,d \in \bK$.
As $i \neq j$, we have that 
$\delta(p_{ij} 1_\eps) = 0$. The relations in $\CNB_l$
imply that $\xi_1\circ \sigma -\sigma\circ \xi_2 = \id - \gamma \circ \delta$
and $\sigma\circ \sigma = 0$, 
from which we get the matrix equations
\begin{align*}
\begin{pmatrix}
\eps_i y_i a - a\eps_j y_j&0\\
0&\eps_j y_j d - d \eps_i y_i
\end{pmatrix}
&=
\begin{pmatrix}
1&0\\
0&1
\end{pmatrix},&
\begin{pmatrix}
a^2+bc&ab+bd\\
ac+dc&bc+d^2
\end{pmatrix}&=
\begin{pmatrix}
0&0\\
0&0
\end{pmatrix}.
\end{align*}
It follows that $a = -d = (\eps_i y_i - \eps_j y_j)^{-1}\neq 0$ 
and $bc = -a^2 = -(\eps_i y_i - \eps_j y_j)^{-2} \neq 0$.
The first columns of the matrices of $\sigma$ and $\xi_1\circ \sigma$ are
$\left(\begin{smallmatrix}a\\c\end{smallmatrix}\right)$
and $\left(\begin{smallmatrix}\eps_i y_i a\\
\eps_j y_j c\end{smallmatrix}\right)$.
Since $a$ and $c$ are non-zero, these are linearly independent, so there exist
$\lambda_{i,j;\eps},\mu_{i,j;\eps}\in\bK$ such that
$(\lambda_{i,j;\eps}\sigma+
\mu_{i,j;\eps}\xi_1\circ \sigma)
(p_{ij}1_\eps)
=p_{ji}1_\eps$.
Hence, for $i \neq j$, we have that
$\sigma_{i,j} = \sum_{\eps \in \vertices} 
(\lambda_{i,j;\eps} \sigma + \mu_{i,j;\eps} \xi_1\circ \sigma) \circ (\eta_i \eta_j \operatorname{pr}_\eps)$, which is in the image of $\Phi^{2,2}$.
Also $\sigma_{i,i} = \sum_{\eps \in \vertices}
\eta_i \eta_i \operatorname{pr}_\eps$, which is in the image.
\end{proof}

\begin{rem}
We do not need such fine detail, but note that the constants $c_{i,\eps}, d_{i,\eps}$ and the matrix entries $b$ and $c$ in the proof of \cref{straw} are computed explicitly in \cref{newerformulae} below.
\end{rem}

\begin{theo}\label{BBE-proof}
The $\bK$-linear map 
$\Phi^{0,2k}$
is surjective for all $k \geq 0$.
\end{theo}

\begin{proof}
The space $\Hom_{\bK Q_0\dash \bK Q_0}(\bK Q_{2k}, \bK Q_0)$ has basis $q_{\bi} 1_\eps$ for $\eps \in \vertices$
and $\bi \in I_{2k}(\eps \rightarrow \eps)$ 
such that $q_\bi 1_\eps (p_{\bi'} 1_{\eps'}) = \delta_{\bi,\bi'} \delta_{\eps,\eps'} 1_\eps$.
We need to show that each of these $q_{\bi} 1_\eps$
is in the image of $\Phi^{0,2k}$.
Let $\bj$ be the sequence $\bi$ rearranged into weakly increasing order. 
Since $\bi$ defines a closed path, each letter occurs an even number of times. Thus, $\bj$ is a concatenation of $k$ double 
letter pairs from the set 
$\{11, 22, \dots, ll\}$.
Hence, by \cref{straw}(4), there is 
$D$ in the image of $\Phi^{0,2k}$ such that
$D (p_{\bj} 1_\eps) = 1_\eps$.
By \cref{straw}(5), there is $S$ in the image of
$\Phi^{2k,2k}$ such that
$S (p_{\bi} 1_\eps) = p_{\bj} 1_\eps$.
Then $q_\bi 1_\eps = D \circ S \circ (\eta_{i_1} \cdots \eta_{i_{2k}}\operatorname{pr}_\eps)$, which is in the image of $\Phi^{0,2k}$ by \cref{straw}(1)--(2).
\end{proof}

\begin{proof}[Proof of \cref{theorem1}]
Since $\iota_0$ and $\iota_{2k}$ are isomorphisms by \cref{sun}, surjectivity of $\Phi^{0,2k}$
implies that $\Theta_{l,\bK}^{0,2k}$ is surjective for all $k \geq 0$. \cref{BBE-conj} follows from this as discussed after \cref{bruce}.
\end{proof}

\subsection{Algebraic formulae for cups, caps and crossings}
Continue with $R$, $A$, $B$ and $C$ as in \cref{ACdef,Rdef,Bdef}
and $\bK = \Frac(R)$.
So far in this section,
we have constructed a graded $C$-linear monoidal 
equivalence 
$$
\Theta_l\colon\CNB_l \rightarrow \Soergel
$$
from 
the cyclotomic nil-Brauer category of level $l$ to the monoidal 
subcategory $\Soergel$ of $\gbim{A}{A}$
generated by the $(A,A)$-bimodule $B$,
thereby proving \cref{BBE-conj}.
Also,
we have constructed a $\bK$-linear monoidal
equivalence $$
\Phi\colon\CNB_l \otimes_C \bK
\rightarrow \cQ
$$
from the base change $\CNB_l\otimes_C \bK$
to a $\bK$-linear monoidal category $\cQ$ constructed from the path algebra of the quiver $Q$ arising from the $l$-dimensional hypercube; by definition, $\Phi=I \circ \Theta_{l,\bK}$ 
where $\Theta_{l,\bK}$ is the functor from \cref{bruce}
and $I$ is from \cref{closed}.

In the proof of \cref{BBE-conj},
we used explicit descriptions of
$\Theta_l^{0,0}\big(\ \Bubble{f}\ \big)$
and
$\Theta_l^{1,1}\big(\begin{tikzpicture}[NB,anchorbase]
\draw (0.08,-.3) to (0.08,.3);
\closeddot{0.08,0};
\end{tikzpicture}\big)$ but,
surprisingly, we did not need to know
$\Theta_l^{2,0}\big(\ \begin{tikzpicture}[NB,anchorbase]
\draw (0.4,0.4) to[out=-90, in=0] (0.1,0);
\draw (0.1,0) to[out = 180, in = -90] (-0.2,0.4);
\end{tikzpicture}\ \big)$, 
$\Theta_l^{0,2}\big(\ \begin{tikzpicture}[NB,anchorbase]
\draw (0.4,0) to[out=90, in=0] (0.1,0.4);
\draw (0.1,0.4) to[out = 180, in = 90] (-0.2,0);
\end{tikzpicture}\ \big)$ or $\Theta_l^{2,2}\big(\ \begin{tikzpicture}[NB,anchorbase,scale=.8]
\draw (0.28,-.3) to (-0.28,.4);
\draw (-0.28,-.3) to (0.28,.4);
\end{tikzpicture}\ \big)$.
Explicit diagrammatic descriptions for these
are given in \cite[Th.~5.1]{BBE-cyclotomic}.
Our next theorem gives purely algebraic formulae. The formula in (5) was provided by ChatGPT.
The first author tried but failed to derive such a formula when writing \cite{BBE-cyclotomic}. This formula will not be needed subsequently.

\begin{theo}\label{newformulae}
Let $f \in A$ be a symmetric polynomial and $r,s \geq 0$.
Let
\begin{equation}
G \coloneq \sum_{j=0}^{l-1} e_j(x_2,\dots,x_l)\otimes x_1^{l-1-j} \in B\otimes_A B,
\end{equation}
which is the expansion of
$\prod_{k=2}^l (1\otimes x_1+x_k\otimes 1)$. 
\begin{enumerate}
\item 
$\Theta_l^{0,0}\big(\ \Bubble{f}\ \big)\colon A \rightarrow A$ is multiplication by $f$.
\item 
$\Theta_l^{1,1}\big(\begin{tikzpicture}[NB,anchorbase,scale=.9]
\draw (0.08,-.3) to (0.08,.3);
\closeddot{0.08,0};
\end{tikzpicture}\big)\colon B \rightarrow B$
maps $x_1^r f \mapsto x_1^{r+1} f$.
\item 
$\Theta_l^{2,0}\big(\ \begin{tikzpicture}[NB,anchorbase,scale=.8]
\draw (0.4,0.4) to[out=-90, in=0] (0.1,0);
\draw (0.1,0) to[out = 180, in = -90] (-0.2,0.4);
\end{tikzpicture}\ \big)\colon A \rightarrow B \otimes_A B$
maps $f$
to 
$G f$.
\item
$\Theta_l^{0,2}\big(\ \begin{tikzpicture}[NB,anchorbase,scale=.8]
\draw (0.4,0) to[out=90, in=0] (0.1,0.4);
\draw (0.1,0.4) to[out = 180, in = 90] (-0.2,0);
\end{tikzpicture}\ \big)\colon B \otimes_A B \rightarrow A$ maps $ x_1^r \otimes x_1^s f$ to 
$(-1)^{l+r-1} h_{r+s+1-l}(x_1,\dots,x_l) f$.
\item 
$\Theta_l^{2,2}\big(\ \begin{tikzpicture}[NB,anchorbase,scale=.7]
\draw (0.28,-.3) to (-0.28,.4);
\draw (-0.28,-.3) to (0.28,.4);
\end{tikzpicture}\ \big)\colon B\otimes_A B \rightarrow B\otimes_A B$ maps
$x_1^r \otimes x_1^s f$ to 
$$
\frac{u^r v^s - u^s v^r}{u-v}f \bigg|_{\substack{u=x_1\otimes 1\\v = 1 \otimes x_1}} \!\!+
(-1)^{l+r-1} 
G h_{r+s-l}(x_1, -x_1, x_2,\dots,x_l)f.
$$
\end{enumerate}
\end{theo}

\begin{proof}
(1)--(2). These are restatements of 
\cref{thetaprops}.

\vspace{2mm}
\noindent
(3)--(4).
These follow from the diagrammatic descriptions given in \cite[Th.~5.1]{BBE-cyclotomic}.

\vspace{2mm}
\noindent
(5).
Let
$\gamma, \delta, \sigma, \xi_1$ and $\xi_2$ be the images under $\Theta_l$
of $\ \begin{tikzpicture}[NB,anchorbase,scale=.8]
\draw (0.4,0.4) to[out=-90, in=0] (0.1,0);
\draw (0.1,0) to[out = 180, in = -90] (-0.2,0.4);
\end{tikzpicture}\,$, 
$\begin{tikzpicture}[NB,anchorbase,scale=.8]
\draw (0.4,0) to[out=90, in=0] (0.1,0.4);
\draw (0.1,0.4) to[out = 180, in = 90] (-0.2,0);
\end{tikzpicture}\ $,
 $\begin{tikzpicture}[NB,anchorbase,scale=.7]
\draw (0.28,-.3) to (-0.28,.4);
\draw (-0.28,-.3) to (0.28,.4);
\end{tikzpicture}\ $, 
$\begin{tikzpicture}[NB,anchorbase,scale=.7]
\draw (0.0,-.35) to (0.0,.35);
\closeddot{0.0,0};
\draw (0.4,-.35) to (0.4,.35);
\end{tikzpicture}\ $
and $\begin{tikzpicture}[NB,anchorbase,scale=.7]
\draw (0.0,-.35) to (0.0,.35);
\closeddot{0.0,0};
\draw (-0.4,-.35) to (-0.4,.35);
\end{tikzpicture}$, respectively.
Since the crossing is of degree $-2$ and $1 \otimes 1$
is of minimal degree in $B \otimes_A B$, 
we have that $\sigma (1 \otimes 1) = 0$.
Applying $\Theta_l$ to the dot slide relation for the crossing in
\cref{rels4} and to its image under the symmetry $\Rsym$ from \cref{R},
we obtain 
$\sigma\circ \xi_1 = \xi_2 \circ \sigma + \id - \gamma \circ \delta$
and $\sigma \circ \xi_2 = \xi_1 \circ \sigma + \gamma \circ \delta - \id$. Combined with the results in (1)--(4), it follows that
\begin{align*}
\sigma(x_1^{r+1} \otimes x_1^s) &= \xi_2(\sigma(x_1^r \otimes x_1^s))+x_1^r \otimes x_1^s
-(-1)^{l+r-1}G  h_{r+s+1-l}(x_1,\dots,x_l),\\
\sigma(1 \otimes x_1^{s+1}) &=\xi_1(\sigma(1\otimes x_1^s))+
(-1)^{l-1}G h_{s+1-l}(x_1,\dots,x_l)- 1\otimes x_1^s.
\end{align*}
Using these, the formula (5) can be established by induction on $r+s$. In doing this, the identities
$(\xi_1+\xi_2)(\gamma(1_A))=0$ 
and $h_{n+1}(x_1,-x_1,x_2,\dots,x_l) + x_1 h_n(x_1,-x_1,x_2,\dots,x_l) = h_{n+1}(x_1,\dots,x_l)$ are useful.
We omit details.
\end{proof}

The matrices for
$\Phi^{2,0}\big(\ \begin{tikzpicture}[NB,anchorbase]
\draw (0.4,0.4) to[out=-90, in=0] (0.1,0);
\draw (0.1,0) to[out = 180, in = -90] (-0.2,0.4);
\end{tikzpicture}\ \big)$, 
$\Phi^{0,2}\big(\ \begin{tikzpicture}[NB,anchorbase]
\draw (0.4,0) to[out=90, in=0] (0.1,0.4);
\draw (0.1,0.4) to[out = 180, in = 90] (-0.2,0);
\end{tikzpicture}\ \big)$ and $\Phi^{2,2}\big(\ \begin{tikzpicture}[NB,anchorbase,scale=.8]
\draw (0.28,-.3) to (-0.28,.4);
\draw (-0.28,-.3) to (0.28,.4);
\end{tikzpicture}\ \big)$ appeared implicitly in the proof of \cref{straw}. The following gives explicit formulae for the matrix entries and will be used in the proof of \cref{notzero}.

\begin{cor}\label{newerformulae}
Let $c_{i,\eps} \coloneq \prod_{k \neq i} (\eps_i y_i +\eps_k y_k)$ and
$d_{i,\eps}\coloneq
\prod_{k \neq i} (\eps_k y_k -\eps_i y_i)^{-1}$
for $1 \leq i \leq l$ and $\eps \in \vertices$.
Let $f = f(x_1,\dots,x_l) \in A$ be a symmetric polynomial.
\begin{enumerate}
\item 
$\Phi^{0,0}\big(\ \Bubble{f}\ \big)\colon\bK Q_0 \rightarrow \bK Q_0$
is the $\bK$-linear map $1_\eps
\mapsto f(\eps_1 y_1,\dots,\eps_l y_l)1_\eps$.
\item 
$\Phi^{1,1}\big(\begin{tikzpicture}[NB,anchorbase,scale=.9]
\draw (0.08,-.3) to (0.08,.3);
\closeddot{0.08,0};
\end{tikzpicture}\big)\colon\bK Q_1 \rightarrow \bK Q_1$ 
is the $\bK$-linear map 
$p_i 1_\eps \mapsto  \eps_i y_i p_i 1_\eps$.
\item 
$\Phi^{2,0}\big(\ \begin{tikzpicture}[NB,anchorbase,scale=.9]
\draw (0.4,0.4) to[out=-90, in=0] (0.1,0);
\draw (0.1,0) to[out = 180, in = -90] (-0.2,0.4);
\end{tikzpicture}\ \big)\colon\bK Q_0 \rightarrow \bK Q_2$ is the 
$\bK$-linear map $1_\eps\mapsto\sum_{i=1}^l
c_{i,\eps}
p_{ii} 1_\eps$.
\item
$\Phi^{0,2}\big(\ \begin{tikzpicture}[NB,anchorbase,scale=.8]
\draw (0.4,0) to[out=90, in=0] (0.1,0.4);
\draw (0.1,0.4) to[out = 180, in = 90] (-0.2,0);
\end{tikzpicture}\ \big)\colon \bK Q_2 \rightarrow \bK Q_0$
is the $\bK$-linear map 
$p_{ij} 1_\eps\mapsto \delta_{i,j} 
d_{i,\eps}1_\eps$.
\item 
$\Phi^{2,2}\big(\ \begin{tikzpicture}[NB,anchorbase,scale=.7]
\draw (0.28,-.3) to (-0.28,.4);
\draw (-0.28,-.3) to (0.28,.4);
\end{tikzpicture}\ \big)\colon \bK Q_2 \rightarrow \bK Q_2$
is the $\bK$-linear map
$$
p_{ij} 1_\eps \mapsto 
\begin{dcases}
(\eps_i y_i - \eps_j y_j)^{-1}(p_{ij} 1_\eps + p_{ji} 1_\eps)
&\text{if $i \neq j$}\\
\sum_{k=1}^l(\eps_i y_i + \eps_k y_k)^{-1}(c_{k,\eps} d_{i,\eps}-\delta_{i,k}) p_{kk} 1_\eps
&\text{if $i=j$.}
\end{dcases}
$$
\end{enumerate}
\end{cor}

\begin{proof}
(1)--(2). These follow from \cref{newformulae}(1)--(2) and \cref{rolling,run}. We already used this in the proof of \cref{straw}(1)--(2).

\vspace{2mm}
\noindent
(3). Taking $f \coloneq e_\eps$ in \cref{newformulae}(3) (after base change) 
and using \cref{barking,run} shows that
$\Phi^{2,0}\big(\ \begin{tikzpicture}[NB,anchorbase]
\draw (0.4,0.4) to[out=-90, in=0] (0.1,0);
\draw (0.1,0) to[out = 180, in = -90] (-0.2,0.4);
\end{tikzpicture}\ \big)$ maps $1_\eps$ to
$\sum_{i=1}^l \left(\prod_{k \neq i} (\eps_i y_i + \eps_k y_k)\right)
p_{ii} 1_\eps$.

\vspace{2mm}
\noindent
(4). This follows from (3) using \cref{fromoregon}.

\vspace{2mm}
\noindent
(5). This can be deduced from \cref{newformulae}(5), but it is easier to prove it directly.
Fix $\eps \in \vertices$ and let $\gamma,\delta,\sigma,\xi_1$ and $\xi_2$ denote the images
of the cup, cap, crossing and dots
under $\Phi$ as in the proof of \cref{newformulae}(5).

\vspace{1mm}
\noindent
{\underline{Case 1}:} $i \neq j$.
We computed the matrix of
$\sigma$ on the space spanned by 
$p_{ij}1_\eps$ and $p_{ji}1_\eps$
in the proof of
\cref{straw}(5): it equals
$\left(\begin{smallmatrix}
(\eps_i y_i-\eps_j y_j)^{-1}&b\\
c&-(\eps_i y_i-\eps_j y_j)^{-1}
\end{smallmatrix}\right)$.
By the proof of \cref{newformulae}(5), 
the crossing annihilates $1\otimes1 \in B\otimes_A B$.
Since $\iota_2(1\otimes 1)$ is the sum of all
paths of length 2 in $Q$, it follows after base change 
that $\sigma(p_{ij}1_\eps+p_{ji}1_\eps)=0$.
Thus $b=-(\eps_i y_i-\eps_j y_j)^{-1}$ and $c=(\eps_i y_i-\eps_j y_j)^{-1}$.

\vspace{1mm}
\noindent
{\underline{Case 2}:} $i = j$.
Write
$\sigma(p_{ii}1_\eps)=\sum_{k=1}^l s_{k,i}p_{kk}1_\eps$.
We have that
$\xi_1(p_{kk}1_\eps)=-\eps_k y_k p_{kk}1_\eps$
and $\xi_2(p_{ii}1_\eps)=\eps_i y_i p_{ii}1_\eps$.
So the relation
$\xi_1 \circ \sigma - \sigma\circ\xi_2 = \id-\gamma\circ\delta$ evaluated on $p_{ii} 1_\eps$
gives that
$(\eps_k y_k+\eps_i y_i)s_{k,i}
=c_{k,\eps}d_{i,\eps}-\delta_{i,k}$.
Therefore
$s_{k,i}
=(\eps_i y_i+\eps_k y_k)^{-1}(c_{k,\eps}d_{i,\eps}-\delta_{i,k}).$
\end{proof}

\setcounter{section}{3}

\section{Nil-Brauer categorifications}\label{sec-categorification}

Next, we introduce the notion of a {\em nil-Brauer categorification}. These come in two flavors: Abelian or Karoubian. 
The cyclotomic nil-Brauer categories $\CNB_l$ are 
of importance because they are universal for Karoubian nil-Brauer categorifications generated by a single object.
Throughout the section, we forget the grading on $\NB_t$ and $\CNB_l$, viewing them simply as strict $\kk$-linear monoidal categories; with obvious modifications to the definitions, one could develop a similar theory of 
graded nil-Brauer categorifications.

\subsection{Abelian and Karoubian categorifications}
We will be interested subsequently in strict left $\NB_t$-module categories. Such a category $\catR$ is a $\kk$-linear category
equipped with a $\kk$-linear endofunctor $B\colon\catR \rightarrow \catR$
 and natural transformations
\begin{align*}
\begin{tikzpicture}[NB,anchorbase]
\draw (0.08,-.3) to (0.08,.4);
\closeddot{0.08,.05};
\end{tikzpicture}
&\colon B\Rightarrow B,&
\begin{tikzpicture}[NB,anchorbase]
\draw (0.28,-.3) to (-0.28,.4);
	\draw (-0.28,-.3) to (0.28,.4);
\end{tikzpicture}
&\colon B^2 \Rightarrow B^2,
&
\begin{tikzpicture}[NB,anchorbase]
\draw (0.4,0) to[out=90, in=0] (0.1,0.4);
\draw (0.1,0.4) to[out = 180, in = 90] (-0.2,0);
\end{tikzpicture}
&\colon B^2\Rightarrow\id_\catR,&
\begin{tikzpicture}[NB,anchorbase]
\draw (0.4,0.4) to[out=-90, in=0] (0.1,0);
\draw (0.1,0) to[out = 180, in = -90] (-0.2,0.4);
\end{tikzpicture}
&\colon\id_\catR \Rightarrow B^2
\end{align*}
satisfying the relations \cref{rels2,rels3,rels4,rels1} for some value of $t \in \{0,1\}$.
We will use string calculus to denote morphisms in $\catR$, denoting objects of $\catR$ by a green string
labelled by the object in question on the right hand boundary of a string diagram.
For example, for $V \in \catR$, 
\begin{equation}\label{xV}
x_V \coloneq
\begin{tikzpicture}[NB,centerzero,scale=1.4]
\draw (0.08,-.15) to (0.08,.25);
\draw[gcolor] (0.38,-.15) to (0.38,.25);
\closeddot{0.08,.05};
\node at (.6,.05) {\objlabel{V}};
\end{tikzpicture}
\end{equation}
is the endomorphism of $BV$ defined by evaluating the natural transformation defined by the dot on the object $V$.
We denote a morphism $f\colon V_1 \rightarrow V_2$ in $\catR$
by inserting a coupon labelled by $f$ onto this string.
Dotted bubbles in $\NB_t$ act on $\catR$ as elements of the center $$
Z(\catR) \coloneq \End(\id_\catR)
$$ of the category.
In particular, the generating function $q(u) \in \End_{\NB_t}(\one)\llbracket u^{-1}\rrbracket$
evaluates to an element of $Z(\catR)\llbracket u^{-1}\rrbracket$.
We use the notation $Z_V$ to denote the center
of the endomorphism algebra of an object $V\in \catR$. Let $q_V(u) \in Z_V\llbracket u^{-1}\rrbracket$ be the formal power series obtained by evaluating $q(u)$ on $V$.

By a {\em locally finite Karoubian category}, we mean a $\kk$-linear category which is additive and idempotent complete with finite-dimensional morphism spaces.
In such a category, it makes sense to talk about indecomposable objects. They are exactly the objects whose endomorphism algebra is local.
The Krull-Schmidt Theorem holds in any locally finite Karoubian category.

By a {\em locally finite Abelian category}, we mean
a $\kk$-linear Abelian category whose objects are of finite length and whose morphism spaces are finite-dimensional over $\kk$. Locally finite Abelian categories are locally finite Karoubian, but not vice versa.
The Jordan-H\"older Theorem holds in any locally finite Abelian category. 

\begin{defin}\label{nbc}
A {\em nil-Brauer categorification} is a
strict left $\NB_t$-module category $\catR$ 
for some $t \in \{0,1\}$, such that
$\catR$ is either locally finite Karoubian or locally finite Abelian. We refer to $t$ as the {\em type}
of the nil-Brauer categorification $\catR$.
\end{defin}

Let $\catR$ be a nil-Brauer categorification.
Since $\catR$ is additive and idempotent complete,
the strict $\kk$-linear functor
$\NB_t \rightarrow \END_\kk(\catR)$ arising from the categorical action 
induces a $\kk$-linear functor
$\Kar(\NB_t) \rightarrow \END_\kk(\catR)$, where $\Kar(\NB_t)$ is the additive Karoubi envelope of $\NB_t$
and $\END_\kk(\catR)$ is the strict $\kk$-linear monoidal category of $\kk$-linear endofunctors and natural transformations.
Using $B^{(n)}$ now to denote $[B^{\star n}, \e_n]$, i.e., we have forgotten the grading,
we obtain an endofunctor $B^{(n)}\colon\catR \rightarrow \catR$
for each $n \in \N$.

We use the term {\em equivariant functor} 
for a morphism of strict left $\NB_t$-module categories.
Thus, if $\catR$ and $\catS$ are nil-Brauer categorifications of the same type,
an equivariant functor between them is the data of
a $\kk$-linear functor $F\colon\catR \rightarrow \catS$
plus a natural isomorphism
$\mu\colon F \circ B \Iso B \circ F$ such that
\begin{align*}
\begin{tikzpicture}[NB,anchorbase,scale=1.4]
\draw[densely dashed]  (0.25,.3) to (-0.25,-.3);
\draw (0.25,-.3) to (-0.25,.3);
\closeddot{-0.12,0.145};
\end{tikzpicture}
&=
\begin{tikzpicture}[NB,anchorbase,scale=1.4]
\draw[densely dashed]  (0.25,.3) to (-0.25,-.3);
\draw(0.25,-.3) to (-0.25,.3);
\closeddot{.12,-0.145};
\end{tikzpicture}\ ,&
\begin{tikzpicture}[NB,anchorbase,scale=1.1]
\draw (0.5,0) to[out=90, in=0] (0.1,0.5);
\draw (0.1,0.5) to[out = 180, in = 90] (-0.3,0);
\draw[densely dashed] (0.1,0) to[out=90,in=-90] (-.3,.7);
\end{tikzpicture}
&=
\begin{tikzpicture}[NB,anchorbase,scale=1.1]
\draw (0.5,0) to[out=90, in=0] (0.1,0.5);
\draw (0.1,0.5) to[out = 180, in = 90] (-0.3,0);
\draw[densely dashed] (0.1,0) to[out=90,in=-90] (.5,.7);
\end{tikzpicture}\ ,&
\begin{tikzpicture}[NB,anchorbase]
\draw (0.45,.6) to (-0.45,-.6);
\draw (0.45,-.6) to (-0.45,.6);
\draw[densely dashed] (0,-.6) to[out=90,in=-90] (-.45,0);
\draw[densely dashed] (-0.45,0) to[out=90,in=-90] (0,0.6);
\end{tikzpicture}
&=
\begin{tikzpicture}[NB,anchorbase]
\draw (0.45,.6) to (-0.45,-.6);
\draw (0.45,-.6) to (-0.45,.6);
\draw[densely dashed] (0,-.6) to[out=90,in=-90] (.45,0);
\draw[densely dashed] (0.45,0) to[out=90,in=-90] (0,0.6);
\end{tikzpicture}\ ,
\end{align*}
where the dashed string denotes the functor $F$ with the string diagrams to its right and left representing natural transformations between endofunctors of the categories $\catR$ and $\catS$, respectively,
and the crossings involving one solid line and one dashed line 
represent the natural transformation $\mu$ and its two-sided inverse. Compatibility with the cup follows from compatibility with the cap
and the zig-zag identities \cref{rels2}.

\subsection{Universal property of cyclotomic nil-Brauer categories}
We assume for the rest of the section that
\medskip
\begin{center}
\fbox{
\begin{minipage}{0.48\textwidth}
$\catR$ is a nil-Brauer categorification of type $t$.
\end{minipage}
}
\end{center}
\medskip
Recall that $x_V$ denotes the endomorphism of $BV$ defined by the action of the dot.
For an object $V \in \catR$, 
there is an algebra homomorphism
\begin{align}
\kk[u] &\rightarrow \End_{\catR}(BV),
&
u&\mapsto x_V.
\end{align}
Since $\End_{\catR}(BV)$ is finite dimensional, this homomorphism is not injective, so its kernel is a non-zero ideal of the PID $\kk[u]$. Let $m_V(u)$ be the unique monic polynomial in $\kk[u]$ which generates this ideal.
We will also consider evaluations
$f(x_V)$ of polynomials $f(u) \in Z_V[u]$ at $x_V$,
meaning the morphism
$\begin{tikzpicture}[NB,baseline = -2mm,scale=1]
\draw[-] (-0.2,-.4) to (-0.2,.4);
\draw[-,gcolor] (0.5,.4) to (0.5,-.4)\botlabel{V};
\objpin{-.2,0}{.5,0}{f(x)};
\end{tikzpicture}\colon BV \rightarrow BV$ obtained by regarding the coefficients of $f$ as endomorphisms of $V$.

\begin{lem}\label{mood}
Let $V$ be a non-zero object of $\catR$.
There exists a polynomial
$f(u)$ of minimal degree amongst all monic polynomials
in $Z_V[u]$ which vanish on evaluation at $x_V$, such that
\begin{equation}\label{iden}
q_V(u) = (-1)^t \frac{f(-u)}{f(u)}.
\end{equation}
Moreover, $\deg(f) \equiv t \pmod{2}$.
\end{lem}

\begin{proof}
For existence, 
monic polynomials which vanish on evaluation at $x_V$
exist because $m_V(u)\in\kk[u]\subseteq Z_V[u]$ is one. Choose one that is of minimal degree amongst all such monic polynomials in $Z_V[u]$. 
By \cite[Th.~3.10]{BWWiquantum}, 
it can be replaced by another monic polynomial vanishing on  evaluation at $x_V$ which is of the same minimal degree
and also satisfies
\cref{iden}.
The final parity assertion follows by comparing leading coefficients in \cref{iden}.
\end{proof}

Suppose that $l \geq 0$ satisfies $l \equiv t \pmod{2}$.
By \cref{CNBone}, the algebra
$\End_{\CNB_l}(\one)$ is naturally identified
with the algebra $A = \kk[x_1,\dots,x_l]^{S_l}$ of symmetric polynomials\footnote{The proof in \cref{sec-BBE} only treated $l \geq 1$, but this statement is true for trivial reasons when $l=0$.}.
In the following theorem, we are forgetting that $\CNB_l$ is a monoidal category, viewing it simply as a strict left $\NB_t$-module category. By \cref{theorem1}, morphism spaces of $\CNB_l$ are free graded right $A$-modules of finite graded rank which may be computed by the Soergel-Williamson hom formula (e.g., see \cite[Th.~3.12]{BBE-cyclotomic}).
For $l > 0$, $A$ is infinite-dimensional over $\kk$, so
$\CNB_l$ is not a Karoubian nil-Brauer categorification in the sense of \cref{nbc} as it is not locally finite.

\begin{theo}\label{univprop}
Let $V \in \catR$ be any non-zero object,
and choose a monic polynomial $f(u) \in Z_V[u]$ 
as in the conclusion of \cref{mood}. Set $l\coloneq\deg(f)$, so $l\equiv t\pmod{2}$.
There is a canonical equivariant functor
$$
\ev_{V,f}\colon\CNB_l
\rightarrow \catR
$$ 
mapping the generating object $\one$ of the $\NB_t$-module category $\CNB_l$ to $V$
and $(u-x_1) \cdots (u-x_l) \in \End_{\CNB_l}(\one)[u]$ to $f(u)$.
\end{theo}

\begin{proof}
There is a canonical equivariant functor $F\colon\NB_t \rightarrow \catR$
mapping $\one$ to $V$. It sends $B^{\star n}$ to $B^n V$. 
Because the elementary symmetric functions are algebraically independent, there is a unique algebra homomorphism $\theta\colon\Lambda \rightarrow \End_{\catR}(V)$
taking $u^l e(-u)$ to $f(u)$.
We claim that there is an
equivariant functor $\hat F\colon\NB^{[2]}_t \rightarrow \catR$ taking $B^{\star n}$ to $B^n V$ and a morphism
$\alpha \otimes \beta \in \Hom_{\NB_t}(B^{\star n}, B^{\star m})
\otimes_\Gamma \Lambda$
to $F(\alpha) \circ B^n\theta(\beta) \in \Hom_{\catR}(B^n V, B^m V)$.
To see this, 
it suffices to check that $\theta(q(u))\id_V = F\big(\ \Bubble{q(u)}\ \big)$.
This follows because $\theta$ takes $e(u)$ to $(-u)^{-l} f(-u)$, hence, it takes
$q(u) = e(u) h(u)$ 
to
$$
\theta(e(u)h(u))=\theta\left(\frac{e(u)}{e(-u)}\right)
= \frac{(-u)^{-l} f(-u)}{u^{-l} f(u)} = (-1)^t \frac{f(-u)}{f(u)} = q_V(u),
$$
using \cref{iden} for the last equality.
It remains to observe that $\hat F$ 
takes the generators of $\catI_l$ to 0 due to the 
definition of $f(u)$.
So it factors through the quotient $\CNB_l$ of $\NB^{[2]}_t$ 
to induce the equivariant functor $\ev_{V,f}$ from the statement of the theorem.
\end{proof}

\begin{cor}\label{boundedity}
For any $V \in \catR$, there exists $l\geq 0$
such that $B^{(n)} V = 0$ for all $n > l$.
\end{cor}

\begin{proof}
This is trivial if $V$ is a zero object, so assume that $V$ is non-zero.
Let $\ev_{V,f}\colon\CNB_l \rightarrow \catR$
be the functor from \cref{univprop} for some choice of the monic polynomial $f(u) \in Z_V[u]$.
It maps $B^{\star n}$ to $B^n V$.
Since $B^{(n)} = [B^{\star n}, \e_n]$, 
it follows that $B^{(n)} V$ is the summand of $B^n V$
defined by the idempotent $\ev_{V,f}(\e_n)$.
Now the corollary follows because the idempotent $\e_n$ is 0
in $\CNB_l$ for $n > l$ by \cref{chainrule}.
\end{proof}

\setcounter{section}{4}

\section{The split ibraid complex}\label{sec-ibraid}

Now we move on to the ibraid group symmetries part of the paper. We begin by recalling the formula for the ibraid group action on integrable modules of the split iquantum group of rank one from \cite{WZibraid}. 
In fact, there are two formulae corresponding to the two possible parameter choices $t=0$ or $t=1$. Then we define an explicit chain complex in $\uKar(\NB_t)$
which may be interpreted as 
a categorification of this formula. 
In a sense made precise in \cite{BEP}, the induced complex for the level $l$ 
cyclotomic quotient $\CNB_l$ is an 
analog of Chuang-Rouquier's Rickard complex \cite{ChuangRouquier-2008} arising from the Hermitian symmetric pairs of type $(D_l, A_{l-1})$;
the original Chuang-Rouquier-Rickard complexes are related to the Hermitian symmetric pairs
of type $(A_{l-1}, A_{n-1} \times A_{l-n-1})$.
\medskip
\begin{center}
\fbox{
\begin{minipage}{0.92\textwidth}
In this section, we assume that $t \in \{0,1\}$, $l \geq 0$
with $l \equiv t \pmod{2}$, and $m \coloneq (l-t)/2$.
\end{minipage}
}
\end{center}
\medskip

\subsection{Nil-Brauer categorifies the split iquantum group of rank one}\label{gradings}
We briefly recall some results about 
the $\Z[q,q^{-1}]$-algebras
$K_0(\NB_t)$ and $K_0(\CNB_l)$.
In \cite{BWWiquantum},
it is shown that $K_0(\NB_t)$ is isomorphic to 
the $\Z[q,q^{-1}]$-form $\U^\imath_t$ 
of the split iquantum group of rank one associated 
to $t \in \{0,1\}$ constructed in \cite{BW18QSP}.
To give more details, $\U^\imath_t$
is the $\Z[q,q^{-1}]$-subalgebra of the polynomial algebra 
$\Q(q)[b]$ which is free as
a $\Z[q,q^{-1}]$-module with basis given by the {\em idivided powers} $b^{(n)}\:(n \geq 0)$ defined recursively by $b^{(0)} = 1, b^{(1)} = b$, and
\begin{align}\label{idp-recursion}
b\; b^{(n)} = \begin{dcases}
[n+1]_q b^{(n+1)}+[n]_q b^{(n-1)}&\text{if $n \equiv t \pmod{2}$}\\
[n+1]_q b^{(n+1)}&\text{if $n \not\equiv t \pmod{2}$}
\end{dcases}
\end{align}
for $n \geq 1$.
This formula, which was discovered in \cite{BeW18}, 
matches \cref{tensorproductrule}.
The categorical counterpart of the idivided power $b^{(n)}$
is the indecomposable object $B^{(n)}$ of $\gKar(\NB_t)$ from \cref{idividedpower-categorification}.
Indeed, \cite[Th.~B]{BWWiquantum} shows that
there is an isomorphism of $\Z[q,q^{-1}]$-algebras
\begin{align}\label{iso1}
K_0(\NB_t) &\iso \U^\imath_t,&
[B^{(n)}] &\mapsto b^{(n)}.
\end{align}
Since $\Lambda^{[2]}$ is a connected $\N$-graded $\kk$-algebra,
base change from $\kk$ to $\Lambda^{[2]}$ does not change
the Grothendieck group, so we could just as well have written $K_0(\NB_t^{[2]})$ in the statement of this result.

In \cite{BBE-cyclotomic}, it is shown that $K_0(\CNB_l)$
is isomorphic to the quotient $\V(l)$ of 
$\U^\imath_t$ by the ideal generated by the idivided powers $b^{(n)}$ for $n > l$. More precisely, 
for $l \equiv t\pmod{2}$, there is a unique isomorphism
giving the bottom horizontal map of the following 
commutative diagram of $\Z[q,q^{-1}]$-algebra homomorphisms:
\begin{equation}\label{derm}
\begin{tikzcd}
K_0(\NB_t^{[2]})\arrow[d,twoheadrightarrow]\arrow["\sim",r]&\arrow[twoheadrightarrow,d]\U^\imath_t\\
K_0(\CNB_l)\arrow[r,"\sim"]&\V(l).
\end{tikzcd}
\end{equation}
The left hand map is induced by the quotient functor
$\NB_t^{[2]} \twoheadrightarrow \CNB_l$, the right hand map 
is the canonical quotient map, and the top map is the isomorphism \cref{iso1}.

In the previous paragraph, the notation $\V(l)$ 
is being used for the quotient because, from a different point of view, it is a $\Z[q,q^{-1}]$-form for the
irreducible highest weight module of quantum $\mathfrak{sl}_2$ of highest weight $l$. To explain this, let $\dot\U$ be Lusztig's modified $\Z[q,q^{-1}]$-form for $U_q(\mathfrak{sl}_2)$,
denoting its distinguished idempotents by $1_\lambda\:(\lambda \in \Z)$, and 
the divided powers in its Chevalley generators by
$f^{(n)} 1_\lambda \coloneq \frac{f^n}{[n]^!_q} 1_\lambda$ and $e^{(n)} 1_\lambda \coloneq \frac{e^n}{[n]^!_q} 1_\lambda$.
Then $\V(l)$ is the cyclic $\dot\U$-module generated by a vector
$\eta_l$ satisfying the relations 
\begin{align*}
1_\lambda\  \eta_l &= \delta_{\lambda,l} \eta_l,
&e^{(n)}1_\lambda\  \eta_l &= 0,
&f^{(l+n)}1_\lambda\  \eta_l &= 0
\end{align*}
for $\lambda \in \Z$ and $n > 0$.
The vectors $f^{(n)} \eta_l\:(0 \leq n \leq l)$ give the
{\em standard basis} for $\V(l)$ (which is also Lusztig's canonical basis).
Let $\U_t$ be the $\Z[q,q^{-1}]$-algebra 
consisting of matrices
$(a_{\lambda,\mu})_{\lambda,\mu \in t+2\Z} \in \prod_{\lambda,\mu \in t+2\Z} 1_\lambda \dot\U 1_\mu$  such that all but finitely many entries in each row and column are 0.
We are assuming that $l \equiv t \pmod{2}$,
so the 
action of $\dot\U$ on $\V(l)$ extends to an action of $\U_t$,
making $\V(l)$ into a cyclic $\U_t$-module generated by $\eta_l$.
There is an injective $\Z[q,q^{-1}]$-algebra homomorphism 
\begin{align}\label{embedding}
\U^\imath_t &\hookrightarrow \U_t,
&b &\mapsto \sum_{\lambda\in t+2\Z}
\bigl(f1_\lambda+q^{-\lambda-1}e1_\lambda\bigr).
\end{align}
The $\U^\imath_t$-module $\V(l)$ in the previous paragraph
is identified with the restriction of the $\U_t$-module $\V(l)$ along this embedding so that the image of $1$ is the cyclic vector $\eta_l$. 
The vectors $b^{(n)} \eta_l\:(0 \leq n \leq l)$
give another basis for $\V(l)$ as a free $\Z[q,q^{-1}]$-module, which is called the {\em icanonical basis}.
The isomorphism
$K_0(\CNB_l) \iso \V(l)$ from \cref{derm}
takes $[B^{(n)}]$ to $b^{(n)} \eta_l$.

The relationship between the icanonical basis and the standard basis of $\V(l)$ is expressed by the formula
\begin{equation}\label{joey}
b^{(n)} \eta_l = 
\begin{cases}
\displaystyle\sum_{i=0}^{\lfloor\frac{n}{2}\rfloor}
q^{-i(l+2i-n-1)}\qbinom{
(l+2i-n)/2
}{i}_{q^2} f^{(n-2i)} \eta_l
&\text{if $0 \leq n \leq l$ and $n \equiv t \pmod{2}$}\\
\displaystyle\sum_{i=0}^{\lfloor\frac{n}{2}\rfloor}
q^{-i(l+2i-n)}\qbinom{
(l+2i-n-1)/2
}{i}_{q^2} f^{(n-2i)} \eta_l
&\text{if $0 \leq n \leq l$ and $n \not\equiv t \pmod{2}$}
\\
0&\text{if $n > l$}.
\end{cases}
\end{equation}
This is deduced from results in \cite{BeW18} in \cite[Th.~2.15]{BBE-cyclotomic}.
The {\em bar involution} $\psi^\imath\colon\U^\imath_t \rightarrow \U^\imath_t$ is the anti-linear involution which leaves 
each of the icanonical basis vectors $b^{(n)}\:(n \geq 0)$ invariant. It descends to an anti-linear involution 
$\psi^\imath_l\colon\V(l)\rightarrow \V(l)$,
which fixes each of the basis vectors $b^{(n)} \eta_l\:(0 \leq n \leq l)$. 
We stress that 
$\psi^\imath_l$ 
is not the same as the bar involution $\psi_l\colon\V(l)\rightarrow \V(l)$ induced by the bar involution on $\U_t$ when $l \geq 2$. In particular, $\psi^\imath_l$ does not in general fix the standard basis vectors
$f^{(n)} \eta_l\:(0 \leq n \leq l)$. 

\subsection{The split rank one ibraid symmetry}\label{omega-recall}
Let $\U^\imath_t$ be as in the previous subsection.
Let
\begin{equation} \label{braid1}
\omega_t \coloneq \sum_{n \geq 0} 
(-q)^{n} b^{(2n+t)}.
\end{equation}
This is an element of a completion of $\U^\imath_t$.
It defines an endomorphism of any {\em integrable} $\U^\imath_t$-module, that is, a module which is free as a $\Z[q,q^{-1}]$-module
such that any vector is annihilated by the idivided powers
$b^{(n)}$ for $n \gg 0$.
As shown in \cite[(7.2)-(7.3), Lemma 7.3]{WZibraid}, acting with $\omega_t$ actually defines an {\em auto}morphism of any such module, with inverse 
defined by the action of  
\begin{equation}
\overline{\omega}_t \coloneq 
\sum_{n \geq 0} 
(-q)^{-n} b^{(2n+t)}.
\end{equation}
We recall by our standing assumptions in this section that
$l \equiv t\pmod{2}$ and $m=(l-t)/2$.

\begin{lem}\label{alem}
$\omega_t \eta_l = (-q)^m
f^{(l)} \eta_l.$
\end{lem}

\begin{proof}
This is a special case of \cite[Prop. 3.8]{WZibraid} (with $\ell=0$ therein).
\end{proof}

\subsection{The nil-Brauer ibraid complexes}
Now we introduce a chain complex $\Omega_t$:
\begin{equation}\label{brcomplex}
\cdots \stackrel{\partial_{n+1}}{\longrightarrow}
q^{n} B^{(2n+t)}
\stackrel{\partial_{n}}{\longrightarrow}
q^{n-1} B^{(2n-2+t)}\stackrel{\partial_{n-1}}{\longrightarrow}
\cdots \stackrel{\partial_2}{\longrightarrow} qB^{(2+t)} \stackrel{\partial_1}{\longrightarrow}
\stackrel{0}{B^{(t)}}\stackrel{\partial_0}{\longrightarrow} 0.
\end{equation}
This is a chain complex in $\uKar(\NB_t)$.
The superscript 0 indicates the position of homological degree 0.
To define $\partial_n$,
we have by \cref{idividedpower-categorification} that 
$q^n B^{(2n+t)}=\left[q^{2n(n+t)}B^{\star (2n+t)}, \e_{2n+t}\right]$ and
$q^{n-1} B^{(2n-2+t)}=
\left[q^{2(n-1)(n-1+t)} B^{\star (2n-2+t)},\e_{2n-2+t}\right]$
for $n \geq 1$.
Also 
\begin{align*}
&\Hom_{\uKar(\NB_t)}
(q^{2n(n+t)} B^{\star (2n+t)}, q^{2(n-1)(n-1+t)} B^{\star 
(2n-2+t)})
\\&\qquad= \left(q^{2(n-1)(n-1+t)-2n(n+t)} \Hom_{\NB_t}(B^{\star(2n+t)},B^{\star(2n-2+t)})\right)_0
\\&\qquad= \Hom_{\NB_t}(B^{\star(2n+t)},B^{\star(2n-2+t)})_{4n-2+2t}.
\end{align*}
So 
$$
\Hom_{\uKar(\NB_t)}\!\!\big(q^n B^{(2n+t)}, q^{n-1} B^{(2n-2+t)}\big)
=
\e_{2n-2+t} 
\Hom_{\NB_t}\!\!\big(B^{\star(2n+t)}, B^{\star(2n+t-2)}\big)_{\!4n-2+2t} \e_{2n+t}.
$$
By \cref{toosmall}, we have for $n \geq 1$ that
\begin{equation}\label{them}
\partial_n\coloneq
\begin{tikzpicture}[NB,scale=2.45,anchorbase]
\draw[line width=2.1pt] (0,-.7)\botlabel{2n+t} to (0,-.5);
\draw (0.1,-.25) to[out=90,in=90,looseness=2.2] (-.1,-.25);
\draw (.1,-.25) to [out=-90,in=40] (.01,-.5);
\draw (-.1,-.25) to [out=-90,in=140] (-.01,-.5);
\draw[ultra thick] (0,.1)\toplabel{2n-2+t} to (0,-.5);
\multcloseddot{0,-.6}{west}{\rho_{2n+t}};
\cross{0,0};
\node at (0,-.6){$\bullet$};
\end{tikzpicture}\ =\ 
\begin{tikzpicture}[NB,scale=5,anchorbase]
\draw[line width=2.1pt] (0,-.15)\botlabel{2n+t} to (0,0);
\draw (0.1,0) to[out=90,in=90,looseness=3] (-.1,0);
\draw[line width=1.1pt] (-0.3,.23)\toplabel{a} to (-.3,0);
\draw[line width=1.1pt] (0.3,.23)\toplabel{b} to (.3,0);
\node[draw,fill=whitish,inner sep=1.6pt] at (0,0) {$\ \ \ \ \ \ \ \ \ \e_{2n+t}\ \ \ \ \ \ \ \ \ $};
\multcloseddot{-.05,.153}{east}{\!2n-1+t};
\end{tikzpicture}
\end{equation}
for any $a,b \geq 0$ with $a+b=2n-2+t$. 
By \cref{goodman}, the diagram on the left-hand side absorbs the idempotent $\e_{2n-2+t}$ on top, and the diagram on the right-hand side obviously absorbs the idempotent $\e_{2n+t}$ on the bottom. So this string diagram defines an element of degree $4n-2+2t$ in
$\e_{2n-2+t} 
\Hom_{\NB_t}\big(B^{\star(2n+t)}, B^{\star(2n+t-2)}\big) \e_{2n+t}$. 
Therefore it defines a morphism 
$\partial_n\colon q^n B^{(2n+t)}\rightarrow q^{n-1} B^{(2n-2+t)}$ in $\uKar(\NB_t)$.
This defines the differentials. The fact that  $\partial_n \circ \partial_{n+1} = 0$ follows from \cref{differential}.

Recall the duality functor $\Dsym$,
which is defined on a string diagram $s$
by rotating through $180^\circ$ then multiplying by $(-1)^{\operatorname{dots}(s)}$.
Let 
\begin{equation}
\overline{B}^{(n)} \coloneq 
q^{-\binom{n}{2}}
[B^{\star n},
\Dsym(\e_n)].
\end{equation} 
This is both left and right dual to $B^{(n)}$
in $\uKar(\NB_t)$. 

\begin{lem}\label{blem}
There is a canonical isomorphism
$i_n\colon B^{(n)} \iso \overline{B}^{(n)}$ in $\uKar(\NB_t)$.
\end{lem}

\begin{proof}
Let $N\coloneq\binom{n}{2}$
and adopt the diagrammatic shorthands
$
\x_n\coloneq 
\begin{tikzpicture}[NB,anchorbase]
\draw[ultra thick] (0,-.25)\botlabel{n} to (0,.25);
\cross{0,0};
\end{tikzpicture}
$
and $\r_n 
\coloneq 
\begin{tikzpicture}[NB,anchorbase] 
\draw[ultra thick] (0,-.25)\botlabel{n} to (0,.25);
\multcloseddot{0,0}{west}{\rho_n};
\end{tikzpicture}$. 
The longest crossing is invariant under rotation, so
$\Dsym(\x_n)=\x_n$.
Hence,
$\e_n = \x_n \circ \r_n$
and $\Dsym(\e_n) = \Dsym(\r_n) \circ \x_n$.
Define
\begin{align}
i_n&\coloneq \Dsym(\r_n)\circ\e_n,
&
j_n&\coloneq \x_n,
\end{align}
which are of degrees $2N$ and $-2N$, respectively.
The identity \cref{goodman}
and its image under $\Dsym$ imply that
$\x_n \circ \r_n \circ \x_n = \x_n$
and
$\x_n \circ \Dsym(\r_n) \circ \x_n = \x_n$.
Hence,
\begin{align*}
\Dsym(\e_n)\circ i_n\circ \e_n&=i_n,
&
\e_n\circ j_n\circ \Dsym(\e_n)&=j_n.
\end{align*}
Thus, $i_n$ and $j_n$ define
morphisms $i_n\colon B^{(n)} \rightarrow \overline{B}^{(n)}$
and $j_n\colon \overline{B}^{(n)}\rightarrow B^{(n)}$ 
in $\uKar(\NB_t)$.
Moreover,
\begin{align}
j_n\circ i_n
&=\x_n \circ \Dsym(\r_n) \circ \x_n \circ \r_n
=\x_n\circ \r_n=\e_n,\\
i_n\circ j_n
&=\Dsym(\r_n)\circ \x_n\circ \r_n\circ \x_n
=\Dsym(\r_n)\circ \x_n=\Dsym(\e_n).
\end{align}
Thus they are mutually inverse isomorphisms. 
\end{proof}

Applying $\Dsym$ to \cref{brcomplex} and
using the isomorphisms from \cref{blem}
produces a cochain complex
denoted $\Omega^\vee_t$:
\begin{equation}\label{dualbrcomplex}
0\stackrel{\bar\partial^0}{\longrightarrow}
\stackrel{0}{B^{(t)}}
\stackrel{\bar\partial^1}{\longrightarrow}
q^{-1} B^{(2+t)}
\stackrel{\bar\partial^2}{\longrightarrow}
\cdots \stackrel{\bar\partial^{n-1}}{\longrightarrow}
q^{1-n} B^{(2n-2+t)}
\stackrel{\bar\partial^{n}}{\longrightarrow}
q^{-n} B^{(2n+t)}\stackrel{\bar\partial^{n+1}}{\longrightarrow}
\cdots.
\end{equation}
This is the {\em dual ibraid complex}.
The superscript 0 indicates cohomological degree 0.

We obtain a bounded chain complex
$\Omega_l$ and a bounded cochain complex $\Omega^\vee_l$ 
in $\uKar(\CNB_l)$
by taking the images of
the complexes \cref{brcomplex,dualbrcomplex}: \begin{equation}\label{truncbrcomplex}
0\stackrel{\partial_{m+1}}{\longrightarrow}
q^{m} B^{(l)}
\stackrel{\partial_m}{\longrightarrow}
\cdots \stackrel{\partial_2}{\longrightarrow} qB^{(2+t)} \stackrel{\partial_1}{\longrightarrow}
\stackrel{0}{B^{(t)}}\stackrel{\partial_0}{\longrightarrow} 0,
\end{equation}\begin{equation}
0\stackrel{\bar\partial^0}{\longrightarrow}
\stackrel{0}{B^{(t)}}
\stackrel{\bar\partial^1}{\longrightarrow}
q^{-1} B^{(2+t)}
\stackrel{\bar\partial^2}{\longrightarrow}
\cdots
\stackrel{\bar\partial^m}{\longrightarrow}
q^{-m} B^{(l)}
\stackrel{\bar\partial^{m+1}}{\longrightarrow} 0.\label{truncdualbrcomplex}
\end{equation}
Here, we have used that
$B^{(n)}$ is a zero object 
in $\gKar(\CNB_l)$ for $n > l$ by \cref{chainrule}.

We can also apply the graded Karoubi extension of the graded functor
$\Theta_l$ from \cref{thefunctor}, 
which is fully faithful
by \cref{theorem1}, to obtain
complexes $\Theta_l(\Omega_l)$ and $\Theta_l(\Omega_l^\vee)$ 
of graded $(A,A)$-bimodules:
\begin{equation}\label{truncbimcomplex}
0\stackrel{\partial_{m+1}}{\longrightarrow}
q^{m} B^{[l]}
\stackrel{\partial_m}{\longrightarrow}
\cdots \stackrel{\partial_2}{\longrightarrow} qB^{[2+t]} \stackrel{\partial_1}{\longrightarrow}
\stackrel{0}{B^{[t]}}\stackrel{\partial_0}{\longrightarrow} 0,
\end{equation}\begin{equation}
0\stackrel{\bar\partial^0}{\longrightarrow}
\stackrel{0}{B^{[t]}}
\stackrel{\bar\partial^1}{\longrightarrow}
q^{-1} B^{[2+t]}
\stackrel{\bar\partial^2}{\longrightarrow}
\cdots
\stackrel{\bar\partial^m}{\longrightarrow}
q^{-m} B^{[l]}
\stackrel{\bar\partial^{m+1}}{\longrightarrow} 0.\label{truncdualbimcomplex}
\end{equation}
The differentials here are homogeneous of degree 0.

As a final variant, we can 
forget the grading, then
base change to the field of fractions $\bK$ of $R$
denoted $\kk(y_1,\dots,y_l)$ in \cref{subsec-bbe-proof}, 
then apply the $\bK$-linear monoidal functor
$\Phi\colon\Kar(\CNB_l) \otimes_C \bK
\rightarrow \bim{\bK Q_0}{\bK Q_0}$
induced by the functor $\Phi$ defined after \cref{closed}. This produces complexes
$\Phi(U(\Omega_l)\otimes_C \bK)$ and $\Phi(U(\Omega^\vee_l)\otimes_C \bK)$
of $(\bK Q_0, \bK Q_0)$-bimodules.

\subsection{More about bimodules}\label{moreabout}
To avoid dealing with trivialities:

\medskip
\begin{center}
\fbox{
\begin{minipage}{0.53\textwidth}
We assume for the rest of the section that $l \geq 2$.
\end{minipage}
}
\end{center}
\medskip
Recall that
$\widehat{W}= \langle s_0,s_1,\dots,s_{l-1}\rangle$ is the Weyl group 
of type B$_l$.
We also need the Weyl group of type D$_l$.
We denote this simply by $W$, identifying it with the subgroup of $\widehat{W}$ generated
by $s_{-1}\coloneq s_0 s_1 s_0,s_1,\dots,s_{l-1}$.
Let
\begin{equation}\label{thusly}
D \coloneq R^{W} = A \cap s_0(A)
\end{equation}
be the corresponding algebra of invariants.

As explained after \cref{fidempotents}, 
the indecomposable graded $(A,A)$-bimodule
$B^{[n]}$ is the summand of
$q^{\binom{n}{2}} B^{\otimes n}$
that is the image of the idempotent $\f_n$.
An explicit description of these idempotents in terms of the graphical calculus is given in \cite[Th.~5.7]{BBE-cyclotomic}, but this is impractical for explicit computations. 
The bottom two indecomposables
$B^{[0]}$ and $B^{[1]}$ are the bimodules 
$A$ and $B$; cf. \cref{Bdef}. The top two indecomposables
$B^{[l-1]}$ and $B^{[l]}$ also have elementary explicit descriptions, as follows:

\begin{lem}\label{awaylem}
For $n\in \{l-1,l\}$,
we have that 
\begin{align}\label{away}
B^{[n]} \cong 
\begin{dcases}
q^{-\binom{l}{2}} A \otimes_D A&\text{if $n$ is even}\\
q^{-\binom{l}{2}} A \otimes_D s_0 A&\text{if $n$ is odd}
\end{dcases}
\end{align}
as graded $(A,A)$-bimodules.
In the second case, $s_0 A$ denotes $A$ viewed as a graded $(D,A)$-bimodule with the natural left action of $D$ twisted by the automorphism
$s_0\colon D \rightarrow D$.
\end{lem}

\begin{proof}
Let $N \coloneq \binom{n}{2}$ and
$T$ be the graded bimodule on the right-hand side of \cref{away}.
In \cite{BBE-cyclotomic}, it is shown
that $\f_n = \check\u_n\circ \hat \u_n \circ \r_n$
for homogeneous graded 
bimodule homomorphisms
$\check\u_n\colon T \rightarrow B^{\otimes n}$ and $\hat\u_n\colon B^{\otimes n} \rightarrow
T$ of degree $-N$,
and $\r_n \in \End_{A\dash A}(B^{\otimes n})$
of degree $2N$.
This statement 
depends on the assumption that $n\in \{l-1,l\}$, \cite[Lem.~4.19]{BBE-cyclotomic} (which computes the degrees), and \cite[Th.~4.28, Th.~5.7]{BBE-cyclotomic};
we have taken account of the fact that our $\f_n$ is the mirror image of the one in \cite{BBE-cyclotomic} in a horizontal axis.
Moreover, by \cite[Cor.~4.22]{BBE-cyclotomic},
$\hat\u_n \circ \r_n \circ \check\u_n = \id_T$.
It follows that 
$\hat\u_n \circ \r_n 
\in \Hom_{A\dash A}(B^{[n]}, T)_0
= \Hom_{A\dash A}(B^{\otimes n}, T)_N \f_n$
and $\check\u_n\in \Hom_{A\dash A}(T, B^{[n]})_0
= \f_n \Hom_{A\dash A}(T, B^{\otimes n})_{-N}$ are mutually inverse isomorphisms.
\end{proof}

In \cite[Th.~5.3]{BBE-cyclotomic},
the indecomposable graded 
$(A,A)$-bimodules $B^{[n]}$ are identified with 
certain extended\footnote{This terminology is used in \cite{BBE-cyclotomic} to indicate that the module structure of ordinary singular Soergel bimodules may also be twisted with the graph automorphism $s_0$.}
indecomposable singular Soergel bimodules of type D$_l$. 
Let us recall this briefly.
For $0 \leq n \leq l$, let 
$\sigma_n \in \widehat{W}$ be the signed permutation such that
\begin{equation}\label{dcosetreps}
\sigma_n(x_i) = \begin{cases}
-x_{n+1-i}&\text{if $1 \leq i \leq n$}\\
x_i&\text{if $n+1\leq i \leq l$.}
\end{cases}
\end{equation}
Let $I \coloneq \{-1,2,\dots,l-1\}$
and $J \coloneq \{1,2,\dots,l-1\}$.
These subsets of $\{-1,1,2,\dots,l-1\}$
index the simple reflections of the 
two parabolic subgroups 
$s_0 W_0 s_0^{-1}$ 
and $W_0$ of $W$ of type $A_{l-1}$.
By \cite[Lem.~4.3]{BBE-cyclotomic}, the elements $\sigma_n\:(0 \leq n \leq l, n\text{ even})$ are the minimal length $W_0 \backslash W / W_0$-coset representatives and, by \cite[Lem.~4.4]{BBE-cyclotomic},
the elements $s_0 \sigma_n\:(0 \leq n \leq l, n\text{ odd})$ are the minimal length $(s_0 W_0 s_0^{-1}) \backslash W / W_0$-coset representatives.
Using the general notation $B_{I d J}$ for self-dual indecomposable singular Soergel bimodules following the exposition of \cite[Sec.~3.4]{BBE-cyclotomic}, \cite[Th.~5.3]{BBE-cyclotomic} implies that
\begin{align}\label{whatforsoergel}
B^{[n]} &\cong 
\begin{dcases}
B_{J \sigma_n J}&\text{if $n$ is even}\\
s_0 B_{I s_0 \sigma_n J}&\text{if $n$ is odd,}
\end{dcases}
\end{align}
where the $s_0$ on the left indicates that the left action of $A$ is obtained from the natural left action of $s_0(A)$ by restriction along
the isomorphism $s_0\colon A \iso s_0(A)$.

There are also {\em standard bimodules}
$\Delta^{[n]}\:(0 \leq n \leq l)$, which we define to be the graded $(A,A)$-bimodules
\begin{align}
\Delta^{[n]} \coloneq
q^{\binom{n}{2}-n(l-n)}
\sigma_n R^{W_n},
\end{align}
that is, the graded vector space
$q^{\binom{n}{2}-n(l-n)} R^{W_n}$ of $W_n$-invariants
viewed
as a graded $(A,A)$-bimodule with $a \cdot f \cdot b \coloneq \sigma_n(a) f b$ for $a,b \in A$ and $f \in R^{W_n}$.
Note according to this definition
that $\Delta^{[0]} = A$ 
and $\Delta^{[1]} = B$.
Using the notation of  
\cite[(3.45)--(3.47)]{BBE-cyclotomic}, we have that
\begin{align}
\Delta^{[n]} \cong
\begin{dcases}
\Delta_{J \sigma_n J}&\text{if $n$ is even}\\
s_0 \Delta_{I s_0 \sigma_n J}&\text{if $n$ is odd}
\end{dcases}
\end{align}
as graded $(A,A)$-bimodules, as may be checked
using the information in \cite[Lem.~4.3, Lem.~4.4 and (4.3)]{BBE-cyclotomic}.
Hence, the $\Delta$-character of the standard bimodule $\Delta^{[n]}$
in the sense of \cite[(3.53)]{BBE-cyclotomic} corresponds to the standard
basis element $f^{(n)}\eta_l\in\V(l)$ under the isomorphism of
\cite[Th.~4.5]{BBE-cyclotomic}.
Combined with \cref{whatforsoergel}, the general theory of singular Soergel bimodules from \cite{Will} implies that
$B^{[n]}$ has a $\Delta$-flag
with sections that are direct sums of grading shifts of the standard bimodules
$\Delta^{[n-2i]}$ for $0 \leq i \leq \lfloor \frac{n}{2}\rfloor$ appearing with multiplicities
\begin{equation}\label{multform}
(B^{[n]}:\Delta^{[n-2i]})_q = 
\begin{dcases}
q^{-i(l+2i-n-1)}\qbinom{
(l+2i-n)/2
}{i}_{q^2}
&\text{if $n \equiv t \pmod{2}$,}\\
q^{-i(l+2i-n)}\qbinom{
(l+2i-n-1)/2
}{i}_{q^2} 
&\text{if $n \not\equiv t \pmod{2}$}
\end{dcases}
\end{equation}
determined by the expansion \cref{joey}.

We identify the base change $\Delta^{[n]}\otimes_C \bK$
with the
$(A_\bK, A_\bK)$-bimodule
$\Delta^{[n]}_\bK \coloneq 
\sigma_n R_{\bK}^{W_n}$.
The following lemma generalizing \cref{something} gives a more explicit description of this bimodule.
For $I\subseteq\{1,\dots,l\}$, let $p_I A_\bK$ be the vector space $A_\bK$ viewed as an $(A_\bK, A_\bK)$-bimodule with the natural right action, and left action twisted by
the automorphism $\tau_I\coloneq \prod_{i \in I} \tau_i\colon A_\bK \iso A_\bK$.

\begin{lem}\label{genericstandard}
For $0 \leq n \leq l$,
there is an isomorphism of $(A_\bK, A_\bK)$-bimodules
\begin{align}
\jmath_n\colon
\Delta^{[n]}_\bK &\iso \bigoplus_{\substack{I \subseteq \{1,\dots,l\}\\ |I| = n}}
p_I A_\bK,&
f(x_1,\dots,x_l)&\mapsto
\sum_{\substack{I \subseteq \{1,\dots,l\}\\ |I| = n}} 
p_I f\left((y_i z_i)_{i \in I}, (y_j z_j)_{j \notin I}\right)
\end{align}
for $f(u_1,\dots,u_l) \in A_\bK[u_1,\dots,u_l]^{S_n \times S_{l-n}}$.
The notation $f\left((y_i z_i)_{i \in I}, (y_j z_j)_{j \notin I}\right)$ here denotes the evaluation $f(y_{i_1} z_{i_1}, \dots, y_{i_n} z_{i_n}, y_{i_{n+1}} z_{i_{n+1}},\dots, y_{i_l} z_{i_l})$ for
$i_1,\dots,i_l$ chosen so that
$\{i_1,\dots,i_n\}=I$
and $\{i_{n+1},\dots,i_l\}=\{1,\dots,l\}-I$.
\end{lem}

\begin{proof}
This follows by an argument similar to the proof of \cref{something}.
Now, the function
\begin{align*}
(W_0/W_n)_\min &\rightarrow
\{I\subseteq\{1,\dots,l\}\mid |I|=n\},&
\sigma&\mapsto\{\sigma(1),\dots,\sigma(n)\}
\end{align*}
is a bijection.
Hence, \cref{disappointment} implies that
$\jmath_n$ is an isomorphism of right $A_\bK$-modules.
It remains to check that it is a left $A_\bK$-module homomorphism.
This follows exactly as in the proof of \cref{something}, replacing $s_0 = \sigma_1$
in the argument with $\sigma_n$.
\end{proof}

Recall that $e_\eps \in A_\bK$ is an idempotent
mapping to the idempotent $1_\eps \in \bK Q_0$
under the isomorphism 
$\iota_0\colon A_\bK \iso \bK Q_0$
from \cref{everything}.

\begin{cor}
For $\phi,\eps \in \vertices$,
$e_\phi \Delta^{[n]}_\bK e_\eps$
is 1-dimensional if the distance
$d(\phi,\eps)$ in $Q$ is $n$, and it is 0 otherwise.
\end{cor}

\begin{proof}
This follows from \cref{genericstandard}
since $\tau_I(e_\phi) = e_{t_I(\phi)}$,
where $t_I \coloneq \prod_{i \in I} t_i$,
and $t_I(\phi)$ is of distance exactly $n$ from
$\phi$ in $Q$.
\end{proof}

\begin{cor}\label{whyitisone}
For $0\leq n\leq l$ and $\phi,\eps\in\vertices$, let
$d\coloneq d(\phi,\eps)$. Then
\[
\dim_\bK e_\phi B^{[n]}_\bK e_\eps
=
\begin{cases}
\displaystyle
\binom{\lfloor(l-d)/2\rfloor}{(n-d)/2}
&\text{if $d\leq n$ and $d\equiv n\pmod{2}$,}\\[6pt]
0&\text{otherwise.}
\end{cases}
\]
\end{cor}

\begin{proof}
Since $\bK$ is flat over $C$, the $\Delta$-flag of
$B^{[n]}$ induces a $\Delta_\bK$-flag of $B^{[n]}_\bK$.
So \cref{multform} gives that
$$
\dim_\bK e_\phi B^{[n]}_\bK e_\eps
= \sum_{i=0}^{\lfloor \frac{n}{2}\rfloor}
\binom{
\lfloor (l+2i-n)/2 \rfloor
}{i}
\dim_\bK e_\phi \Delta^{[n-2i]}_\bK e_\eps.
$$
It remains to observe by the previous corollary
that $e_\phi \Delta^{[n-2i]}_\bK e_\eps$
is 1-dimensional if $n-2i=d$, and it is 0 otherwise.
\end{proof}

\subsection{Non-vanishing of differentials}
Now we go back to the ibraid complex $\Omega_t$ and its cyclotomic quotient $\Omega_l$
defined in \cref{brcomplex,truncbrcomplex}, respectively.

\begin{theo}\label{notzero}
For $1 \leq n \leq m$, the differential $\partial_n\colon q^n B^{(2n+t)}
\rightarrow q^{n-1} B^{(2n-2+t)}$
of the cyclotomic ibraid complex 
$\Omega_l$ is non-zero.
\end{theo}

\begin{proof}
By \cref{quotients}, there is a quotient
functor
\[
\CNB_l \longrightarrow \CNB_{2n+t}
\]
taking the differential $\partial_n$
for $\Omega_l$ to the differential $\partial_n$
for $\Omega_{2n+t}$. Thus, the proof reduces to the special case that $l = 2n+t$.
We assume that this is the case for the remainder of the proof.
For $0 \leq k \leq l$, let $\g_k \coloneq \Phi^{k,k}(\e_k)$, which is an idempotent in
$\End_{\bK Q_0 \dash \bK Q_0}(\bK Q_k)$.
Then $\g_k(\bK Q_k)$ is the summand of 
the $(\bK Q_0, \bK Q_0)$-bimodule
$\bK Q_k$ that is the image of $B^{(k)}$
under the additive Karoubi extension of
$\Phi$.
It suffices to show that
$$
\Phi^{l-2,l}(\partial_n)\colon
\g_l(\bK Q_l) \rightarrow \g_{l-2}(\bK
Q_{l-2})
$$ 
is non-zero.
By the definition \cref{them},
this is the function
$\delta_{2n-1+t}|_{\g_l(\bK Q_l)}$
where $$
\delta_r \coloneq
\Phi^{l-2,l}\Big(\begin{tikzpicture}[NB,scale=2.5,anchorbase]
\draw[line width=1.5pt] (-.4,.2) to (-.4,0)\botlabel{2n-2+t};
\draw (0.1,0) to[out=90,in=90,looseness=3] (-.1,0);
\multcloseddot{-.08,.1}{east}{r};
\end{tikzpicture}\ \Big)\colon\bK Q_l \rightarrow \bK Q_{l-2}.
$$
Choose vertices $\eps,\phi\in\vertices$ with
$d(\phi,\eps)=l-2$.
By \cref{whyitisone},
\[
\dim_\bK 1_\phi\g_l(\bK Q_l)1_\eps
=
\dim_\bK e_\phi B^{[l]}_\bK e_\eps
=1.
\]
Choose $v \neq 0$ in this space.
We complete the proof by showing that $\delta_{l-1}(v) \neq 0$.

Suppose for a contradiction that $\delta_{l-1}(v) = 0$.
The space $1_\phi \bK Q_l 1_\eps$
has basis $p_\bi 1_\eps\:(\bi \in I_l(\eps\rightarrow\phi))$. Since $d(\phi,\eps)=l-2$, we have that $I_l(\eps\rightarrow\phi)
= \coprod_{j=1}^l I(j)$ where $I(j)$
consists of all words of length $l$ with
the $l-2$ distinct 
letters
$\{i\:|\:\eps_i \neq \phi_i\}$ plus two more letters both equal to $j$.
So 
$$
v = \sum_{j=1}^l \sum_{\bi \in I(j)}
\kappa_\bi p_\bi 1_\eps
$$
for some scalars $\kappa_\bi \in \bK$.
Suppose that $\bi, \bj \in I(j)$ are two different words obtained from each other by interchanging their $k$th and $(k+1)$th letters.
Since the crossing 
$\Phi^{l,l}\Big(\begin{tikzpicture}[NB,scale=2.5,anchorbase]
\draw[line width=1.5pt] (.3,.2) to (.3,0)\botlabel{l-k-1};
\draw[line width=1.5pt] (-.3,.2) to (-.3,0)\botlabel{k-1};
\draw (0.1,0) to (-.1,.2);
\draw (-0.1,0) to (.1,.2);
\end{tikzpicture}\Big)$
annihilates $v$ by \cref{easyzero},
and it maps $p_\bi 1_\eps \mapsto y (p_\bi + p_\bj) 1_\eps$
and 
$p_\bj 1_\eps \mapsto -y (p_\bi + p_\bj) 1_\eps$
for $y \in \bK^\times$ 
by \cref{newerformulae}(5),
we must have that $\kappa_\bi = \kappa_\bj$.
Since any element of $I(j)$
can be obtained from any other by a sequence of adjacent flips of this form, we deduce that
$$
v = \sum_{j =1}^l \kappa_j \left(\sum_{\bi \in I(j)} p_\bi 1_\eps\right)
$$
for scalars $\kappa_j \in \bK$.
By \cref{newerformulae}(2) and (4),
we have that $\delta_r(p_\bi 1_\eps) = 0$
unless $\bi = \bi' jj$ for
$\bi' \in I_{l-2}(\eps\rightarrow \phi)$
and $1 \leq j \leq l$,
in which case $\delta_r(p_\bi 1_\eps) = 
\frac{(-\eps_j y_j)^r}{
\prod_{k \neq j} (\eps_k y_k -\eps_j y_j)}
p_{\bi'} 1_\eps$.
So
$$
\delta_r(v) = \sum_{j=1}^l \kappa_j 
\frac{(-\eps_j y_j)^r}{
\prod_{k \neq j} (\eps_k y_k -\eps_j y_j)}
\left(
\sum_{\bi' \in I_{l-2}(\eps\rightarrow\phi)} p_{\bi'} 1_\eps\right).
$$
By \cref{riemann} for $r=0,\dots,l-2$,
and the assumption made at the start of the paragraph for $r=l-1$, 
this is 0 for 
$r=0,1,\dots,l-1$. So we have the system of linear equations
$$
\sum_{j=1}^l 
(-\eps_j y_j)^r
\frac{\kappa_j}{
\prod_{k \neq j} (\eps_k y_k -\eps_j y_j)} = 0
$$
for $r=0,1,\dots,l-1$.
Invertibility of the $l \times l$ Vandermonde matrix
$((-\eps_j y_j)^r)_{1 \leq j \leq l, 0 \leq r \leq l-1}$ implies that $\kappa_j = 0$ for all $j$.
This means that $v=0$, which is the desired contradiction.
\end{proof}

\begin{cor}
The differentials $\partial_n$ of the ibraid complex $\Omega_t$
are non-zero for all $n \geq 1$.
\end{cor}

\begin{proof}
Clear from \cref{notzero} for $l \geq 2n+t$.
\end{proof}

\setcounter{section}{5}

\section{Triangulated equivalences}\label{sec-homotopy}

The main results in this section are \cref{realizedhomology}, which computes the homology of the bimodule realization of the ibraid complex, \cref{karoubian-equivalence}, which constructs homotopy equivalences of Karoubian nil-Brauer categorifications,
\cref{abelian-equivalence}, which constructs derived equivalences of Abelian nil-Brauer categorifications, and \cref{perv-main}, which upgrades the derived equivalences to perverse equivalences.
The last three of these combined establish
\cref{theorem2} from the introduction.
\medskip
\begin{center}
\fbox{
\begin{minipage}{0.72\textwidth}
Assume that $t \in \{0,1\}$, $l \geq 0$
with $l \equiv t \pmod{2}$, and $m \coloneq (l-t)/2$.
\end{minipage}
}
\end{center}
\medskip

\subsection{Homology of a singular Rouquier complex}
The element $\sigma_l$ from 
\cref{dcosetreps} maps $x_i \mapsto -x_{l+1-i}$ for each $i=1,\dots,l$.
The top standard module $\Delta^{[l]}$
is $q^{\binom{l}{2}} 
\sigma_l A$, that is, the regular graded $(A,A)$-bimodule shifted up in degree by $\binom{l}{2}$
with the natural left action twisted by the automorphism $\sigma_l$.

\begin{theo}\label{realizedhomology}
The homology of \cref{truncbimcomplex} is 0 except in the top degree $m$, and
in that degree its homology is isomorphic to 
$q^m \Delta^{[l]} 
= q^{(l^2-t)/2} \sigma_l A$
as a graded $(A,A)$-bimodule.
\end{theo}

\begin{proof}
For $l=0$ or $1$, 
the complex is the bimodule $\Delta^{[l]}$ concentrated in degree 0, so the theorem is immediate. When $l \geq 2$, the result follows from results in \cite[Sec.~4.2]{BEP}.
Using the identification of $B^{[n]}$ with a (possibly twisted)
singular Soergel bimodule of type D$_l$ from \cref{whatforsoergel},
the results established there imply
that 
$\Hom_{A\dash A}(q^{-n} B^{[l-2n]}, q^{-n-1} B^{[l-2n-2]})_0$ is 1-dimensional 
for $0 \leq n \leq m-1$. Moreover, letting 
$\partial^n\colon
q^{-n} B^{[l-2n]} \rightarrow q^{-n-1} B^{[l-2n-2]}$ be any non-zero homomorphism of degree 0, there is a cochain complex
$$
0\longrightarrow
\stackrel{0}{B^{[l]}}
\stackrel{\partial^0}{\longrightarrow}
q^{-1} B^{[l-2]}
\stackrel{\partial^1}{\longrightarrow}
\cdots
\stackrel{\partial^{m-2}}{\longrightarrow} q^{1-m}B^{[2+t]} \stackrel{\partial^{m-1}}{\longrightarrow}
q^{-m} B^{[t]}\longrightarrow 0
$$
which is isomorphic to a certain singular Rouquier complex (twisted on the left by $s_0$ in the $t=1$ case). 
In particular, its 
cohomology is concentrated in degree 0, where it is isomorphic to 
$\Delta^{[l]}$ as a graded $(A,A)$-bimodule.
Since its internal differentials are non-zero by \cref{notzero} and the faithfulness of $\Theta_l$, 
the complex $\Theta_l(\Omega_l)$ shifted appropriately in both homological and internal degrees is exactly such a complex.
\end{proof}

\subsection{Minimal complexes}
Recall that a chain complex in an additive category
is {\em minimal} if it has no non-trivial contractible direct summands; e.g., see 
\cite[Sec.~6.1]{EW-2014}.
For a locally finite Karoubian category $\catR$, this is equivalent to all of its differentials belonging to the 
Jacobson radical
$\catJ$ of $\catR$, that is, the ideal with
$$
\catJ(X,Y) \coloneq
\{f \in \Hom_\catR(X,Y)\:|\:\id_X - g \circ f
\text{ is an isomorphism for all }g \in \Hom_{\catR}(Y,X)\}
$$
for $X, Y \in \catR$.
Every bounded complex is the direct sum of a minimal complex and a
contractible complex.

\begin{lem}\label{minimal-contractible}
Let $\catR$ be a locally finite Karoubian category.
All terms of a minimal contractible complex 
in $\Ch(\catR)$ are 0.
\end{lem}

\begin{proof}
If a minimal complex $M\in \Ch(\catR)$
has a contracting homotopy $h$ then, in
homological degree $n$, we have that
$\id_{M_n}=\partial_{n+1}\circ h_n+h_{n-1}\circ \partial_n$.
The right-hand side is in the 
Jacobson radical, which is impossible 
unless $M_n=0$.
\end{proof}

\begin{lem}\label{minimal-quotient}
Let $F\colon\catR\rightarrow\catS$ be a $\kk$-linear functor between
locally finite Karoubian categories. Suppose that $F$ sends every
indecomposable object of $\catR$ to an indecomposable object or zero, and that
non-isomorphic indecomposable objects with non-zero images have
non-isomorphic images. 
If $M$ is a minimal complex in 
$\Ch(\catR)$ then $F(M)$ is minimal
in $\Ch(\catS)$.
\end{lem}

\begin{proof}
It suffices to show
that a morphism $f\colon X \rightarrow Y$
in the Jacobson radical of $\catR$
is mapped to a morphism $Ff\colon FX \rightarrow FY$
in the Jacobson radical of $\catS$.
We may assume that $X$ and $Y$ are indecomposable and that $FX$ and $FY$ are non-zero.
If $X$ and $Y$ are
non-isomorphic, their images are non-isomorphic indecomposables, 
and Fitting's Lemma implies that
$Ff$ is in the Jacobson radical of $\catS$.
If $X$ and $Y$ are isomorphic
via $\theta\colon X \iso Y$,
then $\theta^{-1}\circ f$
belongs to the radical of the finite-dimensional local algebra
$\End_\catR(X)$, so it is nilpotent. It follows
that $(F \theta)^{-1} \circ (Ff)$ is nilpotent, 
hence it is in the Jacobson radical of 
$\End_{\catS}(F X)$. 
Since $F\theta$ is an isomorphism,
this implies that $Ff$
is in the Jacobson radical of $\catS$.
\end{proof}

\begin{lem}\label{minimal-quotient2}
Let $F\colon\catR\rightarrow\catS$ be a $\kk$-linear functor between
locally finite Karoubian categories. Suppose that $F$ sends every indecomposable object of $\catR$ to an indecomposable object of $\catS$, and that
non-isomorphic indecomposable objects have
non-isomorphic images. 
If $X$ is a bounded complex in $\Ch(\catR)$ and 
$P$ is an indecomposable object of $\catR$
such that $F(X) \cong F(P)[s]$ in $K^b(\catS)$
then $X\cong P[s]$ in $K^b(\catR)$.
\end{lem}

\begin{proof}
Write $X=M\oplus C$ with $M$ minimal and $C$ contractible.
By \cref{minimal-quotient}, $F(M)$ is minimal.
It is homotopy equivalent to the minimal complex $F(P)[s]$.
A homotopy equivalence between minimal complexes is an isomorphism
of complexes. To see this, let $f$ and $g$ be homotopy inverse
chain maps. In each degree, $g\circ f-\id$ and $f\circ g-\id$ belong to the
Jacobson radical, so $g\circ f$ and $f\circ g$ are invertible.
Thus, $f$ is an isomorphism of complexes.
It follows that $F(M)\cong F(P)[s]$ as complexes.
Since $F$ does not annihilate indecomposable objects, we have that 
$M_n=0$ for $n\neq s$. 
The Krull-Schmidt Theorem and the assumptions
on $F$ then imply that $M_s\cong P$.
\end{proof}

\subsection{Homotopy invertibility for cyclotomic quotients}
Both $\Ch(\uKar(\CNB_l))$ and $K^b(\uKar(\CNB_l))$
are $\kk$-linear monoidal categories. 
The tensor product $\star$ of two chain complexes is defined by taking the total complex of the tensor product of two chain complexes with the usual signs.
The unit object $\one$ is defined by the chain complex which is the monoidal identity
$\one$ of $\CNB_l$ concentrated in homological degree 0.

In the $n$th 
homological degree, the complex
$\Omega_l \in \Ch(\uKar(\CNB_l))$ 
is $q^n B^{(2n+t)}$ for $0 \leq n \leq m$,
and it is 0 in all other degrees.
The dual chain complex
$\Omega_l^\vee \in \Ch(\uKar(\CNB_l))$ 
is $q^{-n} B^{(2n+t)}$ in 
homological degree $-n$ for $0 \leq n \leq m$ and 0 in other degrees.
Recalling that $B^{(2n+t)}$ is self-dual by
\cref{blem},
let 
\begin{align}
\operatorname{ev}_n\colon B^{(2n+t)} \star B^{(2n+t)} &\rightarrow \one,&
\operatorname{coev}_n\colon
\one &\rightarrow
B^{(2n+t)}\star B^{(2n+t)}
\end{align}
be the canonical morphisms 
realizing the duality.
Then the complex 
$\Omega_l^\vee$ is right dual to
$\Omega_l$ in $K^b(\uKar(\CNB_l))$ with the counit and unit morphisms
\begin{align}\label{ibraid-adjunction}
\eps_l\colon\Omega_l\star\Omega^\vee_l
&\rightarrow\one,&
\eta_l
\colon\one&\rightarrow
\Omega^\vee_l\star\Omega_l
\end{align}
defined 
as follows:
the counit $\eps_l$ is defined
by
$\sum_{n=0}^m (-1)^{\binom{n}{2}} \ev_n\colon\bigoplus_{n=0}^m B^{(2n+t)} \star B^{(2n+t)} \rightarrow \one$
in degree 0; the unit $\eta_l$ is defined by
$\sum_{n=0}^m
(-1)^{\binom{n}{2}}\operatorname{coev}_n\colon
\one \rightarrow \bigoplus_{n=0}^m B^{(2n+t)} \star B^{(2n+t)}$ in degree 0; both are necessarily 0 in all other homological degrees.
We observe that the signs in the definitions of $\eps_l$ and $\eta_l$
are independent of $l$.
The goal in this subsection is to prove the following theorem:

\begin{theo}\label{cyclotomic-invertibility}
The maps in \cref{ibraid-adjunction} are homotopy equivalences.
Hence, $\Omega_l$ and $\Omega^\vee_l$ are mutually
inverse objects of $K^b(\uKar(\CNB_l))$.
\end{theo}

If $l=0$ or $l=1$, the complexes $\Theta_l(\Omega_l)$ and $\Theta_l(\Omega^\vee_l)$ are both equal to the self-inverse graded $(A,A)$-bimodule $\sigma_l A$ viewed as a complex concentrated in degree 0. This implies that $\Theta_l(\eps_l)$ and $\Theta_l(\eta_l)$ are isomorphisms, hence, the theorem follows as $\Theta_l$ is fully faithful.

\medskip
\begin{center}
\fbox{
\begin{minipage}{0.56\textwidth}
For the rest of the subsection, we assume that $l \geq 2$.
\end{minipage}
}
\end{center}
\medskip
Now we establish two lemmas, before proving \cref{cyclotomic-invertibility} at the end of the subsection.

Applying the graded monoidal functor $\Theta_l\colon\gKar(\CNB_l) \rightarrow \gbim{A}{A}$ produces
realizations $\Theta_l(\Omega_l)$ and $\Theta_l(\Omega_l^\vee)$ of
$\Omega_l$ and $\Omega_l^\vee$ 
as chain complexes of graded
$(A,A)$-bimodules.
The chain maps
$\Theta_l(\eps_l)$ and $\Theta_l(\eta_l)$
give the counit and 
unit of an adjunction making
$\Theta_l(\Omega_l^\vee)$ into a right dual of
$\Theta_l(\Omega_l)$
in $\Ch(\ubim{A}{A})$, hence, in $K^b(\ubim{A}{A})$.

\begin{lem}\label{adjunction-acyclic}
Both $\Theta_l(\eps_l)$ and $\Theta_l(\eta_l)$
are quasi-isomorphisms.
\end{lem}

\begin{proof}
The terms of the bounded complexes
$\Theta_l(\Omega_l)$ and
$\Theta_l(\Omega^\vee_l)$ are finitely generated
and projective as graded right $A$-modules.
Consequently, the endofunctors
of $K^b(\umod{A})$ defined by
tensoring over $A$ with these complexes
then passing to the total complex
induce endofunctors 
$\Theta_l(\Omega_l)\otimes_A-$
and $\Theta_l(\Omega_l^\vee)\otimes_A-$ of
$D^b(\umod{A})$.
Moreover, $\Theta_l(\eps_l)$ and $\Theta_l(\eta_l)$
descend to give the counit and unit of an adjunction between
$\Theta_l(\Omega_l)\otimes_A-$
and $\Theta_l(\Omega^\vee_l)\otimes_A-$.
By \cref{realizedhomology},
in $D^b(\ubim{A}{A})$,
we have that
$$
\Theta_l(\Omega_l)\cong q^{(l^2-t)/2}\sigma_l A[m],
$$
where $[m]$ indicates the bimodule is placed in homological degree $m$.
As the bimodule $\sigma_l A$ is invertible, 
it follows that 
$\Theta_l(\Omega_l)\otimes_A-$ is an equivalence, with quasi-inverse given by the adjoint functor
$\Theta_l(\Omega^\vee_l)\otimes_A-$.
Evaluating the counit and unit at the regular graded left $A$-module shows that
$\Theta_l(\eta_l)$ and $\Theta_l(\varepsilon_l)$
are quasi-isomorphisms viewed as 
complexes of graded left $A$-modules,
which implies that they are quasi-isomorphisms 
as complexes of graded bimodules.
\end{proof}

\begin{lem}\label{top-even-contractible}
Let $M$ be a bounded chain complex in
$\Ch(\uKar(\CNB_l))$ whose terms are finite direct sums of grading shifts of
$B^{(2m)}$. If $\Theta_l(M)$ is acyclic then $M$ is contractible.
\end{lem}

\begin{proof}
Let $T\coloneq A\otimes_D A$, where $D=R^W$ is the invariant
ring from \cref{thusly}. 
Since $2m \in \{l-1,l\}$, 
\cref{awaylem} implies that
$$
B^{[2m]}\cong q^{-\binom{l}{2}}T.
$$
Thus every term of $\Theta_l(M)$ is a direct sum of grading shifts of the regular graded $T$-module $T$.
Since evaluation at $1 \otimes 1$ is an algebra isomorphism
$\End_{A\dash A}(T) \iso T$,
the differentials are $T$-linear. 
Thus, we may view $\Theta_l(M)$ as a complex of
graded $T$-modules.

Any bounded acyclic complex of graded projective
$T$-modules is contractible. Indeed,  starting in its lowest non-zero
homological degree, the surjective differential onto that term splits by projectivity. Continuing in this way produces a 
contracting homotopy, which may be chosen to be a homogeneous $T$-module homomorphism of degree 0. Equivalently, it is a homogeneous $(A,A)$-bimodule homomorphism of degree 0.
It remains to apply
\cref{theorem1} to lift this contracting homotopy to $M$.
\end{proof}

\begin{proof}[Proof of \cref{cyclotomic-invertibility}]
We note first that  $\uKar(\CNB_l)$ is a locally finite Karoubian category.
The finite-dimensionality of morphism spaces follows using the faithfulness of the functor $\Theta_l$ because graded morphism spaces in $\Soergel$ are locally finite-dimensional.
Also \cref{chainrule} implies that a set of representatives for the isomorphism classes of indecomposable objects in $\uKar(\CNB_l)$
is given by $q^d B^{(n)}\:(d\in \Z, 0 \leq n \leq l)$. Moreover, these are pairwise non-isomorphic. To see that distinct grading shifts of a fixed $B^{(n)}$ are non-isomorphic, 
the non-zero graded bimodule $\Theta_l(B^{(n)})$ is bounded below, so its lowest non-zero degree determines its grading shift.

Now we prove \cref{cyclotomic-invertibility} by induction on $l$. 
We already noted after the statement of the theorem that it holds when $l=0$ or $l=1$.
For the induction step, suppose that $l \geq 2$.
The quotient functor $\CNB_l \twoheadrightarrow \CNB_{l-2}$ from \cref{quotients} induces a $\kk$-linear
monoidal functor
$$
F_l\colon\uKar(\CNB_l)\rightarrow\uKar(\CNB_{l-2}).
$$
It sends $q^d B^{(n)}$ to the corresponding indecomposable object of level $l-2$
if $0 \leq n\leq l-2$, and to a zero object otherwise.
This sends the
complexes $\Omega_l$ and $\Omega_l^\vee$ 
to $\Omega_{l-2}$ and $\Omega_{l-2}^\vee$, respectively.
In particular, $F_l\colon\uKar(\CNB_l) \rightarrow \uKar(\CNB_{l-2})$ satisfies the hypotheses of
\cref{minimal-quotient}.
Moreover, $F_l(\eps_l)=\eps_{l-2}$ and $F_l(\eta_l)=\eta_{l-2}$, since the signs in the definitions of $\eps_l$ and $\eta_l$ are independent of $l$.

Write the cone of either $\eps_l$ or $\eta_l$ as $M\oplus C$, where $M$ is minimal and $C$ is contractible.
All indecomposable summands of the terms of $M$ are even, that is, they are of the form
$q^d B^{(2r)}$. This follows 
because the terms of $\Omega_l$ and $\Omega_l^\vee$ have parity $t$, so all terms of their tensor products are even, as is
$\one$, and there are no morphisms between indecomposables of opposite parities.
By induction, $F_l(M)$ is 
contractible, and it is minimal by
\cref{minimal-quotient}, so every term of $F_l(M)$ is zero by \cref{minimal-contractible}.
Among the even indecomposables of level $l$, the only ones annihilated
by $F_l$ are $q^d B^{(2m)}$ for $d \in \Z$. Hence, every term of $M$ 
is a finite direct sum of such shifts.

\cref{adjunction-acyclic} shows that the image under $\Theta_l$ 
of the original cone is acyclic. So $\Theta_l(M)$ is also acyclic.
Now \cref{top-even-contractible} implies that $M$ is contractible. Thus, both adjunction cones are contractible,
which proves the induction step.
\end{proof}

\subsection{Homotopy and derived equivalences of nil-Brauer categorifications}
We now forget the internal grading and apply the preceding theorem to
nil-Brauer categorifications.
As discussed already in the introduction, 
for a nil-Brauer categorification $\catR$ of type $t$,
\cref{boundedity} implies that
the evaluation of $\Omega_t$ or $\Omega_t^\vee$ on any bounded complex in $\Ch(\catR)$
has a bounded total complex. Hence, 
$\Omega_t$ and $\Omega_t^\vee$ define triangulated endofunctors
of $K^b(\catR)$.

\begin{theo}\label{karoubian-equivalence}
Let $\catR$ be a Karoubian nil-Brauer categorification of type $t$.
The complexes of functors 
$\Omega_t$ and $\Omega^\vee_t$
induce quasi-inverse triangulated auto-equivalences of
$K^b(\catR)$.
\end{theo}

\begin{proof}
The self-adjointness of the idivided powers from \cref{blem},
with the signs used in \cref{ibraid-adjunction}, gives an adjunction
between the endofunctors $\Omega_t$ and $\Omega_t^\vee$ of $K^b(\catR)$
with counit and unit
\begin{align*}
\eps\colon\Omega_t\circ \Omega_t^\vee&\rightarrow\id,&
\eta\colon\id&\rightarrow\Omega_t^\vee\circ \Omega_t.
\end{align*}
The sums defining the evaluation of their degree 0 components on any $X \in K^b(\catR)$
are finite by \cref{boundedity}.
We show that $\eps$ and $\eta$ are chain homotopy equivalences on any $X \in K^b(\catR)$.
To prove this, since $K^b(\catR)$ is generated as a triangulated category by the complexes $V[s]$ for $V \in \catR$ and $s \in \Z$,
and $\eps$ and $\eta$ are compatible with translation, it suffices to show that $\eps_V\colon
\Omega_t \Omega_t^\vee V \rightarrow V$ and $\eta_V\colon V \rightarrow \Omega_t^\vee \Omega_t V$ are chain homotopy equivalences
for any non-zero $V \in \catR$, 
viewing $V$ as a complex concentrated in degree 0.

For a non-zero object $V \in \catR$, 
choose $f(u)$ as in \cref{mood}
and set $l\coloneq\deg(f)$.
Since $\catR$ is additive and idempotent complete, the equivariant functor
$$
\ev_{V,f}\colon\CNB_l\longrightarrow\catR
$$
from \cref{univprop} extends to 
a functor from $\Kar(\CNB_l)$.
Also let
$U\colon\uKar(\CNB_l) \rightarrow \Kar(\CNB_l)$ 
be the forgetful functor from \cref{philadelphia}.
We obtain an additive $\kk$-linear functor $\ev_{V,f} \circ U\colon\uKar(\CNB_l) \rightarrow \catR$.
Equivariance implies that the images of
$\Omega_l^\vee\star\Omega_l$ and
$\Omega_l\star \Omega_l^\vee$ under this functor are naturally identified with
$\Omega_t^\vee\Omega_t V$ and
$\Omega_t\Omega_t^\vee V$, respectively.
Here, we use that the cyclotomic relations form a two-sided tensor
ideal, so divided powers which vanish in $\gKar(\CNB_l)$ also
vanish when tensored on either side with another object.
Under these identifications, $\ev_{V,f} \circ U$ sends $\eps_l$ and
$\eta_l$ to $\eps_V$ and $\eta_V$.
Since $\eps_l$ and $\eta_l$ are homotopy equivalences by
\cref{cyclotomic-invertibility}, it follows that $\eps_V$ and $\eta_V$ are too.
\end{proof}

Suppose that $\catR$ is an Abelian nil-Brauer categorification of type $t$.
Since $B$ is a self-dual object of $\NB_t$,
the functor $B\colon\catR \rightarrow \catR$ is self-adjoint, hence exact.
Each divided power $B^{(n)}$ is a summand of a power of $B$,
so is also exact.
Consequently, the endofunctors of $K^b(\catR)$ from \cref{karoubian-equivalence} preserve acyclic complexes. 
Thus, the two functors descend to $D^b(\catR)$.

\begin{cor}\label{abelian-equivalence}
Let $\catR$ be an Abelian nil-Brauer categorification of type $t$.
The complexes of functors $\Omega_t$ and $\Omega^\vee_t$
induce quasi-inverse triangulated auto-equivalences of
$D^b(\catR)$.
\end{cor}

\begin{proof}
The counit $\eps$ and unit $\eta$ of adjunction
in \cref{karoubian-equivalence} are isomorphisms. They descend to isomorphisms at the level of $D^b(\catR)$.
\end{proof}

\subsection{Perverse equivalences}\label{perv-subsection}
Let $\dotI_l$ be the 
two-sided tensor ideal of $\NB_t$
generated by the idempotents $\e_n$ for $n>l$,
and
$\dotCNB_l$ be the quotient category $\NB_t / \dotI_l$.
By \cref{chainrule}, the canonical graded monoidal
functor $\NB_t\rightarrow\CNB_l$ annihilates $\dotI_l$, so it factors through the quotient to define a graded monoidal functor $\dotCNB_l \rightarrow \CNB_l$, which induces
\begin{equation}\label{you}
G_l\colon\uKar(\dotCNB_l)\rightarrow\uKar(\CNB_l).
\end{equation}

\begin{rem}\label{perv-faithfulness}
The functor
$\dotCNB_l\rightarrow \CNB_l$ is not full for $l \geq 2$. Indeed, 
$\End_{\NB_t}(\one)_4$ is one-dimensional
with basis $q_1^2$, hence the degree 4 component of the endomorphism algebra of $\one$ in $\dotCNB_l$ is at most one-dimensional. 
However, as
$\End_{\CNB_l}(\one) \cong \kk[x_1,\dots,x_l]^{S_l}$,
the degree 4 component of $\End_{\CNB_l}(\one)$
is two-dimensional when $l \geq 2$.
We conjecture that the functor
$\dotCNB_l\rightarrow \CNB_l$ is faithful, hence, so too is $G_l$. This was checked by ChatGPT for $l \leq 3$, already a substantial computation. It is not needed subsequently.
\end{rem}

\begin{lem}\label{perv-quotient-reflection}
The category $\uKar(\dotCNB_l)$ is locally finite Karoubian. A full set of pairwise non-isomorphic
indecomposable objects is given by
$q^dB^{(n)}\:(d\in\Z,\ 0\leq n\leq l)$.
\end{lem}

\begin{proof}
The homogeneous components of the morphism spaces of $\NB_t$
are finite-dimensional by the Basis Theorem for $\NB_t$.
This property is preserved by taking a graded quotient and then
passing to the graded Karoubi envelope.
Thus, $\uKar(\dotCNB_l)$ is locally finite Karoubian.
By \cref{aboutidempotents}, before taking the quotient every object
is a finite direct sum of grading shifts of the idivided powers.
The idivided powers $B^{(n)}$ with $n>l$ become zero in the quotient.
For $n\leq l$, the degree 0 endomorphism algebra of $q^dB^{(n)}$
in the quotient is a quotient of a finite-dimensional local algebra,
and it is non-zero because its image under $G_l$ is non-zero by
\cref{chainrule}. Hence it is again local, so $q^dB^{(n)}$
remains indecomposable.
Taking the graded Karoubi envelope creates no further indecomposable
isomorphism classes, since all objects already decompose into
finite direct sums of objects with local endomorphism algebras.
Finally, their images under $G_l$ are pairwise non-isomorphic
indecomposables by \cref{chainrule} and the grading-shift argument
in the proof of \cref{cyclotomic-invertibility}.
This also distinguishes their isomorphism classes in $\uKar(\dotCNB_l)$.
\end{proof}

\begin{lem}\label{perv-top-cyclotomic}
In $K^b(\uKar(\CNB_l))$, we have that
\begin{align}\label{perv-top-cyclotomic-equations}
B^{(l-t)}\star\Omega_l&\cong q^{(l^2-t)/2}B^{(l)}[m],
&B^{(l-t)}\star\Omega_l^\vee&\cong q^{-(l^2-t)/2}B^{(l)}[-m].
\end{align}
\end{lem}

\begin{proof}
For $l=0$ or $1$, both isomorphisms follow directly from the
definitions. Assume that $l\geq2$.
The tensor-product rule \cref{tensorproductrule} and its dual, plus the vanishing of $B^{(l+1)}$ from \cref{chainrule},
imply that the additive graded subcategory of
$\gKar(\CNB_l)$ generated by 
$B^{(l-1)}$ and $B^{(l)}$
is stable under tensoring with $B$ on either side.
Since $B^{(l-t)}$ belongs to this subcategory, it follows that every term of
$B^{(l-t)}\star\Omega_l$ and $B^{(l-t)}\star\Omega_l^\vee$ belongs to it too.
Since these tensor products have parity $t$, no grading shift of $B^{(l-1)}$ can occur, so
all these terms are finite direct
sums of grading shifts of $B^{(l)}$.

Let $N\coloneq\binom{l}{2}$ and $D=R^W$ as in \cref{thusly}.
Consider the commutative graded algebras
\begin{align}
T_0\coloneq &A\otimes_D A,
&T_1\coloneq &A\otimes_D s_0 A\\\intertext{with the usual tensor-wise multiplication.
In both cases, evaluation at $1 \otimes 1$ 
defines an algebra isomorphism
$\End_{A\dash A}(T_t)\iso T_t$.
By \cref{awaylem},}
\Theta_l(B^{(l-t)})&\cong q^{-N}T_0,&
\Theta_l(B^{(l)})&\cong q^{-N}T_t.
\end{align}
The automorphism $\sigma_l$ acts on $D$ as the identity when $t=0$
and as $s_0$ when $t=1$.
Indeed, $\sigma_l\in W$ when $l$ is even and
$s_0\sigma_l\in W$ when $l$ is odd.
Consequently,
$$
\Theta_l(B^{(l-t)})\otimes_A\sigma_l A\cong\Theta_l(B^{(l)})
$$
as graded $(A,A)$-bimodules.
Since $\Theta_l(B^{(l-t)})$ is projective as a graded right $A$-module, we deduce from this and
\cref{realizedhomology} that
\begin{equation}\label{dogs}
H_n\bigl(\Theta_l(B^{(l-t)}\star\Omega_l)\bigr)\cong
H_n\bigl(\Theta_l(B^{(l-t)})\otimes_A \Theta_l(\Omega_l)\bigr)\cong
\begin{cases}
q^{(l^2-t)/2}\Theta_l(B^{(l)})&\text{if }n=m,\\
0&\text{otherwise}.
\end{cases}
\end{equation}

Now we can prove the first isomorphism in \cref{perv-top-cyclotomic-equations}.
Using the decomposition of its terms into grading shifts of
$\Theta_l(B^{(l)})$, we may view $\Theta_l(B^{(l-t)}\star\Omega_l)$ as a
bounded complex of graded free $T_t$-modules of finite rank.
Every bimodule homomorphism between such terms is $T_t$-linear, and \cref{dogs} is an isomorphism of
graded $T_t$-modules. In particular, the top homology is a grading shift of the regular $T_t$-module,
so is projective. A standard argument constructing splittings inductively
starting from the lowest non-zero homological degree shows that a bounded complex of projective
modules with projective homology is homotopy equivalent to its homology with zero differentials.
All the splittings 
may be chosen homogeneous of degree 0, so 
we obtain a homotopy equivalence 
$$
\Theta_l(B^{(l-t)}\star\Omega_l)\cong q^{(l^2-t)/2}\Theta_l(B^{(l)})[m]
$$
in $K^b(\ubim{A}{A})$.
This lifts to $K^b(\uKar(\CNB_l))$ by \cref{theorem1}, proving the first isomorphism.

The same argument proves that 
$\Omega_l\star B^{(l-t)}\cong q^{(l^2-t)/2}B^{(l)}[m]$. Applying the duality $\Dsym$ extended to the bounded homotopy category and using \cref{blem} proves the second isomorphism.
\end{proof}

Let $\dotOmega_l$ and $\dotOmegavee_l$
be the images in $\Ch(\uKar(\dotCNB_l))$ of the complexes
$\Omega_t$ and $\Omega_t^\vee$, respectively.
These images 
are bounded complexes because $B^{(n)}=0$ in $\gKar(\dotCNB_l)$ for $n>l$ as $\e_n = 0$ for $n > l$ by the definition of $\dotCNB_l$.

\begin{cor}\label{perv-top-universal}
In $K^b(\uKar(\dotCNB_l))$, we have that
\begin{equation}\label{perv-top-universal-equations}
B^{(l-t)}\star\dotOmega_l\cong q^{(l^2-t)/2}B^{(l)}[m],
\qquad
B^{(l-t)}\star\dotOmegavee_l\cong q^{-(l^2-t)/2}B^{(l)}[-m].
\end{equation}
\end{cor}

\begin{proof}
\cref{perv-quotient-reflection} checks that the functor $G_l$ satisfies the hypotheses of
\cref{minimal-quotient2}.
So the corollary follows by using \cref{minimal-quotient2} to lift the result of
\cref{perv-top-cyclotomic} to $\dotCNB_l$.
\end{proof}

We now forget the internal grading again and assume that $\catR$ is an Abelian nil-Brauer categorification of type $t$.
We define full subcategories
\begin{align}\label{perv-filtration}
\catR_{\leq i}&\coloneq
\{V\in\catR\mid B^{(2i+t+1)}V=0\},
&
\catR_{< i} &\coloneq 
\{V\in\catR\mid B^{(2i)}V=0\}
\end{align}
for $i \geq 0$.

\begin{lem}\label{perv-filtration-properties}
The subcategories $\catR_{\leq i}\:(i \geq 0)$
form an exhaustive
increasing filtration of $\catR$ by Serre subcategories, each of which is stable
under the nil-Brauer action. Moreover,
\begin{equation}\label{perv-kernel} 
\catR_{< i} = \catR_{\leq (i-1)}
\end{equation}
for $i > 0$.
\end{lem}

\begin{proof}
Every divided power $B^{(n)}$ is exact, so 
the objects annihilated by $B^{(n)}$ give a
Serre subcategory.
By the tensor product rule \cref{tensorproductrule}, $B^{(n+1)}$ is a summand of
$B\circ B^{(n)}$ (we are ignoring grading shifts). Hence, $B^{(n)}V=0$ implies $B^{(n+1)}V=0$,
which proves that the filtration is increasing.
It is exhaustive by \cref{boundedity}.
The tensor product rule and its
dual, or commutativity of $K_0(\NB_t)$, show
that $B\circ B^{(n)}\cong B^{(n)}\circ B$.
It follows that each $\catR_{\leq i}$ is stable under $B$, hence under
the nil-Brauer action.

For \cref{perv-kernel}, it is immediate from the definitions if $t=1$.
Suppose instead that $t=0$.
The tensor product rule gives
$$
B\circ B^{(2i-1)}\cong \big(B^{(2i)}\big)^{\oplus 2i}.
$$
Thus, $B^{(2i-1)}V=0$ implies $B^{(2i)}V=0$.
Conversely, suppose that $B^{(2i)}V=0$. We need to show that $W \coloneq B^{(2i-1)}V$ is 0.
Since $BW=0$ and $B^{(2i-1)}$ is a summand of a positive power of $B$, we have that $B^{(2i-1)} W=0$.
The self-adjointness of the idivided power functor $B^{(2i-1)}$ implied by \cref{blem} gives
$\End_{\catR}(W)\cong
\Hom_{\catR}\bigl(V,B^{(2i-1)}W\bigr)=0$.
Hence $W=0$, completing the proof of \cref{perv-kernel}.
\end{proof}

For $i \geq 0$, let
\begin{align}
D^b(\catR)_{\leq i}&\coloneq
\{M\in D^b(\catR)\mid H_n(M)\in\catR_{\leq i}
\text{ for all }n\in\Z\},\\
D^b(\catR)_{< i}&\coloneq
\{M\in D^b(\catR)\mid H_n(M)\in\catR_{< i}
\text{ for all }n\in\Z\}.
\end{align}
The standard $t$-structure on $D^b(\catR)$ 
restricts to define a $t$-structure on $D^b(\catR)_{\leq i}$, which induces
a $t$-structure on $D^b(\catR)_{\leq i}/D^b(\catR)_{< i}$ with heart
$\catR_{\leq i}/\catR_{< i}$.
Following \cite[Sec.~4.2]{ChuangRouquier-perverse}, we say that an auto-equivalence $\Psi\colon D^b(\catR) \rightarrow D^b(\catR)$
is a {\em perverse auto-equivalence}
with {\em perversity function} 
$p\colon\N \rightarrow \Z$
if for every $i \geq 0$ it restricts to an auto-equivalence of $D^b(\catR)_{\leq i}$ and
the induced functor $\Psi[-p(i)]$ on $D^b(\catR)_{\leq i}/D^b(\catR)_{< i}$
restricts to an equivalence of its heart.

\begin{rem}
In \cite{ChuangRouquier-perverse},
Chuang and Rouquier work more generally, defining
perverse equivalences between different categories, and allowing exhaustive 
filtrations indexed by posets other than $\N$; 
see \cite[Rem.~3.40]{ChuangRouquier-perverse}.
Our setup is similar to the setup for the perverse equivalences for $\mathfrak{sl}_2$-categorifications discussed in \cite[Sec.~8.2]{ChuangRouquier-perverse}.
\end{rem}

\begin{theo}\label{perv-main}
The derived auto-equivalence $\Omega_t\colon D^b(\catR)\rightarrow D^b(\catR)$ from \cref{abelian-equivalence}
is a perverse auto-equivalence for the filtration defined by \cref{perv-filtration}, with perversity
function $p$ defined by $p(i)\coloneq i$. The adjoint auto-equivalence $\Omega^\vee_t\colon D^b(\catR)\rightarrow D^b(\catR)$ is perverse for the
same filtration and the perversity function $p^\vee$ defined by $p^\vee(i)\coloneq -i$.
\end{theo}

\begin{proof}
We first claim that $\Omega_t$ and $\Omega_t^\vee$ preserve
$D^b(\catR)_{\leq i}$ for each $i \geq 0$.
For $V \in \catR_{\leq i}$, the complexes $\Omega_t V$ and
$\Omega_t^\vee V$ are bounded by \cref{boundedity}, and all their
terms belong to $\catR_{\leq i}$ by
\cref{perv-filtration-properties}. Since $\catR_{\leq i}$ is a
Serre subcategory, it follows that all terms of the homology of $\Omega_t V$ and
$\Omega_t^\vee V$ belong to
$\catR_{\leq i}$. Now let $M \in D^b(\catR)_{\leq i}$.
It can be obtained from the complexes
$H_n(M)[n]$ by making a finite sequence of extensions.
Hence, $\Omega_t M$ and $\Omega_t^\vee M$
can be obtained from the complexes
$\Omega_t H_n(M)[n]$ and
$\Omega_t^\vee H_n(M)[n]$, respectively, 
by making a finite sequence of extensions.
Since $\Omega_t H_n(M)[n]$ and
$\Omega_t^\vee H_n(M)[n]$
belong to $D^b(\catR)_{\leq i}$ by the preceding
argument, and this subcategory is closed under translations
and cones by the Serre property,
this proves the claim. 

Since
$D^b(\catR)_{<i}=D^b(\catR)_{\leq i-1}$ for $i>0$ by
\cref{perv-kernel}, and $D^b(\catR)_{<0}=0$ because $B^{(0)}$
is the identity functor,
the claim implies that $\Omega_t$ and $\Omega_t^\vee$ also preserve
$D^b(\catR)_{<i}$. Since these functors are quasi-inverses by
\cref{abelian-equivalence}, they restrict to
quasi-inverse auto-equivalences of $D^b(\catR)_{\leq i}$.
Hence, they
induce quasi-inverse auto-equivalences of
$D^b(\catR)_{\leq i}/D^b(\catR)_{<i}$
for each $i \geq 0$.

Now fix $i\geq0$ and set $l\coloneq2i+t$, so $m=i$.
On $\catR_{\leq i}$, all divided powers $B^{(n)}$ with $n>l$ vanish.
Hence the nil-Brauer action annihilates $\dotI_l$ and extends
to an action of $\uKar(\dotCNB_l)$.
Applying this action to \cref{perv-top-universal-equations} gives
homotopy equivalences of complexes of functors on $\catR_{\leq i}$:
\begin{equation}\label{perv-detecting-identities}
B^{(2i)}\Omega_t\cong B^{(l)}[i],
\qquad B^{(2i)}\Omega_t^\vee\cong B^{(l)}[-i].
\end{equation}
For $V\in\catR_{\leq i}$, exactness of $B^{(2i)}$ therefore gives
\begin{equation}\label{craig}
B^{(2i)}H_n(\Omega_tV)=0\quad(n\neq i),
\qquad
B^{(2i)}H_n(\Omega_t^\vee V)=0\quad(n\neq-i).
\end{equation}
We saw in the opening paragraph of the proof that $H_n(\Omega_tV)$ and 
$H_n(\Omega_t^\vee V)$ are in $\catR_{\leq i}$. So, using the original definition
of $\catR_{< i}$, \cref{craig}
shows that
\begin{equation}\label{perv-cohomology}
H_n(\Omega_tV)\in\catR_{< i}\quad(n\neq i),
\qquad
H_n(\Omega_t^\vee V)\in\catR_{< i}\quad(n\neq-i).
\end{equation}
Consequently, $\Omega_t[-i]$ and $\Omega_t^\vee[i]$ send the
heart of $D^b(\catR)_{\leq i}/D^b(\catR)_{< i}$ to itself; cf. \cite[Lem.~4.10]{ChuangRouquier-perverse}.
They are mutually quasi-inverse on this quotient category, so their
restrictions give mutually quasi-inverse equivalences of
$\catR_{\leq i}/\catR_{< i}$. This proves the theorem.
\end{proof}

\bibliographystyle{alpha-arxiv}
\bibliography{braidI}

@article {KL3,
    AUTHOR = {Khovanov, Mikhail and Lauda, Aaron D.},
     TITLE = {A categorification of quantum {${\rm sl}(n)$}},
   JOURNAL = {Quantum Topol.},
  FJOURNAL = {Quantum Topology},
    VOLUME = {1},
      YEAR = {2010},
     PAGES = {1--92},
       DOI = {10.4171/QT/1},
}

@incollection {ESW,
    AUTHOR = {Elias, Ben and Snyder, Noah and Williamson, Geordie},
     TITLE = {On cubes of {F}robenius extensions},
 BOOKTITLE = {Representation {T}heory---{C}urrent {T}rends and {P}erspectives},
    SERIES = {EMS Ser. Congr. Rep.},
     PAGES = {171--186},
 PUBLISHER = {Eur. Math. Soc., Z\"{u}rich},
      YEAR = {2017},
   MRCLASS = {19A22 (17B10 18A40 18D05)},
URL={https://arxiv.org/abs/1308.5994}
}

@article {Will,
    AUTHOR = {Williamson, Geordie},
     TITLE = {Singular {S}oergel bimodules},
   JOURNAL = {Int. Math. Res. Not. IMRN},
  FJOURNAL = {International Mathematics Research Notices. IMRN},
      YEAR = {2011},
    VOLUME = {20},
     PAGES = {4555--4632},
      ISSN = {1073-7928},
   MRCLASS = {20F55 (18D05)},
       DOI = {10.1093/imrn/rnq263},
       URL = {https://doi.org/10.1093/imrn/rnq263},
}

@article{BWWnilBrauer,
AUTHOR = {Brundan, Jonathan and Wang, Weiqiang and Webster, Ben},
TITLE = {The nil-{B}rauer category},
   JOURNAL = {Ann. Rep. Theory},
  FJOURNAL = {Annals of Representation Theory},
    VOLUME = {1},
      YEAR = {2024},
     PAGES = {21--58},
       URL = {https://art.centre-mersenne.org/item/10.5802/art.2.pdf},
}

@misc{Rou,
    author = {Rouquier, Rapha\"{e}l},
    title = {$2$-{K}ac-{M}oody algebras},
    YEAR = {2008},
ARCHIVEPREFIX = {arXiv},
    EPRINT = {0812.5023},
}

@article {KK,
    AUTHOR = {Kang, Seok-Jin and Kashiwara, Masaki},
     TITLE = {Categorification of highest weight modules via
              {K}hovanov-{L}auda-{R}ouquier algebras},
   JOURNAL = {Invent. Math.},
  FJOURNAL = {Inventiones Mathematicae},
    VOLUME = {190},
      YEAR = {2012},
    NUMBER = {3},
     PAGES = {699--742},
      ISSN = {0020-9910},
   MRCLASS = {17B67 (17B37)},
       DOI = {10.1007/s00222-012-0388-1},
       URL = {https://doi.org/10.1007/s00222-012-0388-1},
}

@article {BSWW,
    AUTHOR = {Bao, Huanchen and Shan, Peng and Wang, Weiqiang and Webster,
              Ben},
     TITLE = {Categorification of quantum symmetric pairs {I}},
   JOURNAL = {Quantum Topol.},
     VOLUME = {9},
      YEAR = {2018},
      PAGES = {643--714},
       DOI = {10.4171/QT/117},
}

@unpublished {BSW-II,
    AUTHOR = {Brundan, Jonathan and Song, Linliang and Wang, Weiqiang},
    TITLE = {Triangulated equivalences from ibraid group symmetries {II}: the quasi-split rank one case},
    NOTE = {in preparation},
}

@unpublished {BEP,
    AUTHOR = {Brundan, Jonathan and Elias, Ben and Patimo, Leonardo},
    TITLE = {Singular {R}ouquier complexes for double cosets},
    NOTE = {in preparation},
}

@book {Lubook,
    AUTHOR = {Lusztig, George},
     TITLE = {Introduction to {Q}uantum {G}roups},
      NOTE = {Reprint of the 1994 edition},
 PUBLISHER = {Birkh\"{a}user/Springer, New York},
      YEAR = {2010},
     PAGES = {xiv+346},
      ISBN = {978-0-8176-4716-2},
   MRCLASS = {17B37 (16T05 17-02 17B35)},
  MRNUMBER = {2759715},
       DOI = {10.1007/978-0-8176-4717-9},
       URL = {https://doi.org/10.1007/978-0-8176-4717-9},
}

@article {BW18QSP,
    AUTHOR = {Bao, Huanchen and Wang, Weiqiang},
     TITLE = {Canonical bases arising from quantum symmetric pairs},
   JOURNAL = {Invent. Math.},
  FJOURNAL = {Inventiones Mathematicae},
    VOLUME = {213},
      YEAR = {2018},
    NUMBER = {3},
     PAGES = {1099--1177},
      ISSN = {0020-9910},
   MRCLASS = {17B10},
       DOI = {10.1007/s00222-018-0801-5},
       URL = {https://doi.org/10.1007/s00222-018-0801-5},
}

@article {BeW18,
    AUTHOR = {Berman, Collin and Wang, Weiqiang},
     TITLE = {Formulae of {$\imath$}-divided powers in
              {$U_q(\mathfrak{sl}_2)$}},
   JOURNAL = {J. Pure Appl. Algebra},
  FJOURNAL = {Journal of Pure and Applied Algebra},
    VOLUME = {222},
      YEAR = {2018},
    NUMBER = {9},
     PAGES = {2667--2702},
      ISSN = {0022-4049},
   MRCLASS = {17B10},
       DOI = {10.1016/j.jpaa.2017.10.014},
       URL = {https://doi.org/10.1016/j.jpaa.2017.10.014},
}

@misc{WZibraid,
    author = {Wang, Weiqiang and Zhang, Weinan},
    title = {Relative braid group symmetries on modified iquantum groups and their modules},
    YEAR = {2025},
ARCHIVEPREFIX = {arXiv},
    EPRINT = {2508.12041},
}

@article{BBE-cyclotomic,
  author = {Bodish, Elijah and Brundan, Jonathan and Elias, Ben},
  title = {Cyclotomic nil-{B}rauer and singular {S}oergel bimodules of type {D}},
  journal = {Represent. Theory},
  year = {2026},
  fjournal = {Representation Theory. An Electronic Journal of the American Mathematical Society},
  volume = {30},
  pages = {68--133},
  issn = {1088-4165},
  mrclass = {17B37 (16D20 18N25)},
  mrnumber = {5059815},
  doi = {10.1090/ert/710},
  url = {https://doi.org/10.1090/ert/710},
}

@article{BWWiquantum,
  author = {Brundan, Jonathan and Wang, Weiqiang and Webster, Ben},
  title = {Nil-{B}rauer categorifies the split iquantum group of rank one},
  journal = {Forum Math. Sigma},
  year = {2026},
  volume = {14},
  pages = {e130},
  doi = {10.1017/fms.2026.10278},
  archiveprefix = {arXiv},
}

@article{ChuangRouquier-2008,
  author = {Chuang, Joseph and Rouquier, Raphaël},
  title = {Derived equivalences for symmetric groups and {$\mathfrak {sl}_2$}-categorification},
  journal = {Ann. of Math. (2)},
  year = {2008},
  fjournal = {Annals of Mathematics. Second Series},
  volume = {167},
  number = {1},
  pages = {245--298},
  issn = {0003-486X,1939-8980},
  mrclass = {20C08 (17B10 18E15 20C33)},
  doi = {10.4007/annals.2008.167.245},
  url = {https://doi.org/10.4007/annals.2008.167.245},
}

@unpublished{ChuangRouquier-perverse,
  author = {Chuang, Joseph and Rouquier, Rapha{\"e}l},
  title = {Perverse equivalences},
  note = {Preprint, version of January 11},
  year = {2017},
  url = {https://www.math.ucla.edu/~rouquier/papers/perverse.pdf},
}

@article{WebsterSchur-2017,
  author = {Webster, Ben},
  title = {Comparison of canonical bases for {S}chur and universal enveloping algebras},
  journal = {Transform. Groups},
  year = {2017},
  fjournal = {Transformation Groups},
  volume = {22},
  number = {3},
  pages = {869--883},
  issn = {1083-4362,1531-586X},
  mrclass = {17B37},
  mrnumber = {3682839},
  mrreviewer = {Ian\ M.\ Musson},
  doi = {10.1007/s00031-016-9409-2},
  url = {https://doi.org/10.1007/s00031-016-9409-2},
}

@misc{GRS-2026,
  author = {Gao, Mengmeng and Rui, Hebing and Song, Linliang},
  title = {Affine and cyclotomic {B}rauer categorification via i-{K}ac-{M}oody 2-categories: the half integral type {AIII} case},
  year = {2026},
  eprint = {2609.07018},
  archiveprefix = {arXiv},
}

@misc{BSW-biq,
  author = {Brundan, Jonathan and Savage, Alistair and Webster, Ben},
  title = {Brauer and iquantum categorification },
  year = {2026},
  arxivprefix = {arXiv},
  eprint = {2610.25922 },
}

@article{HLLY-2023,
  author = {Halacheva, Iva and Licata, Anthony and Losev, Ivan and Yacobi, Oded},
  title = {Categorical braid group actions and cactus groups},
  journal = {Adv. Math.},
  year = {2023},
  volume = {429},
  pages = {Article number 109190},
  doi = {10.1016/j.aim.2023.109190},
}

@article{EW-2014,
  author = {Elias, Ben and Williamson, Geordie},
  title = {The {H}odge theory of {S}oergel bimodules},
  journal = {Ann. of Math. (2)},
  year = {2014},
  fjournal = {Annals of Mathematics. Second Series},
  volume = {180},
  number = {3},
  pages = {1089--1136},
  issn = {0003-486X,1939-8980},
  mrclass = {20C08 (20F55)},
  mrnumber = {3245013},
  mrreviewer = {Chi\ Kin\ Mak},
  doi = {10.4007/annals.2014.180.3.6},
  url = {https://doi.org/10.4007/annals.2014.180.3.6},
}

@misc{GRSW-2026,
  author = {Gao, Mengmeng and Rui, Hebing and Song, Linliang and Wu, Jun},
  title = {Affine and cyclotomic {B}rauer categorification via i-{K}ac-{M}oody 2-categories: the integral type {AIII} case},
  year = {2026},
  eprint = {2610.32589},
  archiveprefix = {arXiv},
}

\end{document}